\documentclass[11pt]{article}
\usepackage[letterpaper,margin=1.05in,headheight=14pt]{geometry}
\usepackage[T1]{fontenc}
\usepackage{lmodern,amsmath,amssymb,amsthm,mathtools,microtype,enumitem}
\usepackage{tikz}
\usepackage[colorlinks=true,linkcolor=blue!38!black,citecolor=blue!38!black,
  urlcolor=blue!38!black,pdfencoding=auto]{hyperref}
\hypersetup{bookmarksnumbered=true,
  pdftitle={2.21t choices suffice},
  pdfauthor={Jiaxi Nie}}
\newcommand{\E}{\mathbb E}
\newcommand{\cD}{\mathcal D}

\newtheorem{theorem}{Theorem}[section]
\newtheorem{lemma}[theorem]{Lemma}
\newtheorem{claim}[theorem]{Claim}
\newtheorem{proposition}[theorem]{Proposition}

\theoremstyle{definition}

\numberwithin{equation}{section}
\setlist{topsep=5pt,itemsep=3pt,parsep=0pt}
\setlist[enumerate,1]{label=\textup{(\arabic*)},leftmargin=2.1em}
\setlist[itemize]{leftmargin=1.65em}
\allowdisplaybreaks[1]
\title{\vspace{-1.6em}\bfseries\boldmath $2.21t$ choices suffice}
\author{Jiaxi Nie\footnote{School of Mathematics, Georgia Institute of Technology,
Atlanta, GA 30332 USA. {\tt jnie47@gatech.edu}.}}
\date{December 28, 2026}
\begin{document}
\maketitle

\begin{abstract}
Let $f_\ell(t)$ be the maximum list chromatic number of a graph
containing no $K_{t+1}$ minor. Kawarabayashi and Mohar conjectured
that $f_\ell(t)=O(t)$. OpenAI proved this conjecture, and Oum,
Postle and Wood obtained the explicit bound $f_\ell(t)\le 34t$.
We prove that
\[
         f_\ell(t)\le \left(\frac{3+\sqrt2}{2}+o(1)\right)t.
\]
In particular, $2.21t$ choices suffice for all sufficiently large $t$. The leading constants in our upper bound and Steiner's lower bound
$f_\ell(t)\ge (2-o(1))t$ differ by a factor of only
$(3+\sqrt2)/4\approx 1.1036$.
\end{abstract}

\medskip
\noindent\textbf{AI disclosure.}
The starting point of this work was Norin's paper
\emph{$3t-2$ colours suffice}~\cite{N}.
In a conversation directed by the author towards improving
Norin's bound for ordinary colouring, ChatGPT Astra 6.3
obtained the proof of the list colouring result presented here.
It also assisted with the preparation of the manuscript and
the formalisation of the main result in Lean.
The author takes full responsibility for the content and
correctness of this manuscript.

\medskip
\noindent\textbf{Formal verification.}
A Lean~4 formalisation of Theorem~\ref{main}, together with
instructions for verifying it, is available among the supplementary
files of this paper on arXiv.

\section{Introduction}\label{intro}

For a graph $G$, let $h(G)$ denote its \emph{Hadwiger number}, i.e.,
the largest integer $t$ such that $G$ contains $K_t$ as a minor. For a positive
integer $t$, let $f(t)$ denote the maximum chromatic number of a graph
$G$ with $h(G)\le t$. In 1943, Hadwiger~\cite{H} conjectured that
$f(t)=t$ for every $t$. Recently, OpenAI~\cite{OA-counter} announced
a counterexample to this conjecture. Extending their construction,
Ryan~\cite{Ryan} showed that $f(t)\ge (3/2-o(1))t$ for arbitrarily
large $t$.

A natural relaxation of Hadwiger's conjecture asks whether $f(t)=O(t)$.
For several decades, the best known upper bound was
$O(t\sqrt{\log t})$, which follows from the classical results of
Kostochka~\cite{K} and Thomason~\cite{T84,T} on the number of edges in
graphs excluding a complete minor. The first improvement on this bound was obtained by
Norin, Postle and Song~\cite{NPS}. A major step towards the linear
bound was made by Delcourt and Postle~\cite{DP}, who showed that it
suffices to consider graphs on $O(t\log^4t)$ vertices. Building on
this reduction, Norin and Steiner~\cite{NS} proved that $f(t)=O(t)$.
Norin~\cite{N} subsequently gave a short proof that $f(t)\le 3t-2$.
For $t\ge2$, Wood~\cite{Wood} obtained $f(t)\le 3t-4$, an improvement
also observed independently by Norin.

In this paper, we study the list colouring version of this problem.
List colouring was introduced independently by Vizing~\cite{Vizing}
and Erd\H{o}s, Rubin and Taylor~\cite{ERT}. Given a graph $G$, a
\emph{list assignment} $L$ assigns to each $v\in V(G)$ a finite set
$L(v)$ of colours. An \emph{$L$-colouring} of $G$ is a proper colouring
$\varphi$ of $G$ such that $\varphi(v)\in L(v)$ for every $v\in V(G)$.
The \emph{list chromatic number} $\chi_\ell(G)$ is the least integer
$k$ such that $G$ admits an $L$-colouring for every list assignment
$L$ with $|L(v)|\ge k$ for all $v\in V(G)$. Let
\[
             f_\ell(t)=\max\{\chi_\ell(G): h(G)\le t\}.
\]
Clearly, $f(t)\le f_\ell(t)$, as one may take the same list at each
vertex.

The direct list colouring analogue $f_\ell(t)=t$ of Hadwiger's
conjecture already fails for $t=4$. Indeed, Voigt~\cite{Voigt}
constructed a planar graph with list chromatic number greater
than four, and planar graphs have no $K_5$ minor. More generally,
Bar\'at, Joret and Wood~\cite{BJW} constructed, for each positive
integer $s$, a graph with no $K_{3s+2}$ minor and list chromatic
number greater than $4s$. Kawarabayashi and Mohar~\cite{KM}
conjectured that $f_\ell(t)=O(t)$ and suggested that a leading
constant of $3/2$ might suffice. Steiner~\cite{S} disproved the
latter assertion by showing that $f_\ell(t)\ge (2-o(1))t$.

On the other hand, the result of Kostochka and Thomason also gives
$f_\ell(t)=O(t\sqrt{\log t})$ by a greedy colouring argument. This
bound was successively improved by Norin and Postle~\cite{NP},
Postle~\cite{Postle} and Gu and Xu~\cite{GX1}. The last of these
papers obtained the bound $O(t\log\log t)$, following an approach
outlined in an earlier version of the paper of Delcourt and
Postle~\cite[Section~6]{DP1}. Recently, OpenAI~\cite{OA-list}
proved the conjecture of Kawarabayashi and Mohar. Gu and
Xu~\cite{GX} gave a shorter proof, and Oum, Postle and
Wood~\cite[Theorem~1.2]{OPW} proved that $f_\ell(t)\le 34t$.

Our main result is the following.

\begin{theorem}\label{main}
For every $\eta>0$ there exists $t_0=t_0(\eta)$ such that for every
integer $t\ge t_0$ and every graph $G$ with no $K_{t+1}$ minor,
\[
              \chi_\ell(G)\le \left(\frac{3+\sqrt 2}{2}+\eta\right)t.
\]
\end{theorem}

Since $\chi(G)\le\chi_\ell(G)$, Theorem~\ref{main} also improves
the upper bound for ordinary colouring when $t$ is sufficiently large.

\medskip
\noindent\textbf{Colouring small graphs.}
The reduction of Delcourt and Postle~\cite[Theorem~1.6]{DP}
allows a loss of a constant factor in passing from small graphs to
arbitrary graphs. The proofs of the linear list colouring bound
in~\cite{GX,OA-list} also make use of a bound for small graphs.
In order to obtain Theorem~\ref{main}, we need
a reduction which preserves the leading constant asymptotically. We
illustrate the difficulty with the following example.

Suppose that we have proved that every graph $H$ with $h(H)\le t$
on at most $t^{1+10^{-9}}$ vertices is list colourable from lists
of size $(p+o(1))t$, where
\[
                         p=\frac{3+\sqrt2}{2}.
\]
Let $X$ be a set of at most $t^{1+10^{-9}}$ vertices of a graph $G$
with $h(G)\le t$. Suppose that we have already coloured $G-X$.
For simplicity, let $t$ be even.
If $v\in X$ has $t/2$ neighbours outside $X$, we may have
to delete $t/2$ colours from its list. Thus the above bound applied
to $G[X]$ alone would require an extra $t/2$ colours at $v$.

Suppose further that there are $t/2$ pairwise disjoint connected sets
in $G-X$, each containing one of these neighbours, such that any
two of the sets are joined by an edge. Contracting these sets and deleting the remaining
vertices outside $X$, we obtain a minor consisting of $G[X]$, a
clique $B$ and some edges between them. In particular, $v$ has $t/2$
neighbours in $B$. Our key observation is that we can use the
presence of $B$ to reduce the number of colours required at $v$ by
precisely $t/2$. In general, the reduction will depend on the vertex.
Moreover, we will need a version of this statement for a random
subset of $X$.

\begin{lemma}[Colouring a sampled part]\label{local}
Let $\varepsilon,K>0$ be fixed. Let $J$ be a graph with $h(J)\le t$,
let $B$ be a clique in $J$, and put $H=J-B$. Suppose that
$|V(H)|\le t^{1+10^{-9}}$. For $v\in V(H)$ put $d_v=|N_J(v)\cap B|$.
Form $R$ by including each vertex of $H$ independently with probability
$\rho\in[t^{-5\cdot10^{-8}},1]$. With probability $1-o(t^{-K})$,
$H[R]$ admits an $L$-colouring for every list assignment $L$ satisfying
\[
                |L(v)|\ge \rho\big((p+\varepsilon)t-d_v\big)
                \qquad\text{for all }v\in R.
\]
\end{lemma}

To see how this applies to the above example, take $\rho=1$ and
$H=G[X]$. The lemma allows a loss of $d_v$ colours at each vertex $v$.
For general $\rho$, both the number of colours required and the
allowable loss are scaled by $\rho$. An important feature of the
lemma is that we may choose the lists \emph{after} exposing $R$.
In our application, the lists will depend on the colours used in
earlier parts of the graph.

\medskip
\noindent\textbf{Organisation of the paper.}
In Section~\ref{prelim}, we introduce some notation and collect
several auxiliary results. Section~\ref{outline} gives an outline of
the proof. In Section~\ref{weighted}, we reduce a weighted version
of the stable set problem to a packing lemma, which we prove in
Sections~\ref{construction}--\ref{long}. In Section~\ref{round},
we use the weighted result to prove Lemma~\ref{local}.
Sections~\ref{partitions} and~\ref{orders} deal with the partition
and ordering of the vertices of $G$. We complete the proof of
Theorem~\ref{main} in Section~\ref{complete} and give some concluding
remarks in Section~\ref{conclusion}.

\section{Preliminaries}\label{prelim}

In this section, we introduce notation and collect a few results
which will be used throughout the paper.

\medskip
\noindent\textbf{Notation.}
All graphs are finite and simple. For a graph $G$ and $X\subseteq V(G)$,
let $G[X]$ be the subgraph of $G$ induced by $X$ and let
$G-X=G[V(G)\setminus X]$. We write $N_G(v)$ for the neighbourhood
of $v$ and $N_G[v]=N_G(v)\cup\{v\}$. A \emph{stable set} is a set of
pairwise nonadjacent vertices. We denote the maximum size of a stable
set in $G$ by $\alpha(G)$. For a weight function $w$ on $V(G)$, let
$w(X)=\sum_{v\in X}w_v$. We occasionally identify a graph with its
vertex set, writing, for instance, $w(G)$ for $w(V(G))$.

We say that two disjoint vertex sets \emph{touch} if there is an
edge between them. For disjoint vertex sets $A,B$, we say that $A$ \emph{sees}
$B$ if they touch and \emph{misses} $B$ otherwise. We use the same
terminology for a vertex and a set, or for two distinct vertices,
by identifying vertices with singletons.
A \emph{model} of $K_s$ in $G$ is a collection of $s$ pairwise
disjoint nonempty connected vertex sets, called \emph{branch sets},
any two of which touch. Clearly, $h(G)\ge s$ if and only if $G$
contains a model of $K_s$. By the results of
Kostochka~\cite{K} and Thomason~\cite{T84,T}, if $h(G)\le t$, then
\begin{equation}\label{KT}
           |E(F)|=O(t\sqrt{\log t})|V(F)|\qquad
           \text{for every minor }F\text{ of }G.
\end{equation}

For a positive integer $k$, let $[k]=\{1,\ldots,k\}$. All logarithms
are natural. Unless otherwise specified, the asymptotic notation
refers to $t\to\infty$ and the estimates are uniform over all graphs,
weights and lists under consideration. Throughout the paper, we use
\[
              p=\frac{3+\sqrt2}{2},\qquad d=p-1,\qquad r=2p-4.
\]
We will frequently use the identities $(p-1)(p-2)=1/4$ and $2r=1/d$.

\medskip
\noindent\textbf{Fractional colourings and codegrees.}
Let $\mathcal I$ be a family of stable sets of a graph $H$ containing
all singletons. Given nonnegative numbers $f_v$ for $v\in V(H)$,
we would like to assign nonnegative weights $x_I$ to $I\in\mathcal I$
so that $\sum_{I\ni v}x_I\ge f_v$ for every $v$. When $\mathcal I$
consists of all stable sets and $f_v=1$ for all $v$, such an
assignment is a \emph{fractional colouring} of $H$. The minimum
total weight of a fractional colouring is the \emph{fractional
chromatic number} $\chi_f(H)$. We will use the following immediate
consequence of linear programming duality (see, e.g.,~\cite{Sch}).

\begin{lemma}\label{lp}
Let $\mathcal I$ and $(f_v)_{v\in V(H)}$ be as above. There exist
weights $x_I\ge0$ of total weight at most $t$ satisfying
$\sum_{I\ni v}x_I\ge f_v$ for every $v$ if and only if
\[
                     \sum_{v\in V(H)} f_v y_v\le t
\]
for every nonnegative weight function $y$ on $V(H)$ satisfying
$y(I)\le1$ for each $I\in\mathcal I$.
\end{lemma}

We will often view $\mathcal I$ as the edge set of a hypergraph.
For a hypergraph $\mathcal H$ with nonnegative edge weights $x_e$
and a set $S\subseteq V(\mathcal H)$, the \emph{codegree} of $S$ is
\[
                 d_x(S)=\sum_{\substack{e\in E(\mathcal H)\\S\subseteq e}}x_e.
\]
In particular, $d_x(\varnothing)$ is the total weight and $d_x(\{v\})$
is the degree of $v$. We allow the empty edge and combine repeated
edges by adding their weights. The \emph{rank} of $\mathcal H$ is
the maximum size of an edge. A \emph{matching} in $\mathcal H$ is a
collection of pairwise disjoint nonempty edges.

\medskip
\noindent\textbf{Probabilistic tools.}
We use the following standard forms of the Chernoff and Hoeffding
bounds (see, e.g.,~\cite{AS,Hoeffding}).

\begin{lemma}\label{concentration}
Let $X_1,\ldots,X_n$ be independent random variables taking values
in $[0,1]$. Let $X=\sum_{i=1}^n X_i$ and $\mu=\E X$.
\begin{enumerate}
\item For $a>0$, each of $\Pr(X\ge\mu+a)$ and $\Pr(X\le\mu-a)$
is at most $\exp(-2a^2/n)$.
\item If the $X_i$ are Bernoulli random variables, then
$\Pr(X<\mu/2 \text{ or } X>2\mu)\le 2\exp(-\mu/8)$.
\end{enumerate}
\end{lemma}

The number of vertices in our graph may be arbitrarily large
compared with $t$. In Sections~\ref{orders} and~\ref{complete}, we
will use the Lov\'asz local lemma of Erd\H{o}s and Lov\'asz~\cite{EL}
in the following symmetric form (see~\cite{AS}).

\begin{lemma}[Lov\'asz local lemma]\label{lll}
Let $\mathcal A$ be a finite family of events, each determined
by a subset of a family of mutually independent random variables.
Suppose that each event has probability at most $q$ and shares
a variable with at most $\Delta$ other events. If
$\mathrm e q(\Delta+1)\le 1$, then with positive probability none
of the events in $\mathcal A$ occurs.
\end{lemma}

Finally, we give the form of von Neumann's minimax theorem~\cite{vN}
which we will use to obtain a distribution on ordered partitions.
We include a short proof for completeness.

\begin{lemma}\label{minimax}
Let $V$ be a nonempty finite set and let $\mathcal B$ be a nonempty
family of subsets of $V$. Suppose that for every nonnegative weight
function $w$ on $V$ with $w(V)=1$, there is some $B\in\mathcal B$
with $w(B)\le\epsilon$. Then there is a distribution on $\mathcal B$
such that $\Pr(v\in B)\le\epsilon$ for every $v\in V$.
\end{lemma}

\begin{proof}
Let $P$ be the convex hull of the indicator vectors of the members
of $\mathcal B$. Each point in $P$ gives the inclusion probabilities
of a random member of $\mathcal B$. Choose $x\in P$ minimising
$\sum_{v\in V}\max\{x_v-\epsilon,0\}^2$ and put
$h_v=\max\{x_v-\epsilon,0\}$. If all the $h_v$ are zero, we are done.
Otherwise, for every $y\in P$, considering the derivative at $x$
in the direction $y-x$ gives
\[
       \sum_v h_vy_v\ge\sum_v h_vx_v
       =\epsilon\sum_v h_v+\sum_v h_v^2>\epsilon\sum_v h_v .
\]
Taking $w_v=h_v/\sum_u h_u$ and letting $y$ range over the indicator
vectors gives a contradiction.
\end{proof}

\clearpage
\section{Proof Outline}\label{outline}

The proof of Theorem~\ref{main} consists of two parts. In the first
part, we prove Lemma~\ref{local}. In the second part, we show how
to apply Lemma~\ref{local} to colour a graph of arbitrary order.
For ease of presentation, we suppress the error terms and
rounding in the following discussion. A reader interested primarily
in the second part may go directly to Section~\ref{outline-global}
after reading the statement of Lemma~\ref{local}.

\subsection{Colouring a random subset of a small graph}\label{outline-local}

Norin and Steiner~\cite[Section~2.2]{NS} used a fractional colouring
of a small graph to obtain an almost perfect matching in a hypergraph
whose edges are stable sets. Assigning a different colour to each edge
of the matching then gives a proper colouring of almost all vertices.
For list colouring there is an immediate difficulty. Even two
nonadjacent vertices may have disjoint lists. Thus we need to know
which vertices of a stable set can actually receive the same colour.

Let $J,B,H$ and $R$ be as in Lemma~\ref{local}, and put
$c_v=p-d_v/t$. To illustrate the idea, first suppose that $\rho=1$,
so that $R=V(H)$. We proceed in three steps.

\medskip
\noindent\textbf{Step 1. Finding a fractional colouring.}
Following the approach of Reed and Seymour~\cite{RS}, we start with
a weighted stable set problem. Suppose for the moment that every
vertex $v$ has $tc_v$ colours in its list. We would like each of
these colours to contribute $1/(tc_v)$ towards covering $v$. Thus,
before seeing any of the lists, we look for weights $x_I$ on the
stable sets of $H$ satisfying
\begin{equation}\label{ideal-cover}
                 \sum_I x_I\le t,\qquad
                 \sum_{I\ni v}x_I=\frac1{c_v}\quad(v\in V(H)).
\end{equation}
Indeed, for each colour we can then give weight $x_I/t$ to the
vertices of $I$ having this colour in their lists.

Norin and Steiner~\cite[proof of Lemma~7]{NS} observed that one can
control the codegrees of pairs by forbidding certain pairs in the
stable sets. Here we must also control the effect of sampling the
vertices. Deleting a vertex $u$ and all edges containing it decreases
the degree of $v\ne u$ by their pair codegree. Likewise, the
codegree of a pair disjoint from $\{u\}$ decreases by the
corresponding triple codegree.
This leads us to impose bounds on codegrees of all orders. To this end,
we use a fractional version of the saturation argument of Morris
and Saxton~\cite[Section~2.4]{MS} for balanced supersaturation.
Starting with zero weights, we increase the weights while keeping
the vertex degrees in the desired proportions. Whenever the
codegree of a set $S$ reaches its prescribed upper bound, we
forbid any further increase of $x_I$ for $I\supseteq S$.
By restricting the size of the stable sets used in this procedure,
we can bound the number of forbidden sets of each size containing
any given vertex.

By Lemma~\ref{lp}, in order to continue this procedure it suffices,
up to a small error, to show that
\begin{equation}\label{outline-dual}
      \sum_{v\in V(H)}\frac{w_v}{c_v}\le t
      \quad\text{whenever}\quad
      w(I)\le1\ \text{for every allowed stable set }I,
\end{equation}
where $w$ is nonnegative and a stable set is \emph{allowed} if it
contains no forbidden set. This is the main difficulty of the first
part of the proof. We return to it in Section~\ref{outline-exchange}.

\medskip
\noindent\textbf{Step 2. Passing to a random subset.}
Now let $\rho$ be arbitrary. We use the idea of tracking higher
codegrees as in Vu~\cite{Vu} and Gould and Kelly~\cite{GK}. To see
why the weights on $H$ are useful, give each surviving stable set
$I\subseteq R$ weight $x_I\rho^{1-|I|}$. Conditional on $v\in R$,
each $I\ni v$ survives with probability $\rho^{|I|-1}$, so the
expected degree of $v$ is unchanged. Unconditionally, each $I$
survives with probability $\rho^{|I|}$, so the expected total weight
is $\rho\sum_I x_I$. This is precisely the change we need
in~\eqref{ideal-cover} when the list sizes decrease from $tc_v$ to
$\rho tc_v$.
The codegree bounds from Step~1 allow us to show that these estimates
hold simultaneously with sufficiently high probability.

\medskip
\noindent\textbf{Step 3. Using the lists.}
We use the reserve colour idea of Kahn~\cite{Kahn} in list edge
colouring (see also Delcourt and Postle~\cite[Section~2.3]{DPmatch}).
Given the lists on $R$, we reserve a small random proportion of the
colours, making the same decision for all occurrences of a colour.
For each remaining colour $c$, let $V_c$ be the set of vertices
retaining $c$ in their lists. We introduce a new vertex for $c$ and
form a hypergraph with edges
\[
                           \{c\}\cup (I\cap V_c),
\]
where $I$ ranges over the surviving stable sets. Two disjoint edges
use distinct colours and assign them to disjoint sets of vertices.
In particular, a matching gives a proper partial list colouring.

The nibble method of R\"odl~\cite{Rodl} and the matching results of
Frankl and R\"odl~\cite{FR} and Pippenger and Spencer~\cite{PS}
suggest looking for a matching covering almost all original vertices.
If $v$ retains $h_v$ colours, we first thin the stable sets from
Step~2 to give $v$ degree $\rho t/h_v$, as described in
Section~\ref{round-apply}. Dividing the resulting weights by $\rho t$
then gives each of these colours a contribution of $1/h_v$ at $v$.
Thus each original vertex has degree one and each colour vertex
has degree at most one. Using a sequential nibble with
the additional deletions of Alon, Kim and Spencer~\cite{AKS} to
equalise the survival probabilities, we leave only $o(\rho t)$
original vertices uncovered. Each of these vertices still has
$\Omega(\rho t)$ reserved colours, so we can colour them greedily.
In fact, a common estimate for a random deletion process gives both
the sampling result in Step~2 and the matching result in Step~3.

\subsection{The weighted bound and the constant}\label{outline-exchange}

We now sketch the proof of~\eqref{outline-dual}. First suppose
that $B=\varnothing$, so that $c_v=p$ for every $v$. In this case
we want to show that $w(H)\le pt$.

Duchet and Meyniel~\cite{DM} grew a connected set together with a
stable set inside it. In the weighted version of this argument,
Reed and Seymour~\cite{RS} proved that $w(H)\le 2t$ when every
stable set has weight at most one. More recently, Norin~\cite{N}
used two overlapping models of complete minors and assigned small
palettes to their branch sets to obtain the bound $3t-2$ for
ordinary colouring. See also Wood~\cite{Wood} for an interpretation
in terms of chordal partitions.

Here we grow a model of a complete minor and specify vertices in
each branch set which we would like to keep in a stable set.
Suppose that each time we add a set $Q$ to a branch set we can
specify a stable set $I\subseteq Q$ of weight at least $w(Q)/p$.
If we cover $H$ in this way and the specified vertices in each
branch set form an allowed stable set, then $w(H)\le pt$, since
there are at most $t$ branch sets. In the actual proof we work
recursively in several regions. We use $t+o(t)$ labels to combine
the stable sets coming from different regions.

\medskip
\noindent\textbf{A two-edge path.}
Following the path argument of Reed and Seymour~\cite[Section~2]{RS},
we consider a smallest connected set touching all the current
branch sets. The first interesting case is an induced path $xyz$.
By minimality, some branch set $P$ sees only $x$ on this path,
and some other branch set sees only $z$. We may add $x,y$ to $P$
and specify $y$. This gives the desired inequality provided
$w_x+w_y\le p w_y$. What can we do if both this inequality and
the analogous inequality starting from $z$ fail?

Our idea is to add $x,y$ to $P$ and specify $y$ as before, but
reserve the option of replacing $y$ by $z$ at the end of the
construction. Suppose that at the time of the exchange the current
stable set is $A$. To insert $z$ we have to delete $y$ and all
vertices of
\[
                            V=(A\setminus\{y\})\cap N_J(z).
\]
The crucial observation is that we can arrange for $V$ to miss both
$x$ and $y$. Hence, had we started at the other end of the path,
we could try to add $\{z,y\}\cup V$ and specify $\{y\}\cup V$.
In other words, the very vertices which make the first exchange
expensive help us in the opposite direction. The difficulty is that
the branch set at the other end might see some vertices of $V$.
We use many disjoint paths of comparable weights to find suitable
branch sets and to estimate the weight lost in both directions.
See Figure~\ref{fig-exchange} and Section~\ref{compare-ends}.

\medskip
\noindent\textbf{Where the constant comes from.}
For simplicity, write $x,y,z$ for the corresponding weights and
normalise $x+z=2$. If we aim for a coefficient $s>2$ and neither
direction allows us to specify $y$ at the required cost, then
\[
                        (s-1)y<\min\{x,z\}\le 1.
\]
In the comparison of the two directions, the terms coming from
the average weights of the auxiliary paths cancel. The remaining
estimate requires $4(s-2)-y\ge0$. Using the above bound on $y$, it
suffices to have
\[
                4(s-2)\ge\frac{1}{s-1},
       \qquad\text{or equivalently}\qquad s\ge\frac{3+\sqrt2}{2}.
\]
When $x=z=1$, the inequalities alone allow $y$ to be arbitrarily
close to $1/(s-1)$. The same constant occurs in Claim~\ref{path}.
There we show that, if no enlargement is possible, a smallest
connected set touching all the active branch sets is either a
singleton or a path of length $2k$, where $k<1/((s-1)(s-2))$. Taking $s=p$ leaves only
paths of lengths two, four and six.

\medskip
\noindent\textbf{Avoiding forbidden sets.}
A further difficulty is that an exchange may complete a forbidden
set. Motivated by the potential used by Erd\H{o}s and
Selfridge~\cite{ES} for positional games, we give a forbidden set
$E$ a contribution which grows exponentially as fewer vertices of
$E$ remain to be chosen. Since we may later delete specified
vertices, we bound this potential on every subset of the selected
vertices. We also keep track of the vertices reserved for possible
exchanges.

To find paths passing these tests, we use a variant of the connected
domination argument of Caro, West and Yuster~\cite{CWY}. We first
sample a set meeting prescribed neighbourhoods and then join its
components. We need an additional property related to the notion of
spread in Frankston, Kahn, Narayanan and Park~\cite{FKNP}. For each
fixed stable set $D$, the probability that the resulting connected
set contains $D$ is at most $t^{-0.95|D|}$. This bound is particularly
useful here, since every forbidden set is stable.

\medskip
\noindent\textbf{The exterior clique.}
Finally, suppose $B\ne\varnothing$. Put $\omega_v=w_v/c_v$. Then
\[
           p\,\omega(H)=w(H)+\sum_{v\in V(H)}\frac{d_v}{t}\omega_v.
\]
To recover the second term, we start with disjoint stars centred
at the vertices of $B$, with an allowed stable set of leaves at
each centre. The leaves are specified from the very beginning.
Consequently each leaf contributes its full weight, whereas in the
rest of the graph we only ask to retain a $1/p$ proportion of
the weight. More precisely, writing $S^\circ$ for the union of the leaf sets,
two applications of Lemma~\ref{pack} give, up to lower order terms,
\[
       \sum_{v\in V(H)}\frac{d_v}{t}\omega_v\le (p-1)w(S^\circ)
       \quad\text{and}\quad
       w(H)+(p-1)w(S^\circ)\le pt .
\]
Together these give~\eqref{outline-dual}. It is crucial that the
same family of stars can be used in both inequalities.

\subsection{From a small part to the whole graph}\label{outline-global}

Delcourt and Postle~\cite{DP} reduced the linear Hadwiger conjecture
to colouring small graphs by showing that a graph of sufficiently
large chromatic number contains the desired minor. Our aim is to
use Lemma~\ref{local} to colour the graph one part at a time.
We first describe an ideal situation in which this works with
$\rho=1$.

Suppose that we can order the parts of a partition of $V(G)$ so that
each part $X$ has at most $t^{1+10^{-9}}$ vertices. Let $e(v)$ count
the neighbours of $v\in X$ in earlier parts. Suppose further that
for every $X$ there is a minor $J_X$ consisting of $G[X]$, a disjoint
clique $D_X$ and edges between them, such that
\[
                 e(v)\le d_X(v):=|N_{J_X}(v)\cap D_X|
                       \qquad(v\in X).
\]
When we come to $X$, each vertex $v\in X$ has lost at most $e(v)$
colours. Thus Lemma~\ref{local} applies with $B=D_X$ and $\rho=1$.

There are two difficulties with this approach. Several earlier
neighbours may be contracted to a single vertex of $D_X$. Moreover,
an order which is good for one vertex might be bad for another.
We deal with these difficulties in three steps.

\medskip
\noindent\textbf{Step 1. Finding small parts.}
Kumar, Seshadhri and Stolman~\cite{KSS} used random walks to
find small parts with few crossing edges in graphs excluding a
fixed minor. In our case the order of the excluded minor grows
with $t$. As in the contraction argument of Delcourt and
Postle~\cite[Section~4]{DP}, we exploit the fact that few edges
can be lost if we are to obtain a dense minor. We contract random
trees and use the bound~\eqref{KT} to show that, unless a small
part has already been found, a random walk from some vertex has
an appreciable probability of returning to that vertex.
A level set argument as in the proof of Cheeger's
inequality~\cite{Cheeger,SJ} then gives a small set with few edges
leaving it. Repeatedly removing such sets gives the first partition
in Section~\ref{partitions}, under a maximum degree assumption.

We also use the sparse cover and the padding argument of Conroy and
Filtser~\cite[Theorems~4 and~5]{CF}. These give a second partition
into clusters of small diameter measured in the ambient graph.
Any fixed vertex is
likely to lie in the same part as all its neighbours. The diameter
bound lets us connect earlier neighbours by short paths when
constructing the exterior clique.

\medskip
\noindent\textbf{Step 2. Choosing an order.}
Within a cluster, we use von Neumann's minimax
theorem~\cite{vN} in the form of Lemma~\ref{minimax}. It suffices to find,
for every weighting of the vertices, one order for which the total
weight of the exceptional vertices is small. This gives a
distribution on orders in which each fixed vertex is exceptional
with small probability.

More precisely, we assign levels to the vertices and group consecutive
levels into overlapping bands. In each band we construct several
ordered partitions. For each vertex in a band, most of the orders
satisfy an approximate version of the desired inequality. We count
earlier neighbours in the band and neighbours in an upper set
separated from the band by a short gap of levels. We then let each vertex choose a
band and one of its good orders. Only the vertices of a part $X$
which choose this particular band and order are coloured together.
This is why we need Lemma~\ref{local} for a random subset of $X$.

\medskip
\noindent\textbf{Step 3. Reusing colours.}
In his work on the list chromatic number of complete multipartite
graphs, Alon~\cite{Alon} randomly assigned each colour to a vertex
class. We use a local version of this idea to separate different
orders within a band. A single assignment for the whole graph
would create dependencies between arbitrarily distant vertices.
We therefore make the assignment separately in the clusters of
the second partition from Step~1, using a fresh partition for each
colour. The Lov\'asz local lemma~\cite{EL} allows us to satisfy all
the resulting local requirements simultaneously.

We may have arbitrarily many bands and must therefore reuse colours
across bands. We assign a slot to each band. For each colour and
each of its clusters we choose a schedule in which successive
activations are at least $W$ slots apart, for a fixed large integer $W$. A neighbour coloured
shortly before $v$ may therefore cost $v$ no colour at all, since
its colour would have been inactive at $v$.
To estimate the number of available colours, we use the idea of
conditional expectations (see, e.g.,~\cite{Rag}). We predict, at
each stage, how many colours on the current list of $v$ will be
active when we reach $v$. We bound separately the change due to
revealing a further step of the schedule and the loss due to
colouring a neighbour. Section~\ref{complete} shows that, up to a
small error, the total loss at $v$ is at most $\rho d_X(v)$ out of the approximately $\rho pt$
colours made available to it. The resulting list has just the size
required by Lemma~\ref{local}.

\section{A weighted bound for stable sets}\label{weighted}

In this section we reduce the weighted stable set problem to a
packing lemma. Recall the dual form of the fractional colouring
theorem of Reed and Seymour~\cite[(1.4)]{RS}. If $h(H)\le t$ and every
stable set of $H$ has weight at most one under a nonnegative weighting,
then the total weight is at most $2t$. In our application the
required coverage varies from vertex to vertex, and we have to impose
the weight constraint on a smaller family of stable sets.

\subsection{The weighted stable set problem}

Fix a graph $J$ with $h(J)\le t$ and a clique $B$ in $J$. As in
Lemma~\ref{local}, let $H=J-B$, where $|V(H)|\le t^{1+10^{-9}}$,
and let $d_v=|N_J(v)\cap B|$ for $v\in V(H)$. Put
\[
 b_v=\frac{d_v}{t},\qquad c_v=p-b_v,\qquad \beta=2\cdot 10^{-6}.
\]
Thus $b_v$ counts the neighbours of $v$ in the exterior clique in
units of $t$. The remaining list requirement in
Lemma~\ref{local}, in units of $\rho t$, is $c_v+\varepsilon$.
As $|B|\le t$, we have $0\le b_v\le1$ and $d\le c_v\le p$.
A larger $d_v$ leaves fewer colours, so we will need greater
coverage $1/c_v$ by the stable sets constructed in
Section~\ref{round}.

In their proof of the linear Hadwiger conjecture, Norin and
Steiner~\cite[Lemmas~7 and~8]{NS} forbid certain pairs from lying in the
same stable set by adding a graph of bounded maximum degree.
Here we need to forbid sets of all sizes up to a prescribed bound.
Indeed, once a set reaches its codegree bound in Section~\ref{round},
we cannot give any further weight to stable sets containing it.
The following analogue of the maximum degree condition will suffice.
Let $\cD$ be a family of stable sets in $H$ of sizes between $2$ and
$t^\beta$ such that for every $v\in V(H)$ and every $j\ge2$,
\begin{equation}\label{sparse}
       |\{E\in\cD:v\in E,\ |E|=j\}|\le t^{\beta(j-1)}.
\end{equation}
A stable set is \emph{allowed} if it contains no member of $\cD$.
At each stage, an allowed stable set represents a group of vertices
to which a single colour could contribute. The following estimate
is the dual bound used to distribute weight over such groups in
Lemma~\ref{frac-lemma}.

\begin{lemma}[Weighted bound]\label{weight}
Suppose that $\omega_v>t^{-0.0001}$ for each $v\in V(H)$ and
\[
                        \sum_{v\in I}c_v\omega_v\le1
\]
for every allowed stable set $I$ of $H$. Then $\omega(H)\le t+o(t)$.
\end{lemma}

\subsection{The contribution of the exterior clique}

Write $w_v=c_v\omega_v$ and $Z(X)=\sum_{v\in X}b_v\omega_v$. The
identity
\begin{equation}\label{split-cost}
                     p\,\omega(H)=w(H)+Z(H)
\end{equation}
explains the two applications of packing below. If $B=\varnothing$,
the second term is zero and it suffices to bound $w(H)$ by $pt+o(t)$.
In general, we will start the minor construction with stars centred
at the vertices of $B$. With $S^\circ$ denoting the union of their
leaves, we shall obtain
\[
        Z(H)\le d\,w(S^\circ)+o(t),\qquad
        w(H)+d\,w(S^\circ)\le pt+o(t).
\]
The same leaves must work in both inequalities.

For Sections~\ref{weighted}--\ref{long} put
\[
 m=\lceil t^{0.0004}\rceil,\quad p_0=pd,\quad
 k_0=t+2\lceil t^{0.9999}\rceil.
\]
The number $m$ bounds the stable set size in the packing problem.
We have $k_0=t+o(t)$ positions for the output sets. The larger
coefficient $p_0$ permits disjoint output sets, which we need only
for the first application.

\paragraph{Clean stable sets.}
The union of two allowed sets may contain a forbidden set. This
causes a difficulty when we replace some of the vertices of a stable
set by others. We use a potential similar to that of Erd\H{o}s and
Selfridge~\cite{ES} in their study of positional games. The idea is to
give a forbidden set exponentially more weight as the number of its
missing vertices decreases. We shall bound the potential on every
subset of the chosen stable set, so that the bound persists under
deletions.
Put $b=t^{1/100}$ and, for $X\subseteq V(H)$, define
\[
 H_E(X)=b^{|E\cap X|}-1,\qquad
 \Phi(X)=\sum_{E\in\cD} b^{-|E|} H_E(X).
\]
The contribution of $E$ is $b^{-|E\setminus X|}-b^{-|E|}$.
It is zero if $E\cap X=\varnothing$,
at most $1/b$ if one vertex is missing and close to one if
$E\subseteq X$. Thus the potential also detects a large collection
of nearly complete forbidden sets. We say that a stable set $I$ is \emph{clean} if
\begin{equation}\label{clean}
             \Phi(X)\le b^{-1/2}|X|^2\qquad\text{for every }X\subseteq I.
\end{equation}
Every subset of a clean set is clean. Also, every clean set is
allowed, since $E\in\cD$ satisfies
$\Phi(E)\ge1-b^{-|E|}>b^{-1/2}|E|^2$ for large $t$.

A \emph{family of stars} consists of pairwise disjoint clean sets
$S_z\subseteq N_J(z)\cap V(H)$ for $z\in B$. We allow $S_z$ to be empty.
Write $S^\circ=\bigcup_{z\in B} S_z$.

\begin{lemma}[Packing lemma]\label{pack}
Suppose that $\alpha(H)\le m$ and fix a family of stars.
Let $s\in\{p,p_0\}$ and let $w$ be a weight function on $V(H)$ with
$w(I)\le1$ for every allowed stable set $I$. Assume that
$w_v\ge t^{-0.0002}$ if $s=p$ and $w_v\ge 1/t$ if $s=p_0$.
There are clean stable sets $J_1,\ldots,J_{k_0}$ in $H$ such that
\begin{equation}\label{packineq}
       w(H)+(s-1)w(S^\circ)\le s\sum_{i=1}^{k_0} w(J_i)+o(t).
\end{equation}
If $s=p_0$, the sets $J_i$ can be chosen pairwise disjoint.
\end{lemma}

Each singleton is allowed, so $w_v\le1$. Dividing~\eqref{packineq}
by $s$ shows what the packing must retain. We need the full weight
of the leaves and a fraction $1/s$ of the remaining weight, up to
$o(t)$. The sets may be empty. For $s=p$ a vertex can contribute
to more than one output set.

\subsection{Two applications of packing}

\begin{proof}[Proof of Lemma~\ref{weight} assuming Lemma~\ref{pack}]
\emph{Bounding the independence number.}
We first show that $\alpha(H)\le m$ by a standard alteration
argument of the type used by Erd\H{o}s~\cite{E59}. Let $A$ be a stable
set of size $k$ and put $r_0=t^{-0.0001}$. Select each vertex of $A$
independently with
probability $r_0$. By~\eqref{sparse} the expected number of members
of $\cD$ contained in the resulting set is at most
\[
           k\sum_{j\ge2} t^{\beta(j-1)}r_0^j=o(kr_0).
\]
Deleting a vertex from each such member leaves an allowed set of
expected size at least $kr_0/2$. Every allowed set has size at most
$1/r_0$ by the hypothesis on $\omega$. Thus $k\le2/r_0^2\le m$.

\smallskip
\noindent\emph{First application.}
Choose a family of stars maximising $\omega(S^\circ)$ and keep it
fixed. To bound $Z(H)$ we apply Lemma~\ref{pack} with $s=p_0$ and
weights $w'_v=b_v\omega_v+1/t$. The added term ensures the required
lower bound even at vertices with $d_v=0$. For every allowed stable
set $I$ we have $d\omega(I)\le\sum_{v\in I}c_v\omega_v\le1$, whence
$w'(I)\le\omega(I)+m/t\le 1/d+m/t<1$.
The resulting sets $J_i$ are disjoint, so the added terms $1/t$
on the right of~\eqref{packineq} contribute at most
$p_0|V(H)|/t=o(t)$. We obtain
\[
 Z(H)+(p_0-1)Z(S^\circ)\le p_0\sum_i Z(J_i)+o(t).
\]
To bound $\sum_i Z(J_i)$, we use the disjointness of the $J_i$ to
construct another family of stars.
Choose a uniformly random injection $a:B\to[k_0]$, possible since
$|B|\le t\le k_0$. Give centre $z$ the leaves $N_J(z)\cap J_{a(z)}$.
These sets are clean by heredity, and disjoint because the centres
use distinct, disjoint sets. A vertex $v\in J_i$ becomes a leaf
precisely if one of its $d_v$ neighbours in $B$ is assigned index
$i$. These events are disjoint, each with probability $1/k_0$.
By the choice of the original family, we have
\[
 \omega(S^\circ)\ge
 \E\sum_{z\in B}\omega(N_J(z)\cap J_{a(z)})
 =\frac{1}{k_0}\sum_i\sum_{v\in J_i}d_v\omega_v
 =\frac t{k_0}\sum_i Z(J_i).
\]
Since $\omega(S^\circ)\le |B|/d\le t/d$ and $k_0/t=1+o(1)$, it follows
that
\begin{align}
 Z(H)&\le \sum_{v\in S^\circ}\big(p_0-(p_0-1)b_v\big)\omega_v+o(t)
 \notag\\
 &\le d\sum_{v\in S^\circ} c_v\omega_v+o(t).\label{star-pay}
\end{align}
For the second inequality, $p_0=pd$ and $p_0-1>d$ give
$p_0-(p_0-1)b_v\le pd-db_v=d c_v$ term by term.

\smallskip
\noindent\emph{Second application.}
Return to the original stars and apply Lemma~\ref{pack} with $s=p$
and $w_v=c_v\omega_v$. These weights are at least
$d\,t^{-0.0001}>t^{-0.0002}$ and satisfy the required bound on
allowed sets by hypothesis.
Each output set has weight at most one. Combining~\eqref{split-cost}, \eqref{star-pay}
and~\eqref{packineq} yields
\[
        p\,\omega(H)=w(H)+Z(H)
              \le w(H)+d\,w(S^\circ)+o(t)
              \le pk_0+o(t).
\]
Here we only summed the individual upper bounds on the output sets,
so overlaps cause no difficulty. Dividing by $p$ completes the proof.
\end{proof}

\section{Building the model and counting its weight}\label{construction}

In the connected domination argument of Duchet and Meyniel~\cite{DM},
one grows a connected set and a stable set inside it, adding at most
two vertices to the former for each vertex added to the latter.
Reed and Seymour~\cite[(1.5)]{RS} proved a weighted result. They
partition the graph into connected sets, each containing a stable
set of at least half its weight, so that contracting the parts
gives a chordal graph.

We now describe the construction for Lemma~\ref{pack}. Starting
with the prescribed stars, we enlarge connected sets in $J$ and
choose stable sets inside them. We need to retain all the weight
of $S^\circ$ and a fraction $1/s$ of the remaining weight, up to an
error of $o(t)$. There are two difficulties.
\begin{itemize}
\item We work recursively in different regions of $H$. The branch
sets active in any one region form a complete minor, but we may
create more than $t$ branch sets in total. We assign each a label
in $[k_0]$ and combine the choices on a common label.
\item A single addition to a branch set may yield too little weight.
In this case we record an exchange to be made after the recursion.
We must allow for the possibility that the vertex we insert will
have neighbours among the vertices chosen in the meantime.
\end{itemize}
Proposition~\ref{step-exists} below states the local assertion we
need about one addition. We first describe the choices it permits
and then show how to assemble them into the sets $J_i$.
Sections~\ref{paths}--\ref{long} prove the proposition.

Throughout this construction put
\[
 n=|V(J)|,\qquad L=\lceil t^{0.974}\rceil,\qquad
 \delta=1/\log t,\qquad \mu=b^{-1/2}.
\]
We take $t$ large enough that $\delta<10^{-8}$. As $t$ grows,
any fixed negative power of $t$ is $o(\delta^2)$.
The choice of $L$ serves two purposes. Separators of size less
than $L$ and small terminal regions together cost only $O(mL)=o(t)$
vertices. In an $L$-connected region we can find many disjoint
connected samples, as we show in Section~\ref{paths}.

\subsection{Pieces, steps and labels}

A \emph{piece} consists of a connected set $P\subseteq V(J)$ and
a stable subset of $P\cap V(H)$. We call the vertices of this
subset \emph{specified} and usually denote the piece itself by $P$.
A \emph{contact} of $P$ is a vertex outside $P$ which has a neighbour
in $P$. Thus $P$ sees each of its contacts. We say that $P$ misses
a disjoint set if there is no edge between them.

Initially the pieces are the stars $\{z\}\cup S_z$ for $z\in B$,
with $S_z$ specified. All are \emph{active} in the initial region
$V(H)\setminus S^\circ$. A region consists of unused vertices of
$H$. Its active pieces are the pieces we may enlarge there.
The initial pieces are disjoint, and they touch pairwise because
$B$ is a clique. Both properties persist among the active pieces. Hence there are at most $h(J)\le t$ of them. We may
drop a piece from the active family in one region and continue to
enlarge it in another.

\paragraph{The three sets in a step.}
In a region $C$ we choose $Q,I,D$ as follows.
\begin{enumerate}
\item \emph{Add $Q$.} Take a nonempty connected set $Q\subseteq C$.
Attach $Q$ to an active piece $P$ touching it, or make $Q$ a new
active piece if it touches every active piece. The receiving piece
is the \emph{target}. For an old target, $P$ denotes the piece
immediately before the addition.
\item \emph{Specify $I$.} Choose a nonempty stable set $I\subseteq Q$.
For an old target, $I$ must miss all of $P$. Add $I$ to the
specified vertices of the target. Since these remain stable,
at most $\alpha(H)\le m$ steps can have the same target.
\item \emph{Mark $D$.} Record on the target a set
$I\subseteq D\subseteq C$ with $|D|\le2m$, subject to the tests in
Section~\ref{history}. The marks include all candidates for the
final stable set. The set $D$ itself need not be stable.
\end{enumerate}
Only $Q$ is removed from $C$ by the step, so there are at most $n$
steps. Vertices of $Q\setminus D$ can serve as connectors without
being tested. A vertex of $D\setminus Q$ receives an \emph{extra
mark} and remains unused. We set a vertex aside once it has received
$D_0=\lceil t^{0.008}\rceil$ extra marks in total. Its earlier marks
remain on record.

\paragraph{The weight condition.}
In a \emph{regular} step we take $D=I$ and require
\begin{equation}\label{regular}
                    w(Q)\le s\,w(I).
\end{equation}
We take such a step whenever possible. Only for $s=p$ do we permit
an \emph{exceptional} step. It enlarges an old piece $P$ by a set
$Q$ of size at most $m+7$ and designates an \emph{alternative}
$v\in D\setminus Q$ which misses $P$, sees $Q$, and has at most
one neighbour in $I$. In the final selection for this label
we will insert $v$ and delete its neighbours from that selection.
The pieces themselves remain unchanged. Writing $\Delta$ for the resulting change
in weight, we require
\begin{equation}\label{target}
           (1-\delta)w(Q)\le s\big(w(I)+\Delta\big).
\end{equation}
The same inequality holds for regular steps with $\Delta=0$.
Below we give a condition ensuring~\eqref{target} that we can
check before deciding on the step.

\paragraph{Sharing labels between pieces.}
Write $q=\lceil t^{0.9999}\rceil$ and $l=\lceil t^{0.0002}\rceil$.
Each piece keeps its label in $[k_0]$ permanently, even when dropped.
Give the initial stars distinct labels. At the birth of a new
piece choose uniformly among the labels absent from the active
family and used on fewer than $l$ pieces so far. At most $t$ labels
are active, and at most $n/l$ have reached the limit since the pieces
are disjoint. As $n\le t+t^{1+10^{-9}}$ and $k_0=t+2q$, at least
$q$ choices remain.

We defer the choice of labels until the construction is complete.
More precisely, at each step we keep the distribution of the label
histories and base all graph decisions on this distribution, breaking
ties in a fixed order. Thus the same pieces, specified sets and marks
occur in every history. After the last step we draw a single label
history according to its distribution. In particular, we can count
the pairs of pieces that would conflict if given the same label
before estimating the probability of such a coincidence.

\subsection{The mark tests}\label{history}

Even if each step specifies a clean set, the union of the
specifications on a label might contain a forbidden set completed
over several steps. We will ensure that \emph{every stable subset}
of the marks on a surviving label is clean. This lets us postpone
the final choice of vertices until the exchanges. We also need
to compare proposed additions to different targets. For this
reason one test on the marks is common to all pieces, while a
second test measures their interaction with the history of the
target's label.

A test $u$ is a nonnegative vector indexed by $\cD$. Its mass is
$\sum_E u_E$, and we write
\[
 u(X)=\sum_{E\in\cD}u_E H_E(X),\qquad
 \mathbf H(X)=(H_E(X))_{E\in\cD}.
\]
In particular we identify $\Phi$ with the vector $(b^{-|E|})_E$.
All vector inequalities and products are coordinatewise. We use
repeatedly that
\begin{equation}\label{mark-product}
 \mathbf H(X\cup Y)\le
 \mathbf H(X)+\mathbf H(Y)+\mathbf H(X)\mathbf H(Y),
\end{equation}
with equality for disjoint sets. This follows by adding one on
both sides in each coordinate.

The product term in~\eqref{mark-product} explains what to store
from earlier steps. If we have already marked $X$ and now mark
$Y$, the extra contribution to $\Phi(X\cup Y)$ from sets meeting
both parts is bounded by $(\Phi\mathbf H(X))(Y)$. We keep a
vector on each label which bounds such contributions, also for the
stronger common test defined below.

Each label $i$ carries a random vector $F_i$, initially
$\Phi\mathbf H(S_z)$ on the label of $\{z\}\cup S_z$ and zero
on the other labels. Just before a step let $\iota$ be the label
of the proposed target. For a new piece include its proposed
random label in the expectation. Define the deterministic tests
\[
 \Lambda=\E\sum_{i=1}^{k_0} F_i,\qquad
 \mathcal U=\Phi+b^{-18}\Lambda,\qquad
 \Psi=\E F_\iota.
\]
Thus $\Psi$ depends on the target. Since active labels are distinct
in every history, summing $\Psi$ over active targets gives at most
$\Lambda$. For a new target, conditioning on the earlier labels
gives $\Psi\le\Lambda/q$.

Every piece has a permanent exclusion list, initially empty.
We explain below which vertices enter it. The marks $D$ must
avoid the target's list and satisfy
\begin{equation}\label{opt3-profile}
 \mathcal U(X)\le\mu |X|^2\quad\text{for every }X\subseteq D,
 \qquad \Psi(D)\le b^{-1}.
\end{equation}
We call these the \emph{first test} and the \emph{target bound},
respectively. A set passes the first test if the inequality holds
on all its subsets, whether or not the set is stable.

After accepting the step, update the receiving label $i$ in each
history separately. If $F_i(D)\le\mu$, put
\[
                  F_i\gets F_i+(\mathcal U+F_i)\mathbf H(D).
\]
If $F_i(D)>\mu$, freeze $F_i$ at its old value and erase label
$i$ at the end. Once frozen, a vector never changes again and
remains in the sum defining $\Lambda$. The target bound controls
how often this can happen.

\begin{claim}\label{mark-history}
Every $F_i$ has mass at most one. The expected number of labels
frozen in the construction is at most $n\mu$.

Fix a time just before a step and write $\mathcal U_0$ for the
common test at that time. On any label that is never frozen, the
union of all marks from that step onwards passes the first test
with $\mathcal U_0$. Moreover, every stable subset of all marks
on that label, including the initial specifications, is clean.
\end{claim}

\begin{proof}
The initial mass is at most $\mu m^2$ by~\eqref{clean}.
A nonfrozen update increases the mass by
$\mathcal U(D)+F_i(D)\le\mu(4m^2+1)$. Since at most $l$ pieces
carry a label, each receiving at most $m$ steps, its mass never
exceeds
\[
                 \mu m^2+lm\mu(4m^2+1)<1.
\]
The probability of a new freeze at a given step is at most
$\E F_\iota(D)/\mu=\Psi(D)/\mu\le b^{-1}/\mu=\mu$ by Markov's
inequality. Sum over at most $n$ steps.

Fix a label $i$ that never freezes. Call the time in the second
assertion a \emph{cut}. Since all $F_i$ are nondecreasing, the
current $\mathcal U$ always dominates $\mathcal U_0$ after the cut.
For every subset $X$ of the marks accumulated on $i$ since the cut,
we maintain
\[
         \mathcal U_0\mathbf H(X)\le F_i,\qquad
         \mathcal U_0(X)\le\mu |X|^2.
\]
Initially $X=\varnothing$. At the next update of this label, any
subset of the accumulated marks can be written as a disjoint union
$X\cup Y$ of old marks $X$ and new marks $Y\subseteq D$, assigning
repeated marks to $X$. Writing $F_i$ for the old vector, we have
by~\eqref{mark-product}
\[
 \mathcal U_0\mathbf H(X\cup Y)
 \le F_i+\mathcal U\mathbf H(Y)+F_i\mathbf H(Y)
 \le F_i+(\mathcal U+F_i)\mathbf H(D).
\]
This is the first inequality after the update. For the second,
the old vector bounds the cross term by $F_i(Y)\le F_i(D)\le\mu$.
If both sets are nonempty, then
\[
 \mathcal U_0(X\cup Y)
 \le\mathcal U_0(X)+\mathcal U(Y)+F_i(D)
 \le\mu\big(|X|^2+|Y|^2+1\big)\le\mu |X\cup Y|^2.
\]
If one set is empty, use the induction hypothesis or the first
test. The same induction with $\mathcal U_0=\Phi$, starting with
the initial specifications on $i$, gives~\eqref{clean} for every
stable subset of the full collection of marks.
\end{proof}

\subsection{Safety and transfer}

For a test $u$ of mass $M$ we have
\begin{equation}\label{single-tests}
 \sum_{v\in V(H)}u(\{v\})\le bt^\beta M,\qquad
 u(X\cup\{v\})\le b u(X)+u(\{v\}).
\end{equation}
The first bound follows by summing $(b-1)|E|u_E$ over $E$,
and the second follows from~\eqref{mark-product}.

We call $X$ \emph{safe} at a piece $P$ if $X$ avoids its exclusion
list and $\Psi(X)\le b^{-6}$ for the test of $P$. Safety gives
room to add a few more marks and still meet the target bound.
We say that a vertex is safe when its singleton is safe.

At an exceptional step we need the later marks on $P$ to be
individually safe at $P$ as judged \emph{before} this step.
To enforce this, immediately after the step add to the target's
list every vertex $u\in V(H)$ for which $\Psi(\{u\})>b^{-6}$
just before the step. We may also choose up to
$\lfloor t^{0.05}\rfloor$ further vertices to exclude in that step.
As $\Psi$ has mass at most one,~\eqref{single-tests} bounds the
number of entries added per step by $b^7t^\beta+b^5\le b^8$.

In addition to the rule for extra marks, set aside any unused
vertex $v$ with $\Lambda(\{v\})>b^8$ or on more than $b^{22}$
exclusion lists. These last two rules cost at most
\[
              k_0bt^\beta/b^8+nb^8/b^{22}=o(t)
\]
vertices over the entire construction. Indeed $\Lambda$ is
nondecreasing and has final mass at most $k_0$, and the lists
only grow. In the next claim we consider vertices remaining
in the region after these rules have been applied.

\begin{claim}\label{mark-safety}
Every singleton is safe at all but $O(b^{22})$ active pieces.
A safe set together with at most three safe singletons at the
same piece satisfies the target bound there. If $X$ is the union of at most three safe
singletons at the same piece, then $\Psi(X)\le b^{-3}$. We call
this the \emph{stronger target bound}.

Every set of at most seven vertices containing no member of
$\cD$ passes the first test. Conversely, any set passing the
first test contains no member of $\cD$.
\end{claim}

\begin{proof}
For each remaining $v$, at most $b^{14}$ active pieces have
$\Psi(\{v\})>b^{-6}$ since the tests sum to at most $\Lambda$.
Add the at most $b^{22}$ lists containing $v$. For a safe set and
$h\le3$ safe singletons, iterating~\eqref{single-tests} gives
an upper bound of $b^{-6}\sum_{j=0}^h b^j\le b^{-1}$ on the
test of their union. For three singletons alone $h=2$ suffices
and the bound is at most $b^{-3}$.

For $|X|\le7$ containing no member of $\cD$, a set $E$ of size
$j$ meeting $X$ has at least $\max\{1,j-7\}$ vertices outside
$X$. Hence the incidence hypothesis gives
\[
 \Phi(X)\le 7\sum_{j\ge2} t^{\beta(j-1)}b^{-\max\{1,j-7\}}
          =O(b^{-1}t^{7\beta}).
\]
Also $\Lambda(X)\le 7b^{14}$ by~\eqref{single-tests}. Thus
$\mathcal U(X)=o(\mu)$, and the estimate applies to all subsets.
Conversely, if $E\in\cD$ were contained in a set passing the
first test, then $1-b^{-|E|}\le\Phi(E)\le\mu t^{2\beta}=o(1)$,
a contradiction.
\end{proof}

The next claim allows us to take a set of marks tested at one
piece and use it in a comparison at another. The term
$b^{-18}\Lambda$ in $\mathcal U$ makes this possible by bounding
the sum of the target tests over all active pieces.

\begin{claim}[Transfer]\label{mark-transfer}
Let $C$ be the region remaining after the rules for setting vertices
aside have been applied. Suppose that $V\subseteq C$, $|V|\le3m$
and $V$ passes the first test. Then $V$
avoids the exclusion list and satisfies the stronger target
bound on all but $O(b^{23})$ active pieces and on any new piece.
The same holds for all subsets of $V$ with the same exceptions.

At any such target, appending a safe singleton from $C$ to $V$
preserves the target bound. For a new target, let $\mathcal Y$ be
a family of pairwise disjoint subsets of $C$, each of size at most
four and each passing the first test. Then $V\cup Y$ passes the
first test for all but at most $b^5$ members $Y$ of $\mathcal Y$.
For every union that passes, any subset of size at most $2m$
may be marked on a new target.
\end{claim}

\begin{proof}
We have
\[
       \Lambda(V)\le b^{18}\mathcal U(V)
             \le b^{18}\mu(3m)^2<b^{18}.
\]
Thus fewer than $b^{21}$ active targets fail the stronger target
bound and a new target satisfies it since $\Psi\le\Lambda/q$.
The number of lists meeting $V$ is at most $3mb^{22}=O(b^{23})$.
The assertion about the target bound follows from~\eqref{single-tests}.
When appending a safe singleton, one must check the first test
separately.

For the last assertion put $u=\mathcal U\mathbf H(V)$. Its
mass is $\mathcal U(V)\le1$. Each $E$ meets at most $|E|$ sets
in $\mathcal Y$, so
\[
             \sum_{Y\in\mathcal Y} u(Y)\le b^4t^\beta.
\]
Consequently $u(Y)\le\mu$ except for at most $b^4t^\beta/\mu
\le b^5$ choices. For the others,~\eqref{mark-product} bounds the
cross term for any two subsets of $V,Y$ by $\mu$. Taking disjoint
subsets as in Claim~\ref{mark-history} gives the first test on
their union. Apply the first assertion to any subset of size at
most $2m$ on a new target.
\end{proof}

\subsection{Obstructions to an exchange}

At an exceptional step we know which vertices in $I$ will be
deleted when we insert the alternative $v$. We do not yet know
which neighbours of $v$ will be selected in later steps on the
same label. We test the weight condition against every possible
set of such neighbours that could still be selected at the moment
of the exchange.

Fix the proposal, including its further exclusions. An
\emph{obstruction} is a stable set $V\subseteq C\setminus Q$ with
the following properties, evaluated just before the proposed step.
\begin{enumerate}
\item Every vertex of $V$ sees $v$ and misses $P\cup Q$.
\item Each vertex of $V$ is individually safe at $P$ and avoids
the further exclusions chosen in this step.
\item $D\cup V$ passes the first test.
\end{enumerate}
The empty set is an obstruction whenever $D$ passes the first test.
We require~\eqref{target} for \emph{every} obstruction, with
\begin{equation}\label{exchange-change}
            \Delta=\underbrace{w_v}_{\text{inserted}}
                    -\underbrace{w(I\cap N_J(v))}_{\text{known loss}}
                    -\underbrace{w(V)}_{\text{loss from later choices}} .
\end{equation}
The proof of Lemma~\ref{pack} below shows that the neighbours we
actually delete outside $I$ form just such an obstruction.

\paragraph{Example.}
Consider an induced path $xyzu$ on which $P$ sees only $x$. The
numbers below are the vertex weights.
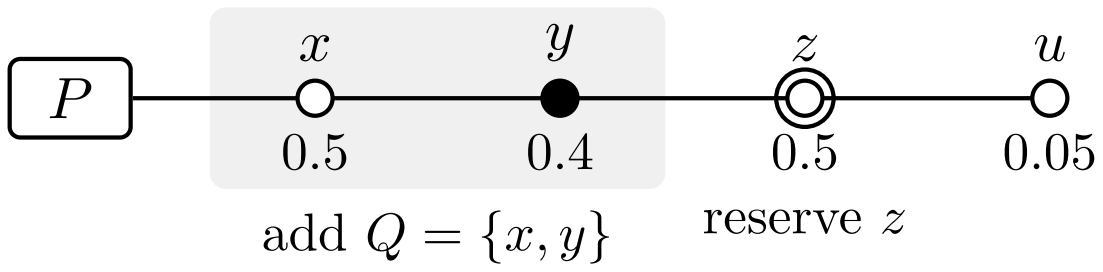
\begin{center}
\begin{tikzpicture}[x=1.62cm,y=1cm,thick]
\fill[black!6,rounded corners=3pt] (.57,-.60) rectangle (2.43,.60);
\node[draw,rounded corners=2pt,minimum width=8mm] (P) at (0,0) {$P$};
\draw (P.east)--(4,0);
\foreach \pos/\name/\wt in {1/x/0.5,2/y/0.4,3/z/0.5,4/u/0.05}{
 \draw[fill=white] (\pos,0) circle(3.3pt);
 \node[above=3pt] at (\pos,0) {$\name$};
 \node[below=3pt,font=\small] at (\pos,0) {$\wt$};}
\fill (2,0) circle(3.3pt);
\draw (3,0) circle(5.4pt);
\node[below,font=\small] at (1.5,-.60) {add $Q=\{x,y\}$};
\node[below,font=\small] at (3,-.60) {reserve $z$};
\end{tikzpicture}
\end{center}
Take $Q=\{x,y\}$ and $I=\{y\}$. The vertex $x$ connects $Q$ to
$P$, but $w(Q)=0.9>0.4p$, so specifying $y$ falls short. Mark
$D=\{y,z\}$ and reserve $v=z$. Suppose $u$ is the only possible
later neighbour of $z$ in the selection. If $u$ is present at
the exchange, we remove both $y$ and $u$ and gain
$\Delta=0.5-0.4-0.05=0.05$. Thus even in this case
$p(w(I)+\Delta)=0.45p>0.9$. This calculation checks the weight
condition only. The marks must also pass both tests.

Recall that a graph is $L$-connected if it has more than $L$
vertices and remains connected after deleting any set of fewer
than $L$ vertices.

\begin{proposition}\label{step-exists}
Suppose that the rules for setting vertices aside have been applied
in $C$, that $H[C]$ is $L$-connected, and that every active piece
has at least $L$ contacts in $C$. Then there is a regular step
or, if $s=p$, an exceptional step satisfying~\eqref{target} for
every obstruction. In either case the marks avoid the target's
exclusion list and satisfy~\eqref{opt3-profile}.
\end{proposition}

We prove Proposition~\ref{step-exists} in
Sections~\ref{paths}--\ref{long}. First we show how it gives the
packing lemma.

\subsection{The recursion and the final stable sets}

\begin{proof}[Proof of Lemma~\ref{pack} assuming Proposition~\ref{step-exists}]
Start with all initial stars active. Make a recursive call on
$V(H)\setminus S^\circ$ if this set is nonempty.
At the beginning of a call, apply the rules for setting vertices
aside in its region. Stop if nothing remains. Write $C$ for the
remaining set and drop every active piece with fewer than $L$
contacts in $C$. A drop applies only to this call and its
descendants. The piece itself, with its label and list, is retained.
Proceed as follows.
\begin{enumerate}
\item If $|C|\le L$, set $C$ aside and stop.
\item If $H[C]$ is not $L$-connected, set aside a separator of
size less than $L$ and recurse on each component left by its
removal. Each child inherits the same active family.
\item Otherwise perform a step given by Proposition~\ref{step-exists},
giving priority to regular steps. Include a new piece in the active
family if one was created, and recurse on $C\setminus Q$ if it is
nonempty.
\end{enumerate}
Each child has a strictly smaller region than its parent, so
the recursion terminates. Two calls are \emph{incomparable} if
neither is a descendant of the other and they are distinct. Their
input regions are anticomplete, since they lie in different
components at the first split separating them.

Process the calls depth first. Only the choice of active family is
local to a branch. All additions to pieces and lists and all updates
of the tests persist. Thus an inherited piece enlarged in the first
child keeps its new vertices when we start the second child. Those
vertices have no neighbours in the second child's region. A piece
created in the first child is never active in the second. The
active pieces remain disjoint, connected and pairwise touching,
since enlargements preserve these properties and a new piece must
touch them all. Their labels remain distinct within the active family.

Choosing one vertex from the input of each leaf gives a stable set
in $H$, even if some leaves set aside their entire input. Thus there
are at most $m$ leaves and hence fewer than $m$ branching calls.
The small terminal regions and separators together cost at most
$2mL$ vertices. Each of at most $n$ steps gives at most $2m$ extra
marks. Together with the estimates preceding Claim~\ref{mark-safety},
this bounds the number of vertices set aside by
\[
                     2mL+2mn/D_0+o(t)=o(t).
\]

\smallskip
\noindent\emph{Erasing labels.}
We now draw the label history. Erasing a label means that its
output set will be empty. Erase all frozen labels. Also erase a
label if at some step on that label a \emph{different} piece $R$
already carrying it meets either of the following conditions,
with $R$ and its list taken as they stood at the step.
\begin{itemize}
\item \emph{Edge rule.} A vertex of $Q\cup D$ sees $R$.
\item \emph{List rule.} A vertex of $D$ lies on the exclusion list
of $R$.
\end{itemize}
We can enumerate the comparisons of labels required by the two
rules from the graph decisions alone, independently of the draw.

For the edge rule fix $R$. If $R$ is active, it necessarily has
a different label from the target. If $R$ was born in a call
incomparable with this step, there can be no edge. Otherwise,
we need a comparison only if $R$ was dropped on the way to this
step. This applies even if the target was born before
$R$. The calls in which $R$ is dropped are pairwise incomparable,
so there are at most $m$ of them by the same argument as for
leaves. At each drop fewer than $L$ vertices of that region see
$R$, and $R$ does not grow in the subtree of the drop. A vertex
belongs to $Q$ at most once and receives at most $D_0$ extra marks.
Thus the edge rule requires at most $nmL(1+D_0)$ comparisons.
For the list rule there are at most $nb^8$ list entries and at most
$1+D_0$ steps marking the vertex in each entry.

For each pair of distinct pieces the probability of equal labels
is at most $1/q$, by conditioning at the later birth. The pairs
just counted are determined without knowing the realised labels.
Each label accounts for weight $O(lm^2)$ in $H$, since it has at
most one initial star and at most $lm$ steps, each of weight $O(m)$
by~\eqref{regular} or the size bound on exceptional additions.
Claim~\ref{mark-history} now bounds the expected weight of the
vertices of $H$ in erased pieces by
\[
 O(lm^2)\left(n\mu+\frac{n(mL+b^8)(1+D_0)}q\right)=o(t).
\]
Fix an outcome with at most this loss. The vertices specified on
each surviving label form a stable set. Indeed, specifications
on one piece are stable by construction, and the first erasure
rule for pairs precludes edges between pieces of the same surviving
label.

\smallskip
\noindent\emph{Performing the exchanges.}
On each surviving label let $A$ initially consist of all its
specified vertices. Revisit its exceptional steps in reverse
chronological order. For a step with alternative $v$, make the
exchange
\[
                 A\ \longleftarrow\ (A\setminus N_J(v))\cup\{v\}.
\]
This keeps $A$ stable. To verify~\eqref{exchange-change}, fix one
such step and consider $A$ just before this exchange. We use
$P,C,Q,I,D$ from the original step. Earlier and later refer to
the order of construction, so all later exchanges on this label
have already been made.

Every later specification or alternative on this label misses
$P\cup Q$. On the same piece this follows from the step rules,
since the enlarged piece already contains $P\cup Q$. On a different
piece the edge rule gives the same conclusion, since both
specifications and alternatives are marks. Hence no later exchange
has removed any member of $I$. Also $v\notin A$. Indeed $v$ was
unused when recorded and lies outside $Q$. It sees $Q$, so it
cannot be a later specification or alternative on this label.
Finally $v$ misses all earlier specifications, by the requirement
that $v$ miss $P$ and by the edge rule at the original step.

It follows that
\[
                     V=(A\setminus I)\cap N_J(v)
\]
is a stable set of later marks missing $P\cup Q$. In particular,
$V$ may contain an alternative from a later step if we have
already inserted it and it still belongs to $A$. We check the
remaining conditions on an obstruction.
\begin{itemize}
\item A later call outside the original subtree has region
anticomplete to $C$, so it cannot supply a neighbour of $v\in C$.
All vertices of $V$ therefore belong to $C\setminus Q$.
\item All these marks avoid the list of $P$ as it stood just
\emph{after} the original step, by the mark rule on the same piece
and the list rule on different pieces. This list included the old
exclusions, all vertices failing the singleton bound just
\emph{before} the step, and the further exclusions. Thus each
vertex of $V$ was safe at $P$ and avoids the further exclusions.
\item Take the cut immediately before the original step. The marks
since the cut on this label include $D\cup V$, so this union passes
the first test by Claim~\ref{mark-history}.
\end{itemize}
Thus $V$ is an obstruction. The exchange deletes precisely
$I\cap N_J(v)$ and $V$, two disjoint sets, and inserts $v$.
Its actual change in weight is therefore~\eqref{exchange-change}.

\smallskip
\noindent\emph{Counting the weight.}
Let $J_i$ be the resulting stable set on label $i$, with
$J_i=\varnothing$ for erased or unused labels. These sets are clean
by Claim~\ref{mark-history}. For $s=p_0$ they are disjoint, since
there were no exchanges. On a surviving label $i$, let $a_i$ be
the initial leaf weight, zero if there was no star. The actual
changes telescope, even when one exchange deletes a vertex inserted
by another. Thus
\[
 w(J_i)=a_i+\sum_{\text{steps on }i}\big(w(I)+\Delta\big),
 \qquad
 s\,w(J_i)\ge s a_i+(1-\delta)\sum_{\text{steps on }i}w(Q)
\]
by~\eqref{target}. All sets $Q$ are disjoint from one another and
from the initial leaves. Each surviving leaf has coefficient
$s\ge(1-\delta)+(s-1)$. Vertices set aside have weight $o(t)$
since $w_v\le1$, and those in erased pieces also have weight $o(t)$.
Summing over the surviving labels gives
\[
 (1-\delta)w(H)+(s-1)w(S^\circ)
           \le s\sum_{i=1}^{k_0}w(J_i)+o(t).
\]
Each $J_i$ is allowed, so $w(J_i)\le1$. The display first gives
$w(H)=O(t)$ and hence $\delta w(H)=o(t)$, proving~\eqref{packineq}.
\end{proof}

\section{Reduction to short paths}\label{paths}

We begin the proof of Proposition~\ref{step-exists}. The starting
point is the parity argument in the proof of Reed and
Seymour~\cite[Section~2]{RS}. They consider a minimal connected set
touching all the neighbouring pieces and use the two alternating
classes of an induced path to enlarge a piece. A similar choice of
a minimal connected set occurs in Norin~\cite[claim~(7)]{N}.

Fix a region $C$ as in Proposition~\ref{step-exists}, together with
its active pieces, tests and exclusion lists. Suppose that no regular
step is possible. We first show that if no enlargement is possible
even without the mark restrictions, then a smallest nonempty connected
set touching all the pieces under consideration is a singleton or an
induced path of length two, four or six. We then find many disjoint
samples. Within each sample, an enlargement at any piece at which the
sample is safe would give a regular step. Thus the path argument
applies to this family of pieces.

\subsection{A smallest connected set}

For this subsection an \emph{enlargement} at $P$ in $U$ consists of
a nonempty connected set $Q\subseteq U$ touching $P$ and a nonempty
stable set $I\subseteq Q$ missed by $P$, with $w(Q)\le s\,w(I)$.
Thus if we exhibit $Q,I$ with the required adjacencies and no
enlargement is possible, we obtain the strict inequality
$w(Q)>s\,w(I)$.

\begin{claim}\label{path}
Let $s>2$. Suppose a nonempty connected set $U$ of unused vertices
touches every piece in a family and allows no enlargement of any
of them. Let $T$ be a smallest nonempty connected subset of $U$
touching all these pieces. Then $T$ is a singleton or induces a
path of length $2k$ with
\[
                       k<\frac{1}{(s-1)(s-2)}.
\]
In particular the length is at most six for $s\ge p$.

For a nonsingleton path index the vertices from $0$ to $2k$.
Write $x,z$ for its ends, using vertex names also for their
weights. Within this claim and proof only, put $d=s-1$ and use
$a,b$ for the total weights of the even and odd positions,
respectively. Put $h=(a+b)/s$, the weight we would need to
specify if adding the whole path. Then
\begin{equation}\label{pathbounds}
 db<a-x<h,\qquad db<a-z<h,\qquad
 w_v>(s-2)h\quad\text{for every internal vertex }v.
\end{equation}
For each piece in the family its first and last contacts on $T$
have even indices. Any piece missing both ends sees an odd vertex.
\end{claim}

\begin{proof}
\emph{Private contacts and parity.}
Suppose $|T|>1$. Call $x\in T$ \emph{private} if some piece $P_x$
has $x$ as its only contact in $T$. We also say $P_x$ is private
at $x$. By minimality every vertex whose deletion leaves $H[T]$
connected is private. Otherwise its deletion would preserve every
required contact.

Two private vertices have even distance in $H[T]$. Indeed, if a
shortest path between them had odd length, its two alternating
classes would each contain one end and would be stable since the
path is induced. Take the whole path as $Q$ and the heavier class
as $I$. The piece private at the opposite end misses $I$, and
$w(Q)\le2w(I)$, giving an enlargement.

We show that $H[T]$ is bipartite. Fix a cycle. To each vertex $v$
of the cycle assign a private vertex $v'$ as follows. If $v$ is
private take $v'=v$. Otherwise $v$ is a cut vertex, and some
component of $H[T]-v$ misses the rest of the cycle. Take $v'$ to
be a leaf of a spanning tree of $H[T]$ in that component. Such a
leaf exists by rooting the tree at $v$, and is private. Put
$e_v=\operatorname{dist}_{H[T]}(v,v')$. For consecutive vertices
$u,v$ of the cycle the distance between $u',v'$ is exactly
$e_u+1+e_v$, since the chosen components attach only at their
respective cut vertices. This distance is even. The parities of
the $e_v$ thus alternate around the cycle, proving the assertion.

\smallskip
\noindent\emph{Why $T$ is a path.}
All private vertices lie in the same class $A$ of the bipartition.
Write $B'$ for the other class, $a=w(A)$, $b=w(B')$ and
$h=(a+b)/s$. Suppose a spanning tree has three leaves $x,y,z$.
Each leaf is private, since its deletion leaves a spanning tree
of the remaining graph. Specifying $A\setminus\{y\}$ on $T$ at
$P_y$ fails, so $s(a-y)<sh$, or $y>a-h$. Likewise $z>a-h$. But
\[
                2(a-h)-s(h-b)=(s-2)(h+b)>0.
\]
Deleting the two leaves $y,z$ leaves a connected set touching
$P_x$ of weight $sh-y-z<sb$. It still contains all of $B'$,
which $P_x$ misses. Specifying $B'$ gives an enlargement.

Thus $H[T]$ has maximum degree at most two. Indeed, any three
edges incident with a vertex would extend to a spanning tree
with at least three leaves. A cycle as the whole graph would
make every vertex private, contradicting the parity assertion
for adjacent vertices. Hence $H[T]$ is an induced path with
private ends $x,z$ in $A$, and its length is even.

\smallskip
\noindent\emph{The weight inequalities and the length.}
The following two choices both fail the weight inequality.
\[
\begin{array}{c|c|c|c}
 \text{piece}&\text{vertices added}&\text{vertices specified}
       &\text{consequence}\\ \hline
 P_x&T&A\setminus\{x\}&s(a-x)<sh\\
 P_z&T\setminus\{x\}&B'&sb<a+b-x
\end{array}
\]
Each specified set misses the piece because the piece sees
only its own end. Together the inequalities give
$db<a-x<h$. Interchanging $x,z$ proves the second bound
in~\eqref{pathbounds}.

For an internal vertex $v$ leave $v$ uncoloured, and colour
the two intervals of $T-v$ alternately red and blue, starting
with red at $x$ and blue at $z$. The two colour classes are
stable and can each be specified on the \emph{whole} path,
including $v$ for connectivity. The red class misses $P_z$ and
the blue class misses $P_x$. Each class therefore weighs less
than $h$, so $sh-w_v<2h$. Summing over the $k$ odd positions,
all internal, gives
\[
       k(s-2)h<b<h/d,\qquad
       k<\frac{1}{(s-1)(s-2)}.
\]
For $s\ge p$ the identity $(p-1)(p-2)=1/4$ gives $k<4$.
This strict inequality leaves only lengths two, four and six.

\smallskip
\noindent\emph{Other contacts.}
If the first contact of a piece had odd index, the segment from
$x$ to this contact would give the same odd-path enlargement as
above, using $P_x$ and the piece in question. Apply the argument
from $z$ for the last contact. Finally, if a piece misses both
ends and the odd class, take the path with both ends removed.
It still touches that piece and has weight less than $sb$ by
$x+z>2(a-h)>s(h-b)$. We could specify the odd class, a contradiction.
\end{proof}

\subsection{Choosing the samples}

We return to the hypotheses of Proposition~\ref{step-exists}
and put $b=t^{1/100}$ as before. Recall that a random set $U$ is
$\gamma$-spread if $\Pr(D\subseteq U)\le \gamma^{|D|}$ for every fixed set $D$
in the ground set, as in Frankston, Kahn, Narayanan and Park~\cite{FKNP}.
Since every member of $\cD$ is stable, it suffices for us to verify
this inequality for stable sets $D$.

We use a variant of the connected domination argument of Caro, West
and Yuster~\cite[Section~2]{CWY}. We first sample a dominating set
meeting the neighbourhood of each active piece and then join its
components by adding at most two vertices at a time. To retain the
probability bound, we use $L$-connectivity to obtain many choices
at every step.

\begin{claim}\label{sample-connected}
There is a random nonempty connected set $U\subseteq C$ touching
every active piece such that
\begin{equation}\label{spread}
       \Pr(D\subseteq U)\le t^{-0.95|D|}
                    \quad\text{for every stable }D\subseteq C.
\end{equation}
\end{claim}

\begin{proof}
Sample each vertex of $C$ independently with probability
$t^{-0.96}$. Condition on the sample meeting the neighbourhood
in $C$ of every vertex of $C$ and every active piece. The minimum
degree in $H[C]$ is at least $L$, so this event has probability
at least $1-(n+t)\exp(-Lt^{-0.96})=1-o(1)$. The sample has at
most $m$ components, since one vertex from each gives a stable set.

As long as the sample is disconnected, divide its components into
two nonempty groups. Let $Z$ consist of all vertices of $C$ seeing
both groups. No sampled vertex is in $Z$, since there are no edges
between the two groups. If $|Z|\ge L/2$, add a uniformly chosen
vertex of $Z$ to the sample.

If $|Z|<L/2$, temporarily delete $Z$ from the ambient graph.
Every remaining vertex has a neighbour in exactly one of the two
groups, since the initial sample met every open neighbourhood. This defines two sides. Each
sampled vertex lies on the side of its own group, and each of
its remaining neighbours lies there too. Thus no edge across the
sides has a sampled endpoint.

Take a maximal matching of edges across the sides. Its ends together
with $Z$ separate the groups, since the ends meet every crossing
edge and neither the ends nor $Z$ meet the sample. The matching
therefore has at least $L/4$ edges. Add both ends of a uniformly
chosen matching edge to the sample and restore $Z$ to the ambient
graph.

In either case the addition joins at least two components.
Conditional on the history, it includes any given vertex with probability at most
$4/L$, and adds at most one vertex of a stable set $D$, since a
two-vertex addition consists of the ends of an edge. Assign
to each vertex of $D$ the round of its first inclusion, counting
the initial sample as round zero. For any assignment with $a$
vertices in round zero the probability is at most
$2t^{-0.96a}(4/L)^{|D|-a}$, where the factor two accounts for the
initial conditioning. Indeed, two vertices assigned to the same
positive round give probability zero, and otherwise we apply the
conditional bound at each prescribed round. Summing over
assignments to at most $m$ further rounds gives, for $D\ne\varnothing$,
\[
           \Pr(D\subseteq U)\le 2(t^{-0.96}+4m/L)^{|D|}
                         \le t^{-0.95|D|}.
\]
The empty set satisfies~\eqref{spread} as well.
\end{proof}

We require the first test on every small subset of the union
of the samples. For safety we allow one exception per active
piece. Thus for any two samples each piece is safe for at least
one of them, a fact we shall use repeatedly.

\begin{claim}\label{sample-many}
There exist $N=\lceil b^{30}\rceil$ pairwise disjoint nonempty
connected sets $U_1,\ldots,U_N\subseteq C$ touching every active
piece, with the following properties.
\begin{enumerate}
\item At each active piece all but at most one of the $U_j$ are safe.
\item Every subset of $W=\bigcup_j U_j$ of size at most $3m$
passes the first test.
\end{enumerate}
\end{claim}

\begin{proof}
Take independent copies of the sample of Claim~\ref{sample-connected}.
The probability of an intersection is at most $N^2nb^{-190}=o(1)$
by~\eqref{spread} for singletons. For any stable $D\subseteq C$,
assigning each vertex to a copy and using independence gives
\begin{equation}\label{union-spread}
         \Pr(D\subseteq W)\le (Nb^{-95})^{|D|}\le b^{-64|D|}.
\end{equation}

Fix an active piece. Each $E\in\cD$ is stable, so expanding
$b^{|E\cap U_j|}$ as a product over $E$ gives
\[
 \E H_E(U_j)
   =\sum_{\varnothing\ne D\subseteq E}
         (b-1)^{|D|}\Pr(D\subseteq U_j)
   \le(1+b^{-94})^{t^\beta}-1\le b^{-93}.
\]
Since $\Psi$ has mass at most one, the same bound holds for
$\E\Psi(U_j)$. The exclusion list has size at most $mb^8$.
By Markov's inequality and the singleton bound, the probability
of failing safety is at most $b^{-87}+mb^{8-95}\le b^{-85}$.
For this fixed piece the failures are independent over copies,
so the probability that some piece has two failures is at most
$tN^2b^{-170}=o(1)$.

For the first test we bound once and for all the contribution
of those $E\in\cD$ that meet $W$ at least twice. The remaining
contribution on a small set can then be bounded by singleton tests.
The incidence hypothesis gives
$\sum_E b^{-|E|}\le n\sum_{j\ge2}t^{\beta(j-1)}b^{-j}\le n$.
At most $n$ labels have ever been used, so $\mathcal U$ has
mass at most $n(1+b^{-18})$. By~\eqref{union-spread},
\[
 \E\sum_{E:\,|E\cap W|\ge2}\mathcal U_E b^{|E\cap W|}
 \le \sum_E\mathcal U_E\sum_{j\ge2}\binom{|E|}{j}b^{-63j}
 \le nb^{-124}.
\]
Indeed, when $|E\cap W|\ge2$ the sum of $b^{|D|}$ over subsets
$D\subseteq E\cap W$ of size at least two includes the term
$D=E\cap W$. Apply~\eqref{union-spread} to each $D$, using
$|E|\le t^\beta$. With probability $1-o(1)$
this entire contribution is less than $b^{-1}$. On that event
every nonempty $X\subseteq W$ of size at most $3m$ satisfies
\[
 \mathcal U(X)\le b^{-1}+3m\max_{v\in W}\mathcal U(\{v\})
       \le b^{-1}+3m\big(O(b^{-1}t^{7\beta})+b^{-10}\big)
       =o(\mu),
\]
by the singleton estimates of Claim~\ref{mark-safety}. This proves
the second property simultaneously for all the required sets.
\end{proof}

\subsection{The paths and their weights}

Fix samples as in Claim~\ref{sample-many}. On a new piece we may
mark any set of at most $2m$ vertices in $W$, by
Claim~\ref{mark-transfer}. At an old piece we may mark vertices
of a safe sample together with up to three further safe singletons
in $W$, subject to the same size bound, by Claim~\ref{mark-safety}.
For supplements outside $W$ we must also check the first test
on the combined marks.

Apply Claim~\ref{path} inside each $U_j$ to the family of active
pieces at which $U_j$ is safe. Indeed any enlargement in $U_j$
at such a piece would be regular, since we could mark just the
specified set. We obtain a singleton or a path $T_j$ touching all
pieces in this family. For any distinct $i,j$ the union
$T_i\cup T_j$ touches every active piece, since the two samples
cannot both be unsafe at the same piece. For each nonsingleton
path, minimality gives a private piece at each end in its safe
family. A piece of that family missing both ends needs two internal
even contacts with an odd contact in between, by Claim~\ref{path}.
This is possible only on six edges, and then its contacts are
precisely positions $2,3,4$.

Group the $T_j$ by length. On six edges we distinguish two cases
according to whether some piece in the safe family misses both
ends. Order each path starting at the lighter end, breaking ties
arbitrarily. We want to compare trials involving several paths, so we
also group together paths of nearly equal weights at corresponding
positions. At each position, use intervals with successive
endpoints in the ratio
$1+\delta^2/100$. Since $1/t\le w_v\le1$, each position requires
$O((\log t)^3)$ intervals. There are at most seven positions,
so there are $O((\log t)^{21})$ bins. As $N\ge t^{0.3}$ and
$(\log t)^{21}=o(t^{0.001})$, some bin contains at least
$t^{0.299}$ paths. Retain such a bin.

If these are singletons, two are adjacent since $\alpha(H)\le m$.
These two vertices together touch every active piece. On this
new piece specify the heavier vertex, which accounts for at least
half the weight and can be marked. Thus we have a regular step.
This finishes the case $s=p_0$, since $(p_0-1)(p_0-2)>1$ forces
every $T_j$ to be a singleton. Henceforth $s=p$, $d=p-1$, and
the paths have length two, four or six.

We record a useful \emph{two-vertex test}. If a piece sees $u$
and misses a neighbour $v$ of $u$, adding $u,v$ and specifying
$v$ would be regular whenever $d w_v\ge w_u$ and the mark $v$
passes the tests and avoids the piece's list. In particular, if
$u,v$ are adjacent, both are safe at a piece, and
$1/d\le w_v/w_u\le d$, then the piece sees both or neither.
Here the first test on a singleton follows from
Claim~\ref{mark-safety}.

\subsection{Light and heavy obstructions}

Suppose for a contradiction that Proposition~\ref{step-exists}
fails. For every proposed exceptional step meeting the mark and
graph requirements there is a \emph{bad obstruction}, one violating
\eqref{target} with $\Delta$ as in~\eqref{exchange-change}. This
holds for any choice of the $\lfloor t^{0.05}\rfloor$ further
exclusions permitted in that step.

We shall fix a path $T_0$ and consider two families of proposals,
one for each direction along $T_0$. In each family there is one
proposal per chosen piece private at the starting end, and its
marks contain $T_0$. For each direction we shall specify a weight
threshold and call a vertex \emph{heavy} if its weight exceeds
that threshold. A direction is \emph{light} if some proposal in
its family has a bad obstruction containing no heavy vertex.
In this definition take no further exclusions.

For a direction that is not light, fix any one of its proposals.
List the heavy vertices occurring in \emph{at least one} bad
obstruction to this proposal. The list must contain more than
$\lfloor t^{0.05}\rfloor$ distinct vertices. Otherwise choose
all of them as the further exclusions. A bad obstruction must
still exist by our contradiction hypothesis. It is also bad for
the original proposal and has no heavy vertex, contradicting the
choice of direction. The heavy vertices on the list may come
from different obstructions.

\begin{claim}\label{heavy-choice}
Suppose neither direction is light, each family has at least
$t^{0.245}$ pieces, and the odd class $A$ of $T_0$ has size at
most two. We can choose opposite pieces $P,Q$ and distinct heavy
vertices $v,w$ occurring in bad obstructions to their respective
proposals so that $v$ is safe at $Q$, $w$ is safe at $P$, and
$A\cup\{v,w\}$ contains no member of $\cD$.
\end{claim}

\begin{proof}
Independently on the two sides, choose a piece uniformly in the
family and then a vertex uniformly from its list of possible heavy
vertices. For fixed $v$ the probability that $v$ is unsafe
at $Q$ is
$O(t^{0.22-0.245})$ by Claim~\ref{mark-safety}, and likewise for
$w$ at $P$. Each of $A\cup\{v\}$ and $A\cup\{w\}$ passes the first
test by the definition of an obstruction. Thus, when $v\ne w$,
any forbidden subset of $A\cup\{v,w\}$ must contain both $v,w$.
For fixed $v$ the incidence bound for sets of sizes two through
four rules out at most
$1+\sum_{j=2}^4(j-1)t^{\beta(j-1)}=O(t^{3\beta})$ choices of
$w$, including the choice $w=v$. Even conditional on $Q$ the probability of
such a choice is $O(t^{3\beta-0.05})$. The sum of the failure
probabilities is $o(1)$.
\end{proof}

We treat the two-edge paths in Section~\ref{two}. The longer
paths will sometimes give rise to another family of two-edge
paths, for which we will use the same argument.

\section{The two-edge path}\label{two}

In this section we prove Proposition~\ref{step-exists} for paths
of length two. Throughout the section, $s=p$, $d=p-1$, $r=2p-4$ and
$\delta=1/\log t$. Suppose for a contradiction that no step is possible.

Consider an induced path $xyz$ and a piece seeing only $x$ on the
path. We propose to add $x,y$, specify $y$ and reserve $z$ for an
exchange. Every bad obstruction to this proposal is a stable set
of neighbours of $z$ missing both $x$ and $y$. If we start at $z$,
we can therefore add these neighbours together with $z,y$ and
specify them together with $y$, provided the mark tests permit it
and the piece at $z$ misses them. The main difficulty is to find
such a piece.

We use other paths of similar weights in two ways. They provide
many candidate pieces at the opposite end, and bound the weight
that we cannot transfer to those pieces. First we compare the
two directions when the obstruction can be divided into small
enough sets. If one vertex is too heavy for this argument, we
use that vertex itself as a second alternative.

Associate each path with a group of one or two samples whose union
contains it. A path is \emph{safe} at a piece if every sample in
its group is safe there. In Section~\ref{long} we use this convention
even when the path lies entirely in one of the two samples.
A piece is \emph{private} at an end of a path if that end is its
only contact on the path.

\begin{proposition}\label{two-path}
Suppose there are at least $t^{0.264}$ induced two-edge paths in
one weight bin, using disjoint groups of at most two samples each.
Suppose further that on each path both ends have private pieces
at which the path is safe, and that each piece at which the path
is safe sees at least one end. Then there is a step as in
Proposition~\ref{step-exists}.
\end{proposition}

\paragraph{Conventions for the trials.}
Until the end of this section, assume the hypotheses of
Proposition~\ref{two-path}. A trial describes a move we could
take if it satisfied all the requirements. In particular, a
connected new piece with legal marks and sufficient specified
weight must miss some active piece, since otherwise the step
would be regular. Conversely, once we have verified coverage
and legality, the weight inequality must fail.
Each active piece is unsafe on at most one path, so the four ends
of any two paths touch every active piece. When testing a regular
step we mark just the specified vertices. It will be convenient
to write its cost condition as
\[
                       w(Q\setminus I)\le d\,w(I).
\]

\subsection{Spare paths}

We first find a reference path $T_0$ and many other paths $T_h$
that can be used with it. The only edges we will need to prescribe
at the outset are those between their ends.

Temporarily normalise each path so that the sum of its end weights
is two. We use vertex names also for their weights. On a path $xyz$,
attaching $x,y$ to a private piece at $x$ and specifying $y$ gives
$x>dy$, since otherwise we could take a regular step. Specifying $z$ on the whole path gives $pz<2+y$.
These trials use only one safe singleton mark at a time, even
when the path uses two samples. Interchanging $x,z$, we obtain
\[
 y\le 1/d,\qquad
 \min(x,z)>2-(2+1/d)/p>0.71.
\]
Join two path indices when their lighter ends are adjacent, breaking
ties as in the binning. This graph has independence number at most
$m$. Hence some path $T_0=xyz$ has a set $\mathcal H$ of at least
$t^{0.26}$ neighbours $T_h=x_hy_hz_h$, where $xx_h$ is an edge.
Indeed, a graph of maximum degree $\Delta$ has a stable set of size
at least the number of vertices divided by $\Delta+1$.

From now on we measure \emph{all} weights in units of $(w_x+w_z)/2$.
We often denote a union of vertices and sets by listing its members.
The bin width gives
\[
 |x_h-x|+|y_h-y|+|z_h-z|\le (2+y)\delta^2/100<\delta^2.
\]

\begin{claim}\label{two-spares}
For each $h\in\mathcal H$ the only edges between the two pairs of
ends are $xx_h$ and $zz_h$. Moreover,
\begin{equation}\label{values}
 x+z=2,\qquad r-O(\delta^2)\le y\le 1/d,\qquad
 dy<\min(x,z)\le\max(x,z)<(2+y)/p.
\end{equation}
\end{claim}

\begin{proof}
Every end sees the opposite path. Otherwise the union of the two
paths is connected via $xx_h$ and we can specify that end and both
ends of the opposite path, since
$2(2.001+0.831)<p(1.999+0.709)$. Consequently we may delete either
centre and still have a connected set. Deleting $y_h$ and specifying
$x,z$ gives $2+x_h+z_h+y>2p$, proving the lower bound on $y$.

If an end misses both opposite ends, delete its own centre and
specify these three ends, again giving a regular step. Thus each end
sees at least one opposite end. The four ends cannot be connected,
as then we could specify $x,z$ on them. The graph on the four ends is bipartite, has no isolated
vertices and is disconnected. It must therefore consist of two
disjoint edges, one of which is $xx_h$.
\end{proof}

\paragraph{Private pieces at each end.}
Put $g=y-r$. In our units $2+y+2-2p=g$, so $g$ measures the
excess cost, up to the binning error, of taking $T_h$ and both
ends of $T_0$ while specifying the ends of $T_h$.
There are at least $|\mathcal H|$ private pieces at
$x$ on which $T_0$ is safe. To see this, consider a new piece on
$T_h\cup\{z\}$ specifying $x_h,z_h$. The cost condition holds, since
\[
 d(x_h+z_h)-y_h-z=x-g+O(\delta^2)>0.25
\]
by~\eqref{values}. Thus some active piece misses this set. It is
unsafe on $T_h$, hence safe on $T_0$, and sees $x$. It misses $y$,
since otherwise we could specify $z$ via the edge $yz$ by the
two-vertex test. The pieces so obtained are distinct for distinct
$h$. The same holds at $z$.

\paragraph{Averaging over spare paths.}
For a stable set $T\subseteq C$ define
\[
 T(h)=\{u\in T:u\text{ misses both }x_h,z_h\},\qquad
 \bar w(T)=\frac{1}{|\mathcal H|}\sum_{h\in\mathcal H}w(T(h)).
\]
Here missing a vertex includes being distinct from it. The set
$T(h)$ consists of the candidates in $T$ compatible with specifying
both spare ends. Once we
discard the paths meeting $T$, the complementary candidates can
instead help connect a trial through those ends.

A statement holds for \emph{typical} $h$ if it holds for all but
$O(t^{0.245})$ indices $h\in\mathcal H$. For any family
of stable sets indexed by $\mathcal H$, omitting these exceptional
indices changes the average weight by at most
\[
 O\big(t^{0.245}m t^{0.0002}/|\mathcal H|\big)=o(\delta),
\]
since all normalised vertex weights are at most $t^{0.0002}$.

We record how the mark tests will be used. Given a fixed set $F$ of
at most $3m$ vertices passing the first test in~\eqref{opt3-profile},
for typical $h$ we may mark any subset of $F\cup T_h$ of size at
most $2m$ on a new piece. Indeed we may omit the paths meeting $F$
and then apply transfer to the disjoint sets $V(T_h)$.
Likewise, if $R_h$ are distinct active pieces, then for typical $h$
the set $F$ avoids the exclusions at $R_h$ and satisfies the stronger
target bound there. Both assertions hold simultaneously for any
fixed number of choices of $F$.

\subsection{The two proposals}

\begin{figure}[tbp]
\centering
\begin{tikzpicture}[x=1cm,y=1cm,font=\small,
  dot/.style={circle,draw,fill=white,inner sep=0pt,minimum size=5.5pt},
  keep/.style={dot,fill=black}]
  \foreach \offset/\stage in {0/0,7.45/1}{
    \begin{scope}[xshift=\offset cm]
      \draw[thin,fill=black!6] (-1.15,0) ellipse (0.46 and 0.30);
      \node at (-1.15,0) {$P$};
      \draw[semithick] (-.69,0)--(0,0)--(1.55,0)--(3.1,0);
      \draw[semithick] (-.38,-.9)--(0,0)--(.38,-.9)
                        (2.72,-.9)--(3.1,0)--(3.48,-.9);
      \node[dot,label=above:$x$] at (0,0) {};
      \node[keep] at (-.38,-.9) {};
      \node[keep] at (.38,-.9) {};
      \node at (0,-1.26) {$U$};
      \node at (3.1,-1.26) {$V_x$};
      \ifnum\stage=0
        \node[keep,label=above:$y$] at (1.55,0) {};
        \node[dot,label=above:$z$] at (3.1,0) {};
        \node[keep] at (2.72,-.9) {};
        \node[keep] at (3.48,-.9) {};
        \node at (1.05,-1.85) {(a) Before the exchange};
      \else
        \node[dot,label=above:$y$] at (1.55,0) {};
        \node[keep,label=above:$z$] at (3.1,0) {};
        \node[dot] at (2.72,-.9) {};
        \node[dot] at (3.48,-.9) {};
        \node at (1.05,-1.85) {(b) After the exchange};
      \fi
    \end{scope}
  }
  \draw[->,thick] (4.12,-.42) -- (5.27,-.42);
\end{tikzpicture}
\caption{The exchange at $z$. Filled vertices belong to the current
stable set. Inserting $z$ deletes $y$ and the set $V_x$ of neighbours of $z$ still selected from
later steps on this label. The vertices of $U$ remain. Only the edges relevant to the
exchange are shown.}
\label{fig-exchange}
\end{figure}
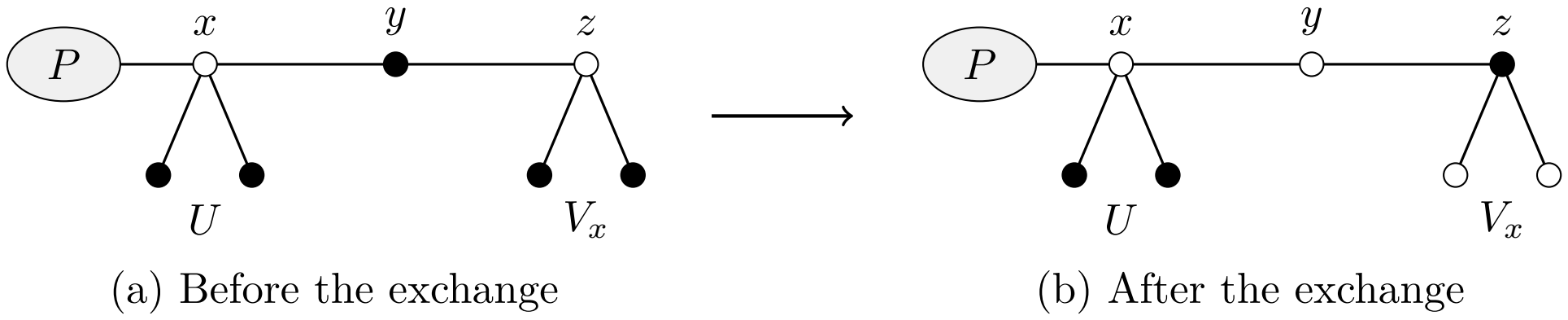

Fix a piece $P$ private at $x$ and safe on $T_0$. Take a stable
set $T\subseteq C\setminus V(T_0)$ whose vertices see $x$ and miss
$y,z$. Choose any subset $U\subseteq T$ missed by $P$. A proposal in direction $x$ has the following data.
\[
\begin{array}{ll}
 \text{Vertices added to }P & Q=\{x,y\}\cup U\\
 \text{Vertices specified now} & I=\{y\}\cup U\\
 \text{Vertices marked} & D=V(T_0)\cup T\\
 \text{Exchange reserved} & \text{insert }z\text{ and delete its selected neighbours}
\end{array}
\]
Only the neighbours present in the stable set on this label when
the exchange is made will be removed. In particular, all of $U$
survives this exchange. See Figure~\ref{fig-exchange}.

Every vertex of $U$ attaches through $x$, and $I$ is stable and
misses $P$. The alternative $z$ sees just $y$ in $I$. We require
$D$ to avoid the exclusions at $P$, pass the first test
in~\eqref{opt3-profile} and satisfy the stronger target bound
$\Psi(D)\le b^{-3}$. The stronger bound leaves room to append one
more safe vertex later. These requirements hold for
$T=U=\varnothing$ by the safety of the three singletons and the
first test on the sampled union. The size bounds hold since
$|T|\le m$.

\paragraph{Scoring a proposal.}
For each such $P$, choose $T=T_x$ and $U$ to maximise
\[
                  A_x=s_x+\tfrac12\bar w(T_x),
                  \qquad s_x=w(U).
\]
The first term is the weight specified along with $y$. The second
credits half the average weight compatible with the spare ends.
Among the vertices of $T$ only those in $U$ have to miss $P$,
which is why it is useful to allow $T$ to be larger. Define $T_z,s_z,A_z$
symmetrically. The factor $1/2$ will make the terms involving $T_x$
and $T_z$ cancel when we add the bounds for the two directions. The excesses
of the two costs over $p$ times the specified weights satisfy
\begin{equation}\label{excess}
          C_x=x-dy-ds_x>0,\qquad C_z=z-dy-ds_z>0,
\end{equation}
since otherwise we could take a regular step.

\paragraph{Why retain several proposals?}
We need high scores, but we must also be able to avoid pieces at
which a particular vertex is unsafe. On each side retain the $\lceil t^{0.245}\rceil$ pieces with largest
scores, breaking ties arbitrarily. We use the following consequence
of this choice. If $R_h$ are distinct eligible private pieces on
one side, then any retained score on that side is at least the
score of any proposal on $R_h$ for typical $h$. Indeed we need
only omit the $h$ for which $R_h$ ranks higher than the retained
piece. All scores are computed over the \emph{full} set $\mathcal H$,
even when some indices are omitted in a later comparison.

\paragraph{The weight required of an obstruction.}
Let $V_x$ be a bad obstruction to a retained proposal in direction
$x$. Its vertices see $z$ and miss $P,x,y,U$. The new weight credited
to this step after the exchange is
\[
           y+s_x+\big(z-y-w(V_x)\big)=z+s_x-w(V_x).
\]
The obstruction is bad precisely when
$(1-\delta)(x+y+s_x)>p(z+s_x-w(V_x))$. Rearranging gives
\begin{equation}\label{failure}
 w(V_x)>z-y-C_x/p+\delta(x+y+s_x)/p
             >z-y-C_x/p+\delta/3.
\end{equation}
Here $x+y>1.12$ by~\eqref{values}. In direction $x$ call a vertex
heavy if its weight exceeds
\[
                         K_x=z-g-10\delta^2.
\]
Use $K_z=x-g-10\delta^2$ in the other direction. As in
Section~\ref{paths}, a direction is light if some retained
proposal has a bad obstruction containing no heavy vertex.

\subsection{Comparing the two directions}\label{compare-ends}

Fix a bad obstruction $V_x$. We would like to use $V_x$ as the
set $T$ in the proposal at the other end. To count a vertex of
$V_x$ in $U$ as well, we need it to miss the piece chosen there.
Split $V_x$ according to whether a vertex sees a spare end.
Claim~\ref{two-comp} transfers the vertices that do, assuming
there is no heavy vertex. Claim~\ref{two-missed} bounds the weight
of the rest, even in the presence of a heavy vertex.

\begin{claim}\label{two-comp}
If $V_x$ has no heavy vertex, then for every retained proposal at $z$,
\begin{equation}\label{touch}
                  w(V_x)-\tfrac12\bar w(V_x)\le A_z+o(\delta).
\end{equation}
\end{claim}

\begin{proof}
Put $B=z/d-y>0$ locally. If we could specify more than $B$ extra
weight along with $y$ at a piece private at $z$, we would have a
regular step there. In the other direction $K_x$ bounds how much
weight we can add as connectors in the trial below. We have
$2B<K_x$, since
\[
  2B-K_x\le (2/d-1)(2+y)/p-y-r+10\delta^2<0
\]
by~\eqref{values}, the right hand side being decreasing in $y$.

For each $h$ with $T_h$ disjoint from $V_x$, put
$D=V_x\setminus V_x(h)$. If $w(D)\le B$, let $D'=D$.
Otherwise choose $D'\subseteq D$ with $B<w(D')\le K_x$.
Indeed we may take a single vertex of weight greater than $B$ if
one exists, and otherwise accumulate vertices until the weight
first exceeds $B$.

Consider a new piece on $T_h\cup\{x\}\cup D'$ specifying $x_h,z_h$.
It is connected since each vertex of $D'$ sees a spare end, and
\[
       d(x_h+z_h)-y_h-x\ge z-g-10\delta^2=K_x\ge w(D').
\]
Some active piece $R_h$ therefore misses this set. It is unsafe on
$T_h$, safe on $T_0$ and sees $z$. As it misses $x$, it misses $y$
by the two-vertex test. Thus the $R_h$ are distinct private pieces
at $z$.

The set $V(T_0)\cup V_x$ passes the first test by the definition of
an obstruction. For typical $h$ we may transfer it to $R_h$.
If $w(D')>B$, we could enlarge $R_h$ by $\{z,y\}\cup D'$
specifying $\{y\}\cup D'$, since $d(y+w(D'))>z$. This contradicts the absence of a regular step. Thus for typical
$h$ we must have $w(D)\le B$, so our rule chose $D'=D$ and $R_h$
misses all of $D$. We may now take $T=V_x$ and $U=D$ in the opposite
proposal at $R_h$. By the ranking of the pieces,
\[
 A_z\ge w(D)+\tfrac12\bar w(V_x)
      =w(V_x)-w(V_x(h))+\tfrac12\bar w(V_x)
\]
for typical $h$. The average of $w(V_x(h))$ is $\bar w(V_x)$,
so averaging subtracts one copy and restores half a copy of this
quantity. The exceptional indices cost $o(\delta)$, proving
\eqref{touch}.
\end{proof}

We next account for the vertices missed by both spare ends.
Here we can include the missed vertices of $T_x$ as well.

\begin{claim}\label{two-missed}
For any bad obstruction $V_x$ we have
\begin{equation}\label{miss}
           d\big(\bar w(V_x)+\bar w(T_x)\big)\le g+o(\delta).
\end{equation}
\end{claim}

\begin{proof}
The sets $V_x$ and $T_x$ are disjoint since only the latter sees
$x$, and their union passes the first test. For typical $h$ there
is no edge between $V_x(h)$ and $T_x(h)$. Indeed the two vertices
of such an edge, together with the four ends, form a connected set
touching every active piece. We could specify $x_h,z_h$ and the
heavier of the two vertices, since $d(x_h+z_h)>x+z$ and the lighter
vertex costs at most the weight of the heavier one. The marks pass
by transfer from $V_x\cup T_x$.

Now take $T_h$, $x,z$ and both missed sets, specifying $x_h,z_h$
and both sets. This is connected since the added vertices see
$x$ or $z$, and the same transfer applies. Consequently
\[
 d\big(w(V_x(h))+w(T_x(h))\big)
       < 2+y_h-d(x_h+z_h)=g+O(\delta^2).
\]
Averaging proves the claim.
\end{proof}

\paragraph{Cancellation of the average weights.}
Suppose both directions are light. Choose a proposal and a bad
obstruction without heavy vertices on each side. Adding the estimates
of Claims~\ref{two-comp} and~\ref{two-missed}, with respective
coefficients $1$ and $1/(2d)$, gives
\[
 w(V_x)\le s_z+\tfrac12\big(\bar w(T_z)-\bar w(T_x)\big)
                 +g/(2d)+o(\delta).
\]
Here and below we average each marked set over the same family
$\mathcal H$. Adding the reflected inequality cancels the two
averages, giving
\[
                 w(V_x)+w(V_z)\le s_x+s_z+g/d+o(\delta).
\]
The two bad obstructions, however, must satisfy~\eqref{failure},
so their total weight is greater than
\[
               2-2y-\frac{C_x+C_z}{p}+\frac{2\delta}{3}.
\]
Even without the last term this is at least the main term of our
upper bound. Indeed, substituting $C_x+C_z=2-2dy-d(s_x+s_z)$ gives
\[
 d\left(2-2y-\frac{C_x+C_z}{p}-s_x-s_z-\frac gd\right)
       =2r-y+\frac{C_x+C_z}{p}\ge0,
\]
where we used $2r=1/d\ge y$. Thus the two lower bounds
in~\eqref{failure} contradict the upper bound by
$2\delta/3-o(\delta)$. This is where the choice of $p$ enters
the comparison.

\subsection{A heavy vertex}

We have ruled out two light directions. By interchanging the end
names if necessary, we may assume that direction $x$ is not light.
This interchange is harmless because Claim~\ref{two-spares} gives
both matching edges. From here on $x$ need not be the lighter end.
Fix a retained proposal at $P$ and a heavy vertex $v$ in a bad
obstruction to it. We may append $v$ to the proposed marks, since
$v$ is safe at $P$, the first test holds by the obstruction
condition and the marks satisfy the stronger target bound.
If we add $x,y,z,U,v$ to $P$ and specify $y,U,v$, the only
unspecified vertices are $x,z$, of total weight two. The weight
test must fail, so $d(y+s_x+v)<2$. Together with heaviness this gives
\begin{equation}\label{cap}
                 z-g-10\delta^2<v<2/d-y-s_x.
\end{equation}

\begin{claim}\label{two-force}
For typical $h$ we have
\begin{equation}\label{force}
 v\sim z_h,\qquad v\not\sim x_h,\qquad y\sim x_h,
 \qquad \{x_h,z_h,x,v\}\text{ touches every active piece}.
\end{equation}
\end{claim}

\begin{proof}
In the trials on new pieces we transfer from $V(T_0)\cup\{v\}$.
We use the matching between the two pairs of ends given by
Claim~\ref{two-spares}.
If $v$ misses $z_h$, take $T_h,x,z,v$ specifying $x,z_h,v$.
This is a regular step, since by~\eqref{values} and~\eqref{cap},
\[
 d(x+z_h+v)-(z+x_h+y_h)
    \ge d\big(2+r+(d-1)y\big)-2-y-O(\delta^2)>0.28.
\]

Any private piece at $z$ safe for $T_0$ and $v$ must see $v$.
Otherwise we could add $z,y,v$ and specify $y,v$, since
$d(y+v)>z$ by~\eqref{cap}. For typical $h$ every piece missing
$x_h,z_h$ is safe for $v$. Indeed each such piece is unsafe on
$T_h$, hence arises for only one $h$, and $v$ is unsafe at only
$O(t^{0.22})$ pieces. A piece missing $x_h,z_h,x$ is safe on
$T_0$, sees $z$ and misses $y$ by the two-vertex test. Thus it
sees $v$, as required.

Fix a private piece at $z$ safe for $T_0$ and $v$, which exists by
the count of private pieces. For typical $h$ it misses $x_h$ and
$P$ sees $x_h$, by the two-vertex test on $xx_h$. The first piece
sees $v$ and $P$ misses $v$. If $vx_h$ were an edge, specifying
the heavier of its ends from the piece seeing only the lighter one
would give a regular step.

Finally $y$ sees at least one of $x_h,z_h$. Otherwise we could
specify $y,x_h,z_h$ on the four ends together with $y$. If $y$
sees only $z_h$, take $x,x_h,y,z_h,v$ and specify $x_h,y,v$.
The set touches every piece by the assertion just proved, and
$d(x_h+y+v)\ge d(2+r)-O(\delta^2)>2.8>x+z_h$.
This proves~\eqref{force}.
\end{proof}

\paragraph{Why the opposite direction is light.}
Suppose direction $z$ is not light either. Choose opposite
pieces $P,P'$ and heavy vertices $v,u$ respectively by
Claim~\ref{heavy-choice}. The piece $P$ sees $u$ and $P'$ sees $v$
by the preceding proof, so $u,v$ are nonadjacent by the two-vertex
test. Also $\{y,u,v\}$ passes the first test since it contains no
forbidden set. Choose $h$ typical for both applications of
Claim~\ref{two-force}, with $u,v$ safe at every piece missing
$x_h,z_h$. The set $x_h,z_h,y,u,v$ is connected, since $y$ sees
both spare ends and $u,v$ see $x_h,z_h$ respectively. Any piece
missing $x_h,z_h,y$ sees $x$ or $z$ and must see $u$ or $v$ by
the same enlargements as in the claim. For example, a piece seeing
$z$ and missing $y,v$ could specify both of the latter via $z$
because $d(y+v)>z$. Thus we could specify $y,u,v$ on the new
piece, since
\[
                 d(y+u+v)\ge d(2+2r-y)-O(\delta^2)>2.3.
\]

This contradiction proves that direction $z$ is light.

\subsection{A second exchange}

In our first proposal $v$ was a particularly expensive neighbour
to delete when inserting $z$. We will instead include $z$ as a
connector and reserve $v$ for insertion. We first need a bound
on the relative weights of $x$ and $y$ to check the new trials.

Fix a retained proposal at $z$ with a bad obstruction $V_z$
containing no heavy vertex. Put
\[
                L_1=\bar w(T_x),\qquad f=(v-z+g)/d.
\]
For either $R=T_x$ or $R=V_z$, each vertex of $R$ sees $x$.
Consider a new piece on $T_h,x,v,R(h)$ specifying $x_h,z_h,R(h)$. For typical $h$
this is connected and touches every piece by~\eqref{force}, and
the marks pass by transfer from $R$. Thus
\[
 d\,w(R(h))<x+v+y_h-d(x_h+z_h)=df+O(\delta^2).
\]
Averaging gives $L_1,\bar w(V_z)\le f+o(\delta)$. The lower bound in~\eqref{failure} in direction $z$ uses
$x-y-C_z/p=x-(z+y)/p+ds_z/p$. For the upper bound we can use
Claim~\ref{two-comp} because $V_z$ contains no heavy vertex.
Together these give
\[
 x-\frac{z+y}{p}\le w(V_z)
       \le s_x+\tfrac12\big(L_1+\bar w(V_z)\big)+o(\delta).
\]
Consequently
\begin{equation}\label{littleM}
           M:=x-\frac{z+y}{p}-s_x-\frac{f+L_1}{2}\le o(1).
\end{equation}

By~\eqref{cap}, $s_x+df<2/d-r-z$ and $f\ge-o(1)$.
Thus $s_x+(f+L_1)/2\le 2/d-r-z+o(1)$.
Substituting in~\eqref{littleM} and using $x+z=2$ gives
\[
                     x-y\le 2-p(2+r-2/d)+o(1)<0.34.
\]
Since $v<2/d-y$ and $g\le r$, this implies
\begin{equation}\label{space}
 x+v+\max\{x/d-y,g/d\}
     \le 2/d+0.34+\max\{0.34/d,r/d\}<2d-0.03.
\end{equation}

\paragraph{Changing the alternative.}
We now use $v$ as the alternative in a new proposal at $P$.
Add $x,y,z,U$, specify $y,U$, and mark $V(T_0)\cup T_x\cup\{v\}$.
This time we insert $v$ while keeping $y$, since $v$ misses
$P,y,U$ and sees $z$. For clarity write $W'$ for a bad obstruction to this second
proposal. Its vertices see $v$ and miss $P,x,y,z,U$.

\begin{claim}\label{two-second}
We have
\begin{equation}\label{second}
                 w(W')\le f+g/d-2L_1+o(1).
\end{equation}
\end{claim}

\begin{proof}
Fix a typical $h$ and put $R=T_x(h)$. The marks for the trials
on new pieces below pass by transfer from $W'\cup T_x\cup\{z\}$,
which passes the first test by the definition of $W'$.

No $w\in W'$ sees $x_h$. Indeed $P$ sees $x_h$ by the two-vertex
test, and $x_h$ sees $y$ by~\eqref{force}. Thus if $wx_h$ is an
edge, adding $x_h,y,w$ to $P$ and specifying $y,w$ gives
$w<x_h/d-y$. Here both $y,w$ are safe at $P$. But then the new
piece $x,x_h,w,v,z_h$ specifying $x_h,z_h$ is regular
by~\eqref{force} and~\eqref{space}, a contradiction.

Partition $W'$ into the set $W'_0$ missing $z_h$ and the set $W'_1$
seeing $z_h$. We wish to specify $R$ twice, once with each part,
using the following two trials.
\[
 \begin{array}{c|c}
 \text{new piece}&\text{specified vertices}\\ \hline
 T_h,x,v,W'_0,R & x_h,z_h,W'_0,R\\
 T_0,x_h,z_h,W'_1,R & x_h,z,W'_1,R
 \end{array}
\]
The first touches every piece by~\eqref{force}, the second by
the two pairs of ends. Both are connected, since $W'_0$ sees $v$,
$W'_1$ sees $z_h$ and $R$ sees $x$ vertex by vertex.

It remains to check that $W'$ is anticomplete to $R$, the two
sets being disjoint since $W'$ misses $x$. First use the second
trial without $R$. Its specified set is stable, so
\[
       d\,w(W'_1)< x+y+z_h-d(x_h+z)=g+O(\delta^2).
\]
Suppose there is an edge $uw$ with $u\in R$ and $w\in W'$.
Consider $x,x_h,u,w,v,z_h$, which is connected and touches every
piece by~\eqref{force}. If $w\in W'_0$, specify $x_h,z_h$ and
the heavier of $u,w$. This is regular since $x+v<d(x_h+z_h)$
by~\eqref{space}. If $w\in W'_1$, specify $x_h,z_h,u$. This is
again regular, since
\[
               x+v+w\le x+v+g/d+O(\delta^2)<d(x_h+z_h).
\]
This proves the required stability.

The failure of the cost condition in the two trials now gives
\[
 \begin{aligned}
 d\big(w(W'_0)+w(R)\big)&<x+v+y_h-d(x_h+z_h)=df+O(\delta^2),\\
 d\big(w(W'_1)+w(R)\big)&<x+y+z_h-d(x_h+z)=g+O(\delta^2).
 \end{aligned}
\]
The two parts of $W'$ appear once each, whereas $R=T_x(h)$
appears twice. Adding, dividing by $d$ and averaging over $h$
therefore gives $w(W')+2L_1\le f+g/d+o(1)$, as required.
\end{proof}

\begin{proof}[Conclusion of the proof of Proposition~\ref{two-path}]
The excess cost of the second proposal is $2-dy-ds_x$ and the
exchange gains $v-w(W')$. Thus failure of~\eqref{target} and
Claim~\ref{two-second} give
\[
             A:=v-\frac{2-dy-ds_x}{p}-f-g/d+2L_1\le o(1).
\]
We now have two upper bounds, $A\le o(1)$ and $M\le o(1)$
from~\eqref{littleM}. To see how to combine them, write
$H_v=2/d-y-s_x-v$, positive by~\eqref{cap}. In $A+\lambda M$
the coefficient of $H_v$ after eliminating $f$ and $v$ is
$(1+\lambda/2)/d-1$. Taking $\lambda=4d-2=2\sqrt2$ makes this
coefficient one and leaves a positive coefficient of $L_1$.
Substituting $z=2-x$, $g=y-r$, $df=v-z+g$ and grouping the
terms using $C_x=x-dy-ds_x$ gives
\[
\begin{aligned}
 A+2\sqrt2 M
   ={}&H_v+\frac{26\sqrt2-22}{7}\,C_x\\
    &+\frac{(22\sqrt2-31)(2\sqrt2-y)+(23-10\sqrt2)s_x}{7}
       +(2-\sqrt2)L_1 .
\end{aligned}
\]
Both terms on the first line are positive by~\eqref{cap}
and~\eqref{excess}. The second line exceeds $0.02$ since
$y\le1/d$ and $s_x,L_1\ge0$. This contradicts
$A+2\sqrt2 M\le o(1)$ and completes the proof.
\end{proof}

\section{Four and six edges}\label{long}

We now complete the proof of Proposition~\ref{step-exists} by
considering paths of length four and six. As in Section~\ref{two},
we propose to add all but the last vertex of the path, specify the
vertices in odd positions and reserve the last vertex as an
alternative to its predecessor.

For these two lengths it suffices to find one light direction.
The key observation is that at the opposite end we can test the
same part of an obstruction twice, once on all but one vertex of
the path and once on the last edge alone. The second test singles
out the odd vertex lost in the exchange.

We proceed in three stages. First we make the contact pattern of
each piece consistent across paths and show that the ends suffice
to touch all the relevant pieces. Next we produce many pieces
private at the far end, even when we impose additional restrictions
on what they must miss. Finally we choose a direction and use the
two tests to bound the loss in the exchange.

\subsection{Contacts on the paths}

Write the paths in the bin as
\[
 T_i=x_i y_i u_i Y_i z_i
 \qquad\text{or}\qquad
 T_i=x_i y_i c_i v_i C_i Y_i z_i .
\]
Number the positions starting at zero. The two possible moves
from the left are shown below, with the index suppressed.
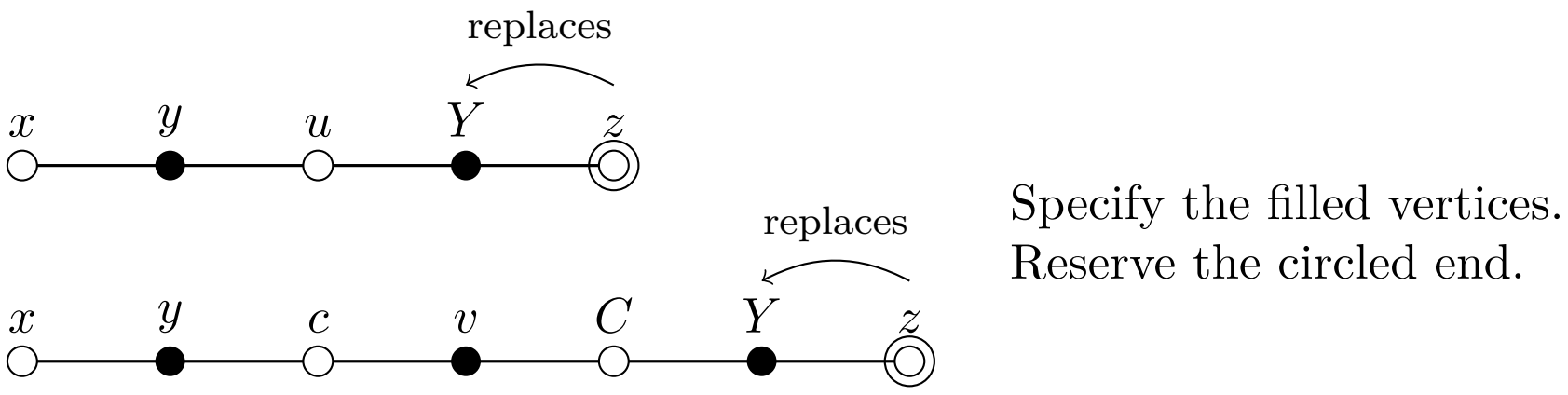
\begin{center}
\begin{tikzpicture}[x=1.05cm,y=1cm,font=\small]
\foreach \yy/\last/\names in {0/4/{x,y,u,Y,z},-1.39/6/{x,y,c,v,C,Y,z}}{
 \begin{scope}[yshift=\yy cm]
  \draw[semithick] (0,0)--(\last,0);
  \foreach \name [count=\i from 0] in \names {
   \ifodd\i\relax
     \fill (\i,0) circle(3pt);
   \else
     \draw[fill=white] (\i,0) circle(3pt);
   \fi
   \node[above=2pt] at (\i,0) {$\name$};
  }
  \draw (\last,0) circle(5pt);
  \draw[->] (\last,.57) to[bend right=28] node[above,font=\scriptsize]{replaces}
              ({\last-1},.57);
 \end{scope}
}
\node[align=left,anchor=west,font=\small] at (6.55,-.47)
 {Specify the filled vertices.\\ Reserve the circled end.};
\end{tikzpicture}
\end{center}
As before, a vertex name can also denote its weight. For now normalise
each path separately to have total weight $p$, so that $h=1$ in
Claim~\ref{path}. Let $a,b$ be the weights of its even and odd classes,
respectively, starting at position zero. Thus $b$ denotes the odd
weight in this section. Set
\[
 E=x+z,\qquad u=a-E,\qquad g=E-p(a-1)=p-da-u .
\]
Thus $u$ is the total weight of the internal even positions,
a single vertex on four edges and $c+C$ on six. The expression
$g=p+E-pa$ is the excess cost of the path together with two extra
connectors of weights $x,z$ when we specify the even class.
By~\eqref{pathbounds},
\begin{equation}\label{long-basic}
 b<1/d,\qquad a>p-1/d,\qquad a-1<x,z<p(a-d),\qquad u<2-a .
\end{equation}
Indeed, $db<a-x<1$ implies $b<1/d$ and
$a-1<x<a-db=p(a-d)$, and the same is true of $z$. Subtracting
$x+z>2(a-1)$ from $a$ gives the bound on $u$. Each internal
vertex also weighs more than $p-2$.

In the units of any one path, the weights at corresponding positions
of all paths in the bin differ by less than $10^{-8}$. We use
$\epsilon=10^{-5}$ to allow for these differences.

\paragraph{Making contacts agree.}
We first arrange that the contacts of a piece are the same on all
retained paths safe for it. At a given position, join two indices
if the vertices in that position are adjacent. The resulting graph
has independence number at most $m$. Choose an index of maximum
degree and retain only its neighbours, keeping the vertex at the
chosen position of the discarded path as a \emph{spare}. By the same greedy
bound as in Section~\ref{two}, we retain at least a fraction
$1/(2m)$ of the indices.
Make two such choices at each position. At most fourteen choices leave
at least $t^{0.292}$ paths, and all the spares come from distinct
discarded paths.

At each position, at least one spare comes from a sample safe for
the piece in question. This spare is adjacent to every retained
vertex at that position. The two-vertex test therefore gives the
asserted agreement of contacts, since the weights are comparable.
The same argument includes each spare whose sample is safe for the
piece. We refer to this agreement as \emph{alignment}. In particular,
suppose a piece sees position $i$ on one retained path safe for
it. If a trial contains position $i$ from two distinct retained
paths, that piece must touch the trial, since at most one of the
two samples can be unsafe. The same observation applies when one
of the representatives is a spare at that position.

We use the following consequence of testing both parity classes
of a prefix.
\begin{claim}\label{long-prefix}
If a piece safe on a path misses $x$ and has first contact $q$
when read from $x$, then $d^2x<pq$.
\end{claim}
\begin{proof}
By Claim~\ref{path}, $q$ has even index. In the prefix up to $q$
let $e$ be the weight of the even vertices other than $q$ and $o$
the weight of the odd vertices. Try specifying the former on the
whole prefix and the latter on the prefix with $x$ deleted. Both
additions are connected and touch the piece at $q$ alone. Hence
\[
 de<o+q,\qquad do<e+q-x.
\]
Multiply the first inequality by $d$ and use the second to
eliminate $do$. Since $e\ge x$, this gives
$d^2x\le(d^2-1)e+x<(1+d)q=pq$.
\end{proof}

\paragraph{A piece missing both ends.}
Suppose a safe piece misses both ends of a path. Its first and
last contacts have even indices and there is an odd contact between
them by Claim~\ref{path}. Thus the path has six edges and the
contacts are precisely $c,v,C$. Applying Claim~\ref{long-prefix}
from both ends gives $d^2 E<pu$, whence
\[
 u>\frac{d^2a}{p+d^2}=\frac{d^2a}{pd+1}>0.39a .
\]
In particular $g<-0.02$. For $a\le1.40$ combine
$E<2p(a-d)$ with $g=E-p(a-1)$ to get $g<p(a-2d+1)$.
For $a>1.40$ use $g=p-da-u<p-(d+0.39)a$. This strict saving
will let us afford the two connectors, provided we can arrange
for the central triple to be represented on two distinct samples.

Fix such a path and three pieces seeing, respectively, just $x$,
just $z$ and just the central triple on it. Discard this path
and the at most three other paths unsafe for one of these pieces.
By alignment the three contact sets persist on every remaining path.
No central vertex of any remaining path is adjacent to any end.
Indeed $c,C<2-a-(p-2)$ and $v<1/d-2(p-2)$, so each central
vertex weighs less than $0.42$ and each end more than $0.375$.
The piece seeing the central triple could specify the end across
such an edge. Also $x_i$ misses $z_j$ for any $i,j$, since one
of the two private pieces could specify the heavier endpoint
across the edge.

There is no edge $c_i C_j$ for $i\ne j$. Otherwise
\[
                   x_i,y_i,c_i,C_j,Y_j,z_j
\]
form a connected set touching every piece safe on both paths.
Indeed such a piece sees an end or the central triple, and its
contacts agree on the two paths. We may apply Claim~\ref{path}
inside this set, since any enlargement uses marks in one safe
sample and at most three safe singletons from the other.
The three fixed pieces have disjoint contact sets on these six
vertices. This rules out a singleton and also a path of at most
four edges, since the two ends of such a path must cover the
family. There are only six vertices available, so a six-edge path is
impossible as well. This contradicts Claim~\ref{path}.

Choose an edge $v_i v_j$, possible by the independence bound.
If $c_i$ sees $v_j$, take
\[
                    x_i,y_i,c_i,v_j,C_j,Y_j,z_j
\]
and specify the four even positions. If $C_i$ sees $v_j$, use
the reflected construction. If neither holds, take $T_i$ and
$v_j$, specifying the even class of $T_i$ and $v_j$. The specified
sets are stable by the nonedges just proved and the fact that
each $T_i$ is induced.

In each case add a spare of each end type as a connector.
Each spare is adjacent to the retained vertex in its end position.
There are now two distinct samples representing each end type,
and two representing the central triple. Any piece missing both
end types sees all three central positions on each path safe for
it, so one central vertex from each of two samples suffices.
By alignment every active piece is touched.
The marks lie in the sampled union. In the first two cases the
cost minus $p$ times the specified weight is at most
$p+E-pa+\epsilon=g+\epsilon$. In the last case specifying the
additional vertex $v_j$ only improves this bound. Thus we have
a regular new piece, a contradiction.

\subsection{Paths covered by their ends}

Every piece safe on a retained path now sees at least one end.

\paragraph{Removing shortcuts on four edges.}
For four edges we may also assume that no edge between retained
paths joins positions differing by at least two. Indeed, such
an edge joins a prefix of one path to a suffix of the other to
give a connected set of at most four vertices. Its two ends cover
all pieces safe on both paths by alignment. Claim~\ref{path}
applies as before, giving a singleton or a two-edge path. In the
latter case each end is private for some piece safe on both
samples, and every such safe piece sees an end. Indeed, a piece
missing both ends would need two distinct internal even contacts
with an odd contact between them.
If there is a matching of at least $t^{0.28}$ such pairs, group the
resulting shorter paths by length and weight bin. Since there are
only $O((\log t)^9)$ groups, one contains at least $t^{0.279}$ paths.
Associate each path with its original pair of samples. The singleton
argument of Section~\ref{paths} or Proposition~\ref{two-path} then
applies, with safety required on both samples of the pair. Otherwise take a maximal matching of these pairs and discard
its endpoints. Fewer than $2t^{0.28}$ indices are discarded and
no such pair survives, since a disjoint pair would extend the
matching.

\paragraph{Fixing the reference path.}
Choose a path $T_0$ with at least $t^{0.27}$ neighbours in each
of the two graphs on indices defined by adjacency at an end.
Indeed in each graph fewer than $m(1+t^{0.27})$ indices have
smaller degree, by greedy colouring and the independence bound.
We now omit subscripts on $T_0$ and use its units for all weights.
For the direction starting at $x$ fix a spare $x_*$ and restrict
attention to indices $j$ with $z_j$ adjacent to $z$. The other
direction is defined by reflection.

The set $T_j\cup\{x_*,z\}$ is connected and touches every piece,
since each end type occurs on two distinct samples. Specifying
the even class of $T_j$ would cost $g$ in excess of $p$ times
its weight, up to the binning error. Hence
\begin{equation}\label{long-gap}
                         g>-\epsilon .
\end{equation}
Put
\[
 L_0=p(d-1),\quad \xi=L_0/d,\quad K=z-g,\quad H=a/d-b,
 \qquad B=z+u-db,\quad B'=x+u-db .
\]
Here $H$ and $B$ denote numbers. The
quantity $H$ will bound the weight of a single obstruction vertex.
The quantities $B'$ and $B$ are the excess costs of specifying the
odd class when we omit $z$ and $x$, respectively. Deleting the
connector $z$ from the preceding trial leaves room for additional
weight about $K=z-g$. By~\eqref{pathbounds},
\[
 B=K-L_0>0,\qquad B'=x-g-L_0>0 .
\]
In particular $x,z>L_0-\epsilon$. We record the bounds
\begin{equation}\label{long-range}
 2d-1-\epsilon<a<2/d+\epsilon,\qquad
 g<0.302,\qquad B<0.552,\qquad 2B/d<K-\epsilon .
\end{equation}
Indeed $g<p(a-2d+1)$ and $g=p-da-u<2-da$ give the bounds
on $a$ by~\eqref{long-gap}. The lower bound on $a$ then gives
$g<2-d(2d-1-\epsilon)<0.302$. Also
$B=p(a-d)-x<p(2/d-2d+1)+4\epsilon<0.552$, and
$(2/d-1)B<L_0-\epsilon$.

\paragraph{The direction for six edges.}
Take $x\le z$. Since $u>2(p-2)$, we have
$a<(4-p+\epsilon)/d<1.49$. Thus
\begin{equation}\label{long-six}
 K-H=\xi a-x\ge(\xi-1/2)a+u/2>0.018 .
\end{equation}
Moreover, any piece safe on $T_0$ missing $x$ sees only $z$ there.
Indeed $u=p-da-g<0.50005$ by~\eqref{long-gap} and~\eqref{long-range},
so $c,C<u-(p-2)<0.294$. Neither can be a first contact by
Claim~\ref{long-prefix}, since $d^2x/p>d^2(L_0-\epsilon)/p>0.301$.

\paragraph{Producing private pieces.}
In the rest of this section we consider only private pieces
at which $T_0$ is safe. We shall need many such pieces even after
adding some connectors to a proposed new piece. The following construction gives us this flexibility. Its first
trial, with both end connectors, touches every piece. In the
second we omit $z$ and keep enough specified weight to afford
additional connectors later. Any piece still missed will be
private at $z$.

\begin{claim}\label{long-trials}
For the direction just chosen on six edges, and for either
direction on four edges, there are at least $t^{0.26}$ disjoint
paths $S_j$ of the original length, with even classes $A_j$,
and sets $F_j$ of at most one additional vertex, as follows.
\begin{enumerate}
\item $S_j\cup\{x_*,z\}$ is connected and touches every active
piece. Its weight minus $p\,w(A_j)$ is at most $g+\epsilon$.
\item The set $M_j=S_j\cup\{x_*\}\cup F_j$ is connected, and
$I_j=A_j\cup F_j$ is stable and passes the mark tests for a new
piece. Moreover $p\,w(I_j)-w(M_j)\ge K-\epsilon$.
\item Every piece missing $M_j$ is private at $z$ and unsafe
on $T_j$. In particular no piece misses two of the $M_j$.
\end{enumerate}
\end{claim}
\begin{proof}
For six edges take $S_j=T_j$ and $F_j=\varnothing$. On four
edges we need extra care because a piece missing $x$ might see
the middle vertex $u$ as well as $z$. We will represent either
$u$ or $Y$ on a sample distinct from the one supplying the final
$z$-vertex. Take a maximal matching in the graph on the indices
under consideration joining $i,j$ when $Y_iY_j$ is an edge. At most $m$ indices are
unmatched, leaving at least $t^{0.26}$ pairs. For each pair
choose an order $i,j$ and use the first applicable row below.
\[
\begin{array}{c|c|c}
 \text{condition}&\text{path}&\text{additional set}\\ \hline
 Y_i u_j\text{ is an edge}&x_j y_j u_j Y_i z_i&\varnothing\\
 Y_i z_j\text{ is an edge}&x_i y_i u_i Y_i z_j&\varnothing\\
 \text{otherwise}& x_j y_j u_j Y_j z_j&\{Y_i\}
\end{array}
\]
The subscripts in the table refer to the original pair. After
choosing a row, relabel within the pair if necessary so that
$j$ is the index supplying the final vertex. Thus in the first
row we interchange $i$ and $j$. In the last row $Y_i$ sees $Y_j$ and
misses the even class, by the choice of row and the absence of
edges skipping positions. The same absence gives stability of
the even class in the first two rows.

Each path starts at a neighbour of $x_*$ and ends at a neighbour
of $z$. Adjoining both vertices therefore gives the first
assertion by alignment and the weight bin. Deleting $z$ increases
the difference $p\,w(A_j)-w(S_j\cup\{x_*,z\})$ by $z$, and
adding and specifying $F_j$ can only increase it further. All
marks are in the sampled union, proving the second assertion.

A piece missing $M_j$ sees $z$ by the first assertion. Since
two samples represent the $x$-end in $M_j$, it must be unsafe
on $T_j$ and safe on $T_0$, where it misses $x$. On six edges
we have already proved that it sees only $z$. On four edges
its first contact, if different from $z$, must be $u$. In that
case it also sees $Y$. Otherwise adding $y,u,Y$ and specifying
$y,Y$ would be regular, since $db-u=L_0+g>0$. In either of the first two rows $u$ is represented on the
other, safe sample. In the last row the additional vertex at
position $Y$ lies on that sample.
Alignment gives a contact in every case, a contradiction.
\end{proof}

Since $K-\epsilon>0$, some piece must miss each $M_j$, or we
would have a regular new piece. This gives at least $t^{0.26}$
private pieces at $z$. On four edges we also have as many at $x$,
by reflection.

\subsection{Finding a light direction}

On six edges, minimality of $T_0$ gives at least one piece private
at $x$ in its safe family. On four edges we have many such pieces
at both ends. For each piece $P$ private at $x$ in this family,
propose adding $T_0-z$, specifying the odd class and marking all
of $T_0$. The alternative
$z$ replaces $Y$. The excess cost before the exchange is
\[
                 w(T_0-z)-pb=x+u-db=B'.
\]
Take the threshold $K-\epsilon$ in this direction. On four edges
make the reflected proposals at $z$, with threshold $x-g-\epsilon$.

\begin{claim}\label{long-light}
One of these directions is light.
\end{claim}
\begin{proof}
Let $v$ be any vertex of a bad obstruction to the proposal at
$P$. In this proof $v$ thus denotes a vertex outside $T_0$.
It sees $z$, misses $P$ and $T_0-z$, is safe at $P$ and passes
the first test together with $T_0$. Thus we can try adding
$T_0\cup\{v\}$ to $P$, specifying the odd class and $v$.
This gives $d(b+v)<a$, or $v<H$. On six edges~\eqref{long-six}
now proves the claim.

\smallskip
\noindent\emph{What a heavy vertex must see on four edges.}
Suppose that the path has four edges and that $v$ is heavy, so
$v>K-\epsilon$. Any piece $Q$ private at $z$ at which $v$ is
safe must see $v$. Otherwise we could add $(T_0-x)\cup\{v\}$ to
$Q$, specifying $y,Y,v$, since $dv>B$ by $K=B+L_0$. There are
such pieces $Q$, as only $O(t^{0.22})$ fail safety. For any one
of them, $v$ misses every $x_i$ on a path safe for both $P,Q$.
Indeed $P$ sees $x_i$ and misses $v$, while $Q$ sees $v$ and
misses $x_i$. Across an edge one of them could specify the
heavier vertex.

Next, $v$ sees all but $O(1+t^{3\beta})$ of the $z_j$ adjacent
to $z$. To see this, take also $x_i$ adjacent to $x$, using
distinct indices and avoiding paths containing $v$. The set
$T_0\cup\{x_i,z_j,v\}$ is connected and touches every piece by
alignment. If $v$ misses $z_j$, we can specify $x,u,z_j,v$,
since $z_j$ misses $x,u$ by the absence of edges skipping
positions. The excess cost is at most $g-dv+\epsilon<0$,
as $dv>d(L_0-\epsilon)>0.54$. For the mark tests we need
only exclude forbidden subsets of $\{x,u,z_j,v\}$. Each must
contain $z_j$, since $T_0\cup\{v\}$ passes the first test.
Each also contains one of the three fixed vertices, so the
incidence bound rules out only $O(t^{3\beta})$ indices $j$.
This proves the assertion.

\smallskip
\noindent\emph{Combining heavy vertices from opposite ends.}
Suppose neither direction is light. Apply Claim~\ref{heavy-choice},
using the two families
of size at least $t^{0.26}$. We obtain pieces $P,Q$ private at
$x,z$ and heavy vertices $v,w$ of their respective obstructions,
with $v$ safe at $Q$, $w$ safe at $P$ and no forbidden subset
of $\{y,Y,v,w\}$. Thus $P$ sees $w$ and $Q$ sees $v$. The
two-vertex test gives that $v,w$ are nonadjacent.

Choose distinct indices $i,j$ safe for $P,Q$, avoiding the paths
containing $v,w$, such that $x_i$ sees $x,w$ and $z_j$ sees $z,v$.
The preceding assertion and its reflection leave at least
$t^{0.27}-O(1+t^{3\beta})$ choices on each side. Impose two more
conditions. First, for every piece at which $v$ or $w$ is unsafe,
avoid its one possible unsafe index. This costs $O(t^{0.22})$
indices. Second, require that
\[
       \{y,Y,X,Z\}\quad\text{contains no forbidden set for all }
       X\in\{x_i,w\},\quad Z\in\{z_j,v\}.
\]
Choosing $i$ first and $j$ second excludes $O(t^{3\beta})$
further choices at each stage by the same incidence bound.

Start a new piece with $y,u,Y$, specifying $y,Y$. Choose one
row on each side according to the indicated adjacency.
\[
\begin{array}{ccll}
\text{side} & \text{condition} & \text{add} & \text{specify}\\ \hline
x & x_i\sim y & x_i,w & X=w\\
x & x_i\not\sim y & x_i,x & X=x_i\\[2pt]
z & z_j\sim Y & z_j,v & Z=v\\
z & z_j\not\sim Y & z_j,z & Z=z_j
\end{array}
\]
For instance, if $x_i$ sees $y$ it can connect $w$ to $y$ but
cannot be specified with $y$. If it misses $y$ we may specify
$x_i$ itself and use $x$ to connect it.
These choices give a connected set. The specified vertices are
stable, since $v$ misses $x_i$, $w$ misses $z_j$, $v$ misses $w$
and no edge skips positions between retained paths. The marks
pass by our choice of $i,j$.

To check coverage, a piece missing $x_i,z_j$ must be unsafe on
one of $T_i,T_j$, say $T_i$. It is safe on $T_0,T_j$, so misses
$z$ and sees $x$. If it misses $y$, it must see $w$. Otherwise
we could specify $y,w$ via $x$, since $w$ is safe there,
$\{y,w\}$ passes the first test and
\[
 d(y+w)-x>d(p-2)+(d-1)L_0-g-d\epsilon>0.03 .
\]
Here we used $w>x-g-\epsilon$ and $x-g>L_0$. Thus the piece
is touched whether we added $x$ or $w$. The other case follows
by reflection.

Finally the unspecified vertices have total weight at most
$a+\epsilon$, whereas $X,Z>L_0-2\epsilon$, so
\[
 d(b+X+Z)>d(b+2L_0-4\epsilon)>a+0.08
\]
by~\eqref{long-range}. This regular new piece gives the required
contradiction.
\end{proof}

\subsection{Two tests for the same obstruction}

By Claim~\ref{long-light} we may take a light direction, say $x$.
Fix a corresponding proposal at
$P$ with bad obstruction $V$ whose vertices all have weight at
most $K-\epsilon$. Recall that each member of $V$ sees $z$
and misses $T_0-z$. We use the paths from Claim~\ref{long-trials},
discarding those for which $S_j$ or $F_j$ meets $V$. This costs
at most $m$ indices, since the construction uses disjoint samples
and $V$ is stable.

We split the obstruction according to adjacency to the even
class $A_j$. The part missing $A_j$ can be specified with $A_j$.
The part seeing $A_j$ can be attached as connectors. We then use
a piece missing those connectors to test them as specified vertices
in the opposite direction.

\paragraph{Vertices missing the even class.}
For each remaining $j$, let $V_0$ consist of the vertices of $V$
missing $A_j$, and put $D=V\setminus V_0$. We first claim that
for all but $O(t^{0.23})$ indices,
\begin{equation}\label{long-miss}
                        d\,w(V_0)\le g+\epsilon .
\end{equation}
Indeed add $V_0$ to $S_j\cup\{x_*,z\}$ and specify $A_j\cup V_0$.
This is a connected set touching every active piece, with a stable
specified set. The marks pass on a new piece for all but the
stated number of indices. To see this, apply Claim~\ref{mark-transfer} to the
\emph{fixed} set $V$, appending
one of the disjoint sets $A_j$ of size at most four, and then
restrict to $A_j\cup V_0$. The first part of Claim~\ref{long-trials}
now gives~\eqref{long-miss}, since otherwise the step is regular.

\paragraph{Vertices seeing the even class.}
The sets $V_0,D$ depend on $j$. We next use the fact that all
members of $D$ see $A_j$.
If $w(D)\le B/d$, put $D'=D$. Otherwise choose $D'\subseteq D$
such that
\[
                     B/d<w(D')\le K-\epsilon .
\]
A singleton suffices if any weight exceeds $B/d$. Otherwise
take vertices until their weight first exceeds $B/d$, using
$2B/d<K-\epsilon$ from~\eqref{long-range}.

Add $D'$ as connectors to $M_j$ from Claim~\ref{long-trials},
keeping $I_j$ as the specified set. Connectivity follows from
the contacts with $A_j$, and any overlap with a connector only
decreases the extra cost. The second part of the claim shows that
the cost is regular, so some piece $R_j$ misses $M_j\cup D'$.
By the third part, these pieces are distinct and private at $z$.

\paragraph{Two additions to the same piece.}
Since $T_0\cup V$ passes the first test, Claim~\ref{mark-transfer}
permits marking any subset of it on the distinct $R_j$ for all
but $O(t^{0.23})$ indices. Fix an index for which this holds
and~\eqref{long-miss} holds as well. On $R_j$ we can now try
the following two additions, writing $O$ for the odd class of
$T_0$.
\[
\begin{array}{c|c|c}
 \text{addition}&\text{specified set}&\text{necessary inequality}\\ \hline
 (T_0-x)\cup D' & O\cup D' & d\,w(D')<z+u-db=B\\
 \{z,Y\}\cup D' & \{Y\}\cup D' & d\,w(D')<z-dY
\end{array}
\]
Both additions attach at $z$. The specified sets are stable
and miss $R_j$, since $R_j$ misses $D'$ and sees only $z$ on
$T_0$. If $w(D)>B/d$ then our choice of $D'$ contradicts the first
inequality. Hence $D'=D$. Taking the two bounds
with coefficients $1$ and $d$ gives
\[
                   pd\,w(D)<B+d(z-dY).
\]
This choice uses $1+d=p$. After division by $d$, the second
test contributes $-dY$ on the right, cancelling all but one
copy of the loss $pY$ when we estimate the gain.

\paragraph{Paying for the exchange.}
The gain at the proposed exchange is $\Delta=z-Y-w(V)$.
Using~\eqref{long-miss} and the last display we obtain
\begin{align*}
 p\Delta-B'
 &\ge p(z-Y)-\frac{p(g+\epsilon)+B+d(z-dY)}{d}-B'\\
 &=\xi(z+p)-x-Y-\frac{p\epsilon}{d}.
\end{align*}
For the equality substitute $B=z-g-L_0$, $B'=x-g-L_0$ and
$\xi=d-1/d$. Since $R_j$ is private at $z$, we could specify
$x,Y$ on adding the full path to $R_j$ if $x+Y\ge1$, since these vertices are nonadjacent, miss $R_j$
and the entire path weighs $p$. Thus
$x+Y<1$, and the right side is greater than
\[
                 \xi(L_0-\epsilon+p)-1-p\epsilon/d>0.008 .
\]
Consequently the gain more than pays for the excess $B'$,
contrary to the failure of~\eqref{target} for $V$. This proves
Proposition~\ref{step-exists} and hence Lemma~\ref{pack}.\hfill$\square$

\section{From the weighted bound to list colouring}\label{round}

In this section, we deduce Lemma~\ref{local} from Lemma~\ref{weight}.
Recall that $B$ is a clique in $J$, $h(J)\le t$ and $H=J-B$ has
at most $t^{1+10^{-9}}$ vertices. Put $c_v=p-|N_J(v)\cap B|/t$
and $t'=\rho t$. Let $R$ be obtained by including each vertex of $H$
independently with probability $\rho$. We would like to show that,
with high probability, $H[R]$ is $L$-colourable for \emph{every}
list assignment $L$ with $|L(v)|\ge t'(c_v+\varepsilon)$ for $v\in R$.

Norin and Steiner~\cite[Section~2.2]{NS} obtained a colouring of
a small graph by finding a large matching in the hypergraph of
stable sets supporting a fractional colouring. In our setting, even
if we find disjoint stable sets covering $R$, the lists of the
vertices in any one of them may have empty intersection. We shall
instead introduce a vertex for each colour $c$ and match it to a
stable set of vertices having $c$ on their lists.

This suggests how to choose the weights. A vertex $v$ with about
$t'c_v$ available colours should receive weight about $1/(t'c_v)$
from each colour, so that its degree in the resulting hypergraph
is close to one. We first find suitable weights on the stable sets
of $H$ and then transfer them to $H[R]$. Only in the last step,
when we introduce the colour vertices, will we need to know the lists.

Recall the notation $d_x(S)$ from Section~\ref{prelim}. Deleting a
vertex $w\notin S$ and all edges containing it decreases $d_x(S)$ by
exactly $d_x(S\cup\{w\})$. In particular, controlling the change in
a pair codegree calls for a bound on triple codegrees, and so on.

\subsection{A fractional colouring with small codegrees}

Norin and Steiner~\cite[proof of Lemma~7]{NS} impose
upper bounds on the codegrees of pairs in the linear programme for
a fractional colouring. We need bounds for sets of every size.
To this end, we use a fractional version of the saturation
argument used by Morris and Saxton~\cite[Section~2.4]{MS} to prove
balanced supersaturation for even cycles. Once a set attains its codegree
bound, we forbid all further choices containing it. Here we increase
the weights of many stable sets simultaneously in order to maintain
the prescribed ratios between the vertex degrees.

In the next lemma and its application, $m$ is smaller than the
size bound in Lemma~\ref{pack}.

\begin{lemma}\label{frac-lemma}
Fix $0<\zeta<1$ and put $D=t^{10^{-6}}$ and $m=\lceil D^{1/100}\rceil$.
For all sufficiently large $t$ (depending on $\zeta$), there exist
nonnegative weights $x_I$ on the stable sets of $H$ of size at most
$m$ with
\begin{equation}\label{frac}
 d_x(\varnothing)\le t,\qquad
 d_x(\{v\})=f_v:=\frac{1-\zeta}{c_v},\qquad
 d_x(S)\le D^{1-|S|}\quad(|S|\ge2).
\end{equation}
\end{lemma}

\begin{proof}
\emph{Prescribing the degrees.}
Fix any family $\cD$ of forbidden sets satisfying the assumptions of
Section~\ref{weighted}. Write $\mathcal I$ for the allowed stable
sets of size at most $m$, including $\varnothing$. We first find a
single distribution on $\mathcal I$ for which
$\Pr(v\in I)=f_v/t$ at every vertex $v$.

Consider the linear programme of minimising $\sum_{I\in\mathcal I} u_I$
over $u_I\ge0$ subject to $\sum_{I\ni v}u_I\ge f_v$ for every $v$.
It is feasible since all singletons are allowed. To bound its optimum
by $t$, it suffices by Lemma~\ref{lp} to show that
\begin{equation}\label{dual}
                \sum_{v\in V(H)} f_v y_v\le t
\end{equation}
whenever $y_v\ge0$ and $y(I)\le1$ for each $I\in\mathcal I$.

Put $U=\{v:y_v>1/m\}$. Since $f_v\le1$ and
$|V(H)|\le tD^{1/1000}$, the vertices outside $U$ contribute at most
$tD^{-9/1000}=o(t)$ to~\eqref{dual}. In $J[B\cup U]$ keep precisely the
forbidden sets contained in $U$. This preserves~\eqref{sparse} and
leaves $c_v$ unchanged for $v\in U$. Every allowed stable set in $U$
has size less than $m$, since any $m$ of its vertices would form a
member of $\mathcal I$ of $y$-weight greater than one. Thus we have
the dual constraints on \emph{every} allowed stable set in $U$.
Taking $\omega_v=y_v/c_v>1/(pm)>t^{-0.0001}$ in Lemma~\ref{weight}
gives $\sum_{v\in U}\omega_v\le t+o(t)$. For large $t$ it follows that
\[
       \sum_{v\in V(H)} f_v y_v\le (1-\zeta)(t+o(t))+o(t)\le t.
\]

Take an optimal cover, add weight on $\varnothing$ to bring the total
to $t$, and divide by $t$. In the resulting distribution the inclusion
probability $q_v$ of $v$ is at least $f_v/t$. After drawing a set,
retain each of its vertices independently with probability $f_v/(tq_v)$.
This gives the desired probabilities exactly, and the new set still
belongs to $\mathcal I$ since $\mathcal I$ is closed under taking subsets.

\smallskip
\noindent\emph{Enforcing the codegree bounds.}
Start with $x=0$ and $\cD=\varnothing$. At each stage obtain a
distribution $q$ for the current $\cD$ as above. Increase each $x_I$
at rate $q(I)$, taking this rate to be zero on forbidden choices.
Stop the stage when the total weight reaches $t$ or some new set
$S$ with $2\le |S|\le m$ reaches its bound in~\eqref{frac}.
In the latter case add all newly saturated sets to $\cD$. Keep all
weight already assigned. No future increase can then change the
codegree of a saturated set.

Every stage increases total weight at rate one and the degree of $v$
at rate $f_v/t$. In particular $d_x(\{v\})\le f_v\le1$ throughout.
To see that we can always start the next stage, count the $j$-sets
through $v$ by the edges contributing to their codegrees. We have
\[
 \sum_{\substack{|S|=j\\v\in S}}d_x(S)
 =\sum_{I\ni v}x_I\binom{|I|-1}{j-1}
 \le m^{j-1}d_x(\{v\})\le m^{j-1}.
\]
Each saturated $j$-set contributes $D^{1-j}$, so at most
$(mD)^{j-1}$ of them contain $v$. Such sets are stable, since each
has positive codegree. As $mD\le D^2=t^\beta$ for large $t$, both
the size bound and~\eqref{sparse} hold. Each stage before the last
forbids at least one new set, so we reach total weight $t$ in
finitely many stages. At that time the degrees are $f_v$, as required.
\end{proof}

\subsection{Sampling and matching}

The following lemma has two parts. The first allows us to transfer
the weights in~\eqref{frac} to a random sample. The second is a
matching result in the spirit of the work of Frankl and
R\"odl~\cite{FR} and Pippenger and Spencer~\cite{PS}. For a
quantitative weighted version of the almost perfect matching
theorem, see Norin and Steiner~\cite[Theorem~9]{NS}.

We use a sequential version of the nibble of R\"odl~\cite{Rodl}.
As in the work of Vu~\cite{Vu} and Gould and Kelly~\cite{GK},
we exploit bounds on higher codegrees. In our application, the edges
may have different sizes and the rank may grow as a power of the
number of vertices. Moreover, we only wish to cover almost all
vertices in a prescribed set $A$ of vertices of degree one. We
prove both parts by tracking the codegrees as vertices are deleted.
The parameter $B_*$ below is unrelated to the clique $B$.

\begin{lemma}\label{delete}
Let $x_e\ge0$ be edge weights on a hypergraph with $N$ vertices
and rank at most $m$. Suppose that $1\le m\le B_*^{1/10}$,
where $B_*\to\infty$ and $B_*\le N\le B_*^{O(1)}$. Put
\[
 \theta=B_*^{-1/10},\qquad a_s=B_*^{1-s}\quad(s\ge1),
 \qquad a_0\ge\max\{B_*,d_x(\varnothing)\}.
\]
Assume $d_x(S)\le a_s$ for every set $S$ of size $s$.
\begin{enumerate}
\item Keep vertices independently with probability $\rho\ge\theta$,
forming $R$. Except with probability $o(B_*^{-K})$ for every fixed
$K>0$, simultaneously for every $S\subseteq R$, including the empty set,
\[
 \left|\sum_{S\subseteq e\subseteq R}x_e\rho^{s-|e|}-d_x(S)\right|
 \le\theta a_s,\qquad s=|S|.
\]
\item For every set $A$ of vertices with $d_x(\{v\})=1$ for all
$v\in A$, there is a matching covering all but
$O(\theta\log B_*)|A|$ vertices of $A$.
\end{enumerate}
\end{lemma}

To see the role of the exponent in (1), condition on $S\subseteq R$.
An edge $e\supseteq S$ survives with probability $\rho^{|e|-s}$, so
the factor $\rho^{s-|e|}$ restores its expected contribution.
The deduction of Lemma~\ref{local} from the two parts of this
lemma is given in Section~\ref{round-apply}.

\begin{proof}
Call a vertex \emph{live} until it is deleted. A set is live if
all of its vertices are live. We describe two processes with $T$
steps and a deletion probability $\pi\le1/N$. Put $p_i=(1-\pi)^i$.
After $i$ steps, for each live $S$ of size $s\le m$ track
\[
     X_S(i)=\sum_{\substack{e\supseteq S\\ e\text{ live}}}
                 x_e p_i^{s-|e|}.
\]
In particular $X_S(0)=d_x(S)$. Set $X_S(i)=0$ for larger live sets.
Declare a failure the first time any live $S$ has
$|X_S(i)-d_x(S)|>\theta a_s$, and stop tracking at that time.

We choose $T$ and $\pi$ so that $p_T\ge\theta/2$ and
$\pi T=O(\log B_*)$. In either process, given the first $i$ steps
and no failure, step $i+1$ deletes at most $m$ vertices. Each live
vertex is deleted with probability $\pi$, and each specified pair
of distinct live vertices is deleted together with probability at
most $2\pi/(B_*p_i)$. We first check these properties.

\smallskip
\noindent\emph{Sampling.}
For $\rho<1$ take $T$ arbitrarily large and $\pi=1-\rho^{1/T}$.
Then $p_T=\rho$, $\pi T\le-\log\rho=O(\log B_*)$ and
$\pi\le1/N$ for large $T$. At each step delete at most one live
vertex, choosing each with probability $\pi$ and doing nothing
with the remaining probability. Continue deleting through step $T$
even if tracking stops.

For fixed $N$, as $T\to\infty$ the final set converges in distribution
to the independent sample of (1). Indeed, deleting each live vertex
independently with probability $\pi$ in each step gives exactly that
sample. On a live set of size $n$ the only outcomes more probable under
the first rule are single deletions. Thus the total variation
distance between the two one-step laws is
$n\pi[1-(1-\pi)^{n-1}]=O(N^2\pi^2)$ for $n\ge1$, and zero for $n=0$. Coupling
until the first disagreement gives total error $O(TN^2\pi^2)=o(1)$
as $T\to\infty$. The case $\rho=1$ is immediate.

\smallskip
\noindent\emph{Matching.}
As in the argument of Alon, Kim and Spencer~\cite[Section~2]{AKS},
we delete some vertices without matching them. This allows us to
give all live vertices the same probability of surviving a step,
even when their degrees differ.

Set $\pi=1/(2N)$, $\gamma=\pi/(1+\theta)$, and let $T$ be the first
index with $p_T\le\theta$. Then $p_T>(1-\pi)\theta\ge\theta/2$
and $\pi T\le\log(1/\theta)+\pi$. Stop at failure or at $T$.
At step $i+1$ choose exactly one of the following outcomes.
\begin{itemize}
\item For each live nonempty edge $e$, with probability
$\gamma x_e p_i^{1-|e|}$ add $e$ to the matching and delete its vertices.
\item For each live vertex $v$, with probability
$\pi-\gamma X_{\{v\}}(i)$ delete $v$ without matching it.
\item With the remaining probability do nothing.
\end{itemize}
Only live edges are selected, so they are disjoint. The edge choices
containing $v$ have total probability $\gamma X_{\{v\}}(i)\le
\gamma(1+\theta)=\pi$. The second outcome makes up the difference
so that every live vertex has the same deletion probability.
Summing these probabilities over live vertices counts each nontrivial
outcome at least once, so their total probability is at most $N\pi$.
For distinct $v,w$ the probability of deleting both is
$\gamma X_{\{v,w\}}(i)/p_i\le2\pi/(B_*p_i)$.

\smallskip
\noindent\emph{A common concentration estimate.}
Fix $S$ of size $s\le m$ before the process begins. We extend its
record to time $T$. In the step where $S$ first loses a vertex,
update $X_S$ once more, ignoring deletions inside $S$ but counting
all deletions outside $S$. Then freeze its value. This last update
avoids a jump caused merely by the disappearance of $S$ itself,
and we never test a dead set for failure. At a failure freeze all
records, including the one witnessing the failure.

Put $Z_i=X_S(i)/a_s$, $\Delta_i=Z_{i+1}-Z_i$, and let $\E_i$
denote expectation given the first $i$ steps. Until the record
freezes, $Z_i\le1+\theta\le2$. We claim
\begin{equation}\label{round-increments}
 |\E_i\Delta_i|=O\left(\frac{m^2\pi}{B_*\theta}\right),\qquad
 \E_i|\Delta_i|=O(m\pi),\qquad
 |\Delta_i|=O\left(\frac{m}{B_*\theta}\right).
\end{equation}
After freezing, the increments vanish. Otherwise, a live edge
$e\supseteq S$ contributes to the next update precisely when none
of its $j=|e|-s$ vertices outside $S$ is deleted. The first two
inclusion-exclusion bounds put this probability between
\[
           1-j\pi\quad\text{and}\quad
           1-j\pi+\binom j2\frac{2\pi}{B_*p_i}.
\]
The independent survival probability $(1-\pi)^j$ lies in the same
interval since $\pi\le1/B_*$. A surviving term is multiplied by
$(1-\pi)^{-j}\le2$, so its mean multiplier differs from one by
$O(m^2\pi/(B_*\theta))$. This proves the first estimate after
summing the old terms. For the second, a term disappears with
probability at most $m\pi$ and otherwise grows by a relative amount
at most $2m\pi$.

Finally, the part of $Z_i$ contributed by edges through a live
$v\notin S$ is
\[
 \frac{X_{S\cup\{v\}}(i)}{p_i a_s}
 \le\frac{2a_{s+1}}{p_i a_s}\le\frac{2}{B_*p_i}.
\]
This includes $s=0$ since $a_0\ge B_*$. At most $m$ vertices are
deleted, and the increase from rescaling the surviving terms is
$O(m\pi)$. This proves the last estimate in~\eqref{round-increments}.

The sum of the absolute conditional means and the sum of the conditional
variances are each at most
\[
             V=O\left(\frac{m^2\log B_*}{B_*\theta}\right).
\]
For the variance bound multiply the last two bounds in
\eqref{round-increments} and sum over the steps.
We use the following form of Freedman's inequality
\cite[Theorem~1.6]{Freedman}, for which we include the short
argument. Subtracting the conditional means from the increments
and summing gives a martingale starting at zero with jumps bounded
by $b=O(m/(B_*\theta))$. The probability that its absolute value
ever reaches $z>0$ is at most
\[
                2\exp\left(-\frac{z^2}{4(V+bz)}\right).
\]
Indeed, put $Y_i=\Delta_i-\E_i\Delta_i$,
$M_k=\sum_{i<k}Y_i$ and $V_k=\sum_{i<k}\E_i Y_i^2$. For $0<r\le1/b$,
the inequality $e^u\le1+u+u^2$ for $|u|\le1$ gives
$\E_i e^{rY_i}\le\exp(r^2\E_i Y_i^2)$. Thus
$\exp(rM_k-r^2V_k)$ is a nonnegative supermartingale.
Stop it at the first $k$ with $M_k\ge z$, or at $T$ if there is no
such $k$. Since $V_T\le V$, the probability of a crossing is at most
$\exp(-rz+r^2V)$. Take $r=z/(2(V+bz))$ and repeat with $-M_k$.

Since $m\le B_*^{1/10}$, we have $V=O(B_*^{-7/10}\log B_*)=o(\theta)$
and $b=O(B_*^{-4/5})$. Taking $z=\theta/2$ bounds the probability
of deviation by more than $\theta$ for this record by
$\exp(-\Omega(B_*^{1/2}/\log B_*))$. A failure leaves such a record
for a live set at the time of failure. A union bound over at most
$(N+1)^m$ sets gives failure probability $o(B_*^{-K})$ for every
fixed $K>0$.

\smallskip
\noindent\emph{Conclusions.}
For the sampling process this estimate is uniform in all sufficiently
large $T$. Since $p_T=\rho$, taking $T\to\infty$ proves (1).
In the matching process a live vertex $v\in A$ has
$X_{\{v\}}(i)\ge1-\theta$ before failure. Its conditional probability
of deletion without matching in the next step is therefore at most
$\pi-\gamma(1-\theta)\le2\pi\theta$. The probability that $v$ survives
all $T$ steps without a failure is at most $(1-\pi)^T\le\theta$.
Including the probability of failure, the chance that $v$ is missed
is at most
\[
           o(B_*^{-1})+2T\pi\theta+\theta=O(\theta\log B_*).
\]
Summing over $v\in A$ and taking a matching missing at most the
expected number of vertices proves (2).
\end{proof}

\subsection{Colouring the sample}\label{round-apply}

We now have all the ingredients to prove Lemma~\ref{local}. We
emphasise that the choice of the sample must work for all admissible
lists, whereas we may choose the matching separately for each list
assignment.

\begin{proof}[Proof of Lemma~\ref{local}]
\emph{Before the lists are known.}
Take $D=t^{10^{-6}}$, $m=\lceil D^{1/100}\rceil$ and fix
$0<\zeta<\varepsilon/(2p+\varepsilon)$. Use the weights $x_I$ given
by Lemma~\ref{frac-lemma}. Apply Lemma~\ref{delete}(1) to these weights
with $B_*=D$, $a_0=t$ and $\theta=D^{-1/10}$. Indeed, the rank is at
most $D^{1/10}$, the codegree bounds follow from~\eqref{frac}, and
$\rho\ge D^{-1/20}\ge\theta$. There are at most $tD^{1/1000}$
vertices, polynomially many in $D$. If necessary add isolated vertices
to reach $\lceil D\rceil$ and ignore them after sampling. Since $t=D^{10^6}$,
the exceptional probability is $o(t^{-K})$ for every fixed $K>0$.

Write $R$ for the retained original vertices and $t'=\rho t$.
For each stable set $I\subseteq R$ put
\[
                   u_I=\frac{x_I\rho^{1-|I|}}{1+\theta}.
\]
Multiplying the sampled sum in Lemma~\ref{delete}(1) by
$\rho^{1-s}/(1+\theta)$ gives $d_u(S)$ for $s=|S|$. Taking in turn
the empty set, the singletons and the larger sets, we obtain
\begin{equation}\label{round-sample}
 d_u(\varnothing)\le t',\qquad
 d_u(\{v\})\ge\frac{f_v-\theta}{1+\theta},\qquad
 d_u(S)\le(D\rho)^{1-|S|}\quad(|S|\ge2).
\end{equation}
We also need $|R|\le 2U$ where $U=t'D^{1/1000}$. Since
$\E 2^{|R|}=(1+\rho)^{|V(H)|}\le e^U$, the probability of exceeding
$2U$ is at most $\exp(-(2\log 2-1)U)=o(t^{-K})$.
Fix any sample satisfying these bounds. An empty sample needs no
colouring, so assume $R\ne\varnothing$.

We intend to use exactly $h_v=\lceil t'(c_v+\varepsilon/2)\rceil$
colours from the list at $v$ in the matching argument. For each
of those colours we want a contribution of $1/h_v$ to the degree
of $v$ after dividing the weights by $t'$. This requires degree
$t'/h_v$ before division. There is enough weight, since
\[
 f_v-\frac{1}{c_v+\varepsilon/2}
 =\frac{\varepsilon/2-\zeta(c_v+\varepsilon/2)}
        {c_v(c_v+\varepsilon/2)}
 \ge\frac{\varepsilon/2-\zeta(p+\varepsilon/2)}
          {p(p+\varepsilon/2)}>0.
\]
By~\eqref{round-sample}, for large $t$ we have
$d_u(\{v\})\ge1/(c_v+\varepsilon/2)\ge t'/h_v$.

To obtain equality, in each stable set $I$ independently retain
each $v\in I$ with probability $r_v=t'/(h_v d_u(\{v\}))$.
Distribute $u_I$ among \emph{all} subsets according to these
probabilities and add the contributions to each subset to obtain
weights $z$. For $I\supseteq S$ the fraction of $u_I$ assigned to
subsets containing $S$ is the probability of retaining every vertex of $S$. Thus
\[
            d_z(S)=d_u(S)\prod_{v\in S}r_v.
\]
The total weight is unchanged, $d_z(\{v\})=t'/h_v$ and no higher
codegree has increased.

\smallskip
\noindent\emph{After the lists are given.}
In the ordinary colouring argument of Norin and
Steiner~\cite[proof of Lemma~7]{NS}, each vertex missed by the
matching receives a new colour. For lists, we use a variant of the
reserve colour argument of Kahn~\cite{Kahn}. It is important to reserve a
colour simultaneously at all vertices whose lists contain it.

Take any admissible lists and trim the list at $v$ to
$n_v=\lceil t'(c_v+\varepsilon)\rceil$ colours. Reserve each distinct
colour name independently with probability $q=\varepsilon/(8(p+\varepsilon))$.
The mean number of reserved colours at $v$ lies between $qdt'$ and
$\varepsilon t'/8+q$. By Lemma~\ref{concentration}(2), the count is between
half and twice its mean except with probability
$\exp(-\Omega_\varepsilon(t'))$. A union bound over the vertices
gives a choice leaving at least $qdt'/2$ reserved colours and at
least $n_v-\varepsilon t'/4-2q\ge h_v$ unreserved colours at each
vertex. Keep exactly $h_v$ of the latter, and let $V_c$ be the set
of vertices keeping colour $c$.

\smallskip
\noindent\emph{A matching of colours to stable sets.}
Form a hypergraph with two disjoint types of vertices, the original
vertices in $R$ and the colour names kept by at least one of them.
For each such colour $c$ and each stable set $I$ with $z_I>0$,
give the edge
\[
                         \{c\}\cup(I\cap V_c)
\]
weight $z_I/t'$, adding weights when edges coincide. Selecting this
edge assigns $c$ to all vertices in $I\cap V_c$, which form a stable
set. A matching can use each colour name only once and each original
vertex at most once, so it describes a proper partial colouring.
An edge containing just a colour assigns it to no vertex.

Each colour vertex has degree $\sum_I z_I/t'\le1$. At an original
vertex $v$, each of its $h_v$ colours contributes
$d_z(\{v\})/t'=1/h_v$, giving degree exactly one.
To apply Lemma~\ref{delete}(2) with $A=R$ and $B_*=D^{1/2}$,
we check the higher codegrees. Write $h_{\max}=\max_v h_v=O_\varepsilon(t')$.
\begin{itemize}
\item For a set $S$ of $j\ge2$ original vertices, at most $h_{\max}$
colours are common to all of them. Each contributes $d_z(S)/t'$,
so their codegree is at most
\[
             (h_{\max}/t')(D\rho)^{1-j}\le B_*^{1-j},
\]
since $D\rho/B_*\ge D^{9/20}$ absorbs the constant even for $j=2$.
\item For one prescribed colour and $j\ge1$ original vertices the
bound is $(D\rho)^{1-j}/t'\le B_*^{-j}$, using $t'\ge B_*$ and
$d_z(\{v\})\le1$ when $j=1$. Two colours never occur together.
\end{itemize}
The rank is at most $m+1\le B_*^{1/10}$ for large $t$. There are at
most $|R|(1+h_{\max})$ vertices, polynomially many in $B_*$. We may
again add isolated vertices if needed and take $a_0$ at least as
large as both $B_*$ and the total weight. Thus a matching misses at most
\[
 O(|R|D^{-1/20}\log D)
 =O(t'D^{1/1000-1/20}\log D)=o(t')
\]
original vertices. Colour the covered vertices according to the
matching. Each missed vertex has at least $qdt'/2$ reserved colours,
so we can give them distinct reserved colours greedily. None was
used by the matching.

Only~\eqref{round-sample} and the bound on $|R|$ were required of
the sample. The reserve and matching may depend on the lists.
Consequently the same sample works for every admissible list
assignment, as claimed.
\end{proof}

\section{Two partitions of a minor-free graph}\label{partitions}

We prove two partition lemmas for use in Lemma~\ref{order}.
To apply Lemma~\ref{local}, we need small parts. To control the number
of colours lost at a vertex, we would also like most of its neighbours
to lie in its own part.

We use two different partitions. The first has small parts and few
edges between the parts, provided that the maximum degree is not too
large. The second has parts of small diameter and, with high
probability, a given vertex lies in the same part as all its
neighbours. We take their common refinement in Section~\ref{orders}.
We also use the second partition for each colour separately in
Section~\ref{complete}.

\subsection{Small parts with few crossing edges}

An edge \emph{crosses} a partition if its ends lie in different parts.
We will use the Kostochka--Thomason bound~\eqref{KT} both for the
original graph and for minors obtained by contracting disjoint trees.

Kumar, Seshadhri and Stolman~\cite{KSS} used random walks to
partition graphs in a fixed proper minor-closed family into small
parts with few edges between them. Here the order of the excluded
minor grows with $t$. In particular, we need a bound on the size
of the parts which is nearly linear in $t$.

\begin{lemma}\label{IV-cut}
Put $u=t^\lambda$, where $0<\lambda<1/100$ is fixed. For large $t$ every
graph with $h(G)\le t$ and $\Delta(G)\le tu^{1/20}$ has a partition into
parts of order at most $tu^{25}$ with at most $|V(G)|t u^{-1/3}$
crossing edges.
\end{lemma}

\begin{proof}
Put $b=tu^{-1/3}$ and $B=tu^{1/20}$. In each nonempty induced
subgraph $F$ it suffices to find a set $A$ with
\[
        1\le |A|\le tu^{25},\qquad |\partial_F A|\le b|A|,
\]
where $\partial_F A$ consists of the edges of $F$ with exactly one end
in $A$. Indeed, repeatedly removing such a part counts each crossing
edge once, when its first end is removed.

Fix $F$, write $n=|V(F)|$ and let $d(v)$ be the degree of $v$ in $F$.
A singleton suffices if some degree is at most $b$, so we may assume
$b\le d(v)\le B$ for all $v$. We first show that for some starting vertex
the probability that a random walk returns to this vertex after
many steps is relatively large. We then find the desired set $A$
among the level sets of a function obtained from the walk.

Let $P$ be the transition matrix of simple random walk on $F$, so
$P(v,w)=1/d(v)$ for $vw\in E(F)$ and $P(v,w)=0$ otherwise. Reversing
walks gives $d(v)P^i(v,w)=d(w)P^i(w,v)$ for each $i\ge0$.
Write $\vec E$ for the set of all oriented edges of $F$.
Put $L=2\lceil u\rceil$ and $D=\lceil u^5\rceil$.

\begin{claim}\label{walk-return}
For some vertex $x$ and some integer $s\ge L$, we have
$P^s(x,x)>1/(tu^{22})$.
\end{claim}

\begin{proof}
Delcourt and Postle~\cite[Section~4]{DP} found a small dense
subgraph by considering contractions which lose few edges. We use a
related idea. We contract a collection of random trees and count the
pairs of edges which become parallel. If all the return probabilities
in the claim were small, there would be too few such pairs to
prevent the resulting minor from violating~\eqref{KT}.

Independently at each vertex, declare it a root with probability $1/D$
and otherwise choose a uniform neighbour as its parent. Keep the
vertices from which following parent pointers reaches a root in at most
$D$ steps. The vertices reaching the same root form a connected set.
Delete all other vertices and contract each such set to its root.

Count both orientations of each edge of $F$, giving
$m=\sum_v d(v)$ oriented edges. Let $X$ count those whose ends are
kept and reach distinct roots. We have $\E X=\Omega(m)$. Indeed,
start two independent walks of length $D$ at the ends of a fixed
edge and independently mark each position with probability $1/D$.
Until a vertex repeats, the marks and steps have exactly the law
of the root and parent choices queried along the two paths.
The chance of a repeat within or between the walks is
$O(D^2/b)=o(1)$, since each step has at least $b$ possible destinations
and only $O(D)$ vertices have been visited. Both walks encounter a mark with
probability at least $(1-e^{-1})^2$. In the absence of repeats,
their first marks give distinct roots. Hence each oriented edge is
counted with probability at least $(1-e^{-1})^2-O(D^2/b)$.

The \emph{image} of an oriented edge counted by $X$ is the ordered pair
of roots reached by its ends. Let $Y$ count ordered pairs of edges with
the same image, including an edge paired with itself. For such edges
$(v,w)$ and $(v',w')$, the parent paths from $v,v'$ first meet at some
vertex $a$ after $i,j$ steps respectively. Likewise the paths from
$w,w'$ first meet at some $c$ after $k,l$ steps. These four initial
segments prescribe no parent twice. Within each pair they stop at the
first meeting, and the two pairs lead to distinct roots. This includes
segments of length zero.

Thus the probability of any prescribed four segments is at most the
product of their walk probabilities. For fixed $i,j,k,l$ we may enlarge
the sum of these products by dropping all disjointness conditions.
The sum for the first edge is
\[
 \sum_{(v,w)\in\vec E}P^i(v,a)P^k(w,c)
 =d(a)\sum_{v,w}P^i(a,v)P(v,w)P^k(w,c)
 =d(a)P^{i+k+1}(a,c).
\]
For the second edge, reverse the walk from $w'$ instead. Summing the
product over the two meeting vertices bounds the contribution to
$\E Y$ by
\[
 \sum_{a,c}d(a)P^{i+k+1}(a,c)\,d(c)P^{j+l+1}(c,a)
 \le B\sum_a d(a)P^{i+j+k+l+2}(a,a).
\]
Here we used $d(c)\le B$ and multiplied the two matrix powers.

All positive-time return probabilities are at most $1/b$ by
conditioning on the last step. Use this bound for the $O(L^4)$
choices with $i+j+k+l+2<L$. If the claim fails, we can use
$1/(tu^{22})$ for the remaining $O(D^4)$ choices. Thus
\[
 \E Y=O\big(m B(L^4/b+D^4/(tu^{22}))\big)\le m u^{9/2}
\]
for large $t$, since $4+1/20+1/3<9/2$ and $20+1/20-22<0$.

Let $Z$ count distinct oriented images. Their multiplicities sum to $X$
and their squares sum to $Y$. Hence $X^2\le ZY$ and
$\E X\le\sqrt{\E Z\,\E Y}$ by two applications of Cauchy--Schwarz.
Using $m\ge nb$, we get
\[
           \E Z\ge \frac{(\E X)^2}{\E Y}
                   =\Omega(m/u^{9/2})
                   =\Omega(nt/u^{29/6}).
\]
After deleting loops and merging parallel edges, the minor has $Z/2$
edges and one vertex per root. The expected number of roots is $n/D$,
so~\eqref{KT} gives $\E Z=O(nt\sqrt{\log t}/D)$. This contradicts
the lower bound since $u^{1/6}/\sqrt{\log t}\to\infty$.
\end{proof}

We now use the level set argument in the proof of Cheeger's
inequality~\cite{Cheeger}, in the discrete form used by Sinclair and
Jerrum~\cite[proof of Lemma~3.3]{SJ}. Our first task is to find a
function with small support which varies little across the edges of
$F$. For this, take $x,s$ from Claim~\ref{walk-return} and put
\[
 f_i(v)=P^i(x,v)/d(v),\qquad
 \langle f,g\rangle=\sum_v d(v)f(v)g(v),\qquad a_i=\|f_i\|^2.
\]
Thus $\sum_v d(v)f_i(v)=1$ and $f_{i+1}(w)$ is the average of $f_i$
over the neighbours of $w$. Expanding about these averages gives
\begin{equation}\label{walk-variance}
 \sum_{(v,w)\in\vec E}\big(f_i(v)-f_{i+1}(w)\big)^2=a_i-a_{i+1}.
\end{equation}
In particular $a_i$ is nonincreasing. Put $k=L/2$. Since $s-k\ge k$,
reversibility and Cauchy--Schwarz give
\[
 t^{-2}u^{-23}\le P^s(x,x)/d(x)
 =\langle f_k,f_{s-k}\rangle\le\sqrt{a_k a_{s-k}}\le a_k .
\]
Now $\sum_{i<k}\log(a_i/a_{i+1})=\log(a_0/a_k)=O(\log t)$ since
$a_0=1/d(x)\le1$. Thus some $0\le i<k$ satisfies
$a_i-a_{i+1}=O(\log t/u)\,a_i$.

One difficulty is that the walk may alternate between the two
sides of a bipartite graph. To circumvent this, we take
$f=f_i+f_{i+1}$. For every edge $vw$ we have
\[
 f(v)-f(w)
 =\big(f_i(v)-f_{i+1}(w)\big)-\big(f_i(w)-f_{i+1}(v)\big).
\]
Squaring, applying $(a-b)^2\le 2a^2+2b^2$ and summing over the
edges, we obtain from~\eqref{walk-variance} that
\[
 \sum_{vw\in E(F)}(f(v)-f(w))^2\le 2(a_i-a_{i+1}).
\]
To obtain small support, put $\theta=2t^{-2}u^{-24}$ and
$g(v)=\max\{f(v)-\theta,0\}$. Since $\sum_v d(v)f(v)=2$,
the support of $g$ has size at most $2/(b\theta)\le tu^{25}$.
Also
\[
 \|f-g\|^2=\sum_v d(v)\min\{f(v),\theta\}^2
 \le 2\theta=o(a_i).
\]
Thus $\|g\|\ge(1-o(1))\sqrt{a_i}$, using $f\ge f_i$.
Truncation cannot increase any edge difference in absolute value.
Factoring the difference of squares and applying Cauchy--Schwarz with
$\sum_{vw\in E(F)}(g(v)+g(w))^2\le 2\|g\|^2$ gives
\[
 \sum_{vw\in E(F)}|g(v)^2-g(w)^2|
 \le 2\sqrt{a_i-a_{i+1}}\,\|g\|
 = O\big(\sqrt{\log t/u}\big)\|g\|^2 .
\]

Finally take $A_z=\{v:g(v)^2>z\}$ for $z\ge0$. An edge crosses
$A_z$ precisely for heights between the two squared values at its ends,
up to endpoints. Consequently
\[
 \int_0^\infty |\partial_F A_z|\,dz
    =\sum_{vw\in E(F)}|g(v)^2-g(w)^2|,\qquad
 \int_0^\infty \sum_{v\in A_z}d(v)\,dz=\|g\|^2 .
\]
Comparing the integrals gives some nonempty $A_z$ with
$|\partial_F A_z|\le O(\sqrt{\log t/u})\sum_{v\in A_z}d(v)$.
As $B\sqrt{\log t/u}=o(b)$, this gives the required boundary bound,
and the support bound gives the required size.
\end{proof}

\subsection{Keeping a vertex with all its neighbours}

The \emph{weak diameter} of a set is the largest distance between
its vertices measured in the graph being partitioned. The paths may
leave the set. Write $N_G[v]=N_G(v)\cup\{v\}$. A partition
\emph{pads} $v$ if a single cluster contains $N_G[v]$.

We use the sparse cover of Conroy and Filtser~\cite[Theorem~5]{CF}
and a variant of their proof of~\cite[Theorem~4]{CF}, which uses
exponential random shifts as in Miller, Peng and Xu~\cite{MPX}.
We include the argument since, when applying the local lemma, we
need to know which random variables determine the cluster of a vertex.

\begin{lemma}\label{pad}
For $h(G)\le t$ and $R=\lceil(\log t)^3\rceil$ there is a random
partition into clusters of weak diameter at most $R$ such that
each fixed vertex is padded with probability $1-o(1)$.
More precisely, there is a fixed family of vertex sets of weak
diameter at most $R$, each with an independent random variable.
Each vertex chooses a set containing it, using only the variables of
sets containing it. Vertices choosing the same set form a cluster.
\end{lemma}
\begin{proof}
We may work in each connected component separately. Applying
\cite[Theorem~5]{CF} with excluded minor $K_{t+1}$ and padding
parameter nine gives a cover by sets $C$ of weak diameter at most $R$
such that each vertex belongs to $O(t^4)$ sets and every ball of
radius $R/9$ is contained in some set of the cover.

To obtain a partition, we assign an independent random shift to
each set. We cap the shifts at $R/20$ and estimate the probability
that any of the shifts at a given vertex reaches this bound.

Let $d_C(v)$ be the distance from $v$ to the nearest vertex outside
$C$, capped at $R$. This is zero outside $C$ and we use $R$ when $C$
fills the component. For each $C$ take an independent exponential
variable $Z_C$ of rate $\alpha=1000\log t/R$. Each vertex chooses
the set maximising
\[
                   d_C(v)+\min\{Z_C,R/20\},
\]
breaking ties in a fixed order. Some set contains the entire ball of
radius $R/9$ about $v$ and hence scores at least $R/9$. A set missing
$v$ scores at most $R/20$, so only the sets containing $v$ need be
examined. In particular each cluster lies in its chosen set.

Every score changes by at most one across an edge. Thus a lead
greater than two at $v$ ensures that the same set wins throughout
$N_G[v]$. Among sets containing $v$, the probability that any shift
is capped is at most $O(t^4)e^{-\alpha R/20}=o(1)$. For the uncapped
scores of these sets, fix a candidate $C$ and condition on all the
other scores. If the largest of them is $a$, the exponential tail
gives
\[
 \Pr\big(d_C(v)+Z_C>a+2\big)
 \ge e^{-2\alpha}\Pr\big(d_C(v)+Z_C>a\big).
\]
Averaging and summing over the possible winners shows that the lead
exceeds two with probability at least $e^{-2\alpha}=1-o(1)$, trivially
so for a single candidate. Outside the cap event the same lead holds
among these sets for the actual scores. All sets missing $v$ trail by
at least $R/9-R/20>2$, as required.
\end{proof}

\section{Ordering the vertices}\label{orders}

Recall that, in Lemma~\ref{local}, each neighbour of $v$ in the
exterior clique reduces the list size required at $v$ by $\rho$.
Our goal is to find an ordering of the parts and, for each part $X$,
a minor in which the exterior clique accounts for almost all earlier
neighbours of $v\in X$. The main difficulty is that
several earlier neighbours of $v$ may be contracted to the same
vertex of the clique, even though they may receive distinct colours.

We first assign a nonnegative integer level $\ell(v)$ to each vertex.
At each integer threshold $j$ we consider an upper set $R_j$ and,
below it, a band $B_j$ separated from $R_j$ by a gap of $g$ levels.
The gap will provide vertices for contractions that leave the band
intact. Levels need not all be occupied. We allow $j$ to be negative,
in which case $R_j=V(G)$ and $B_j=\varnothing$.

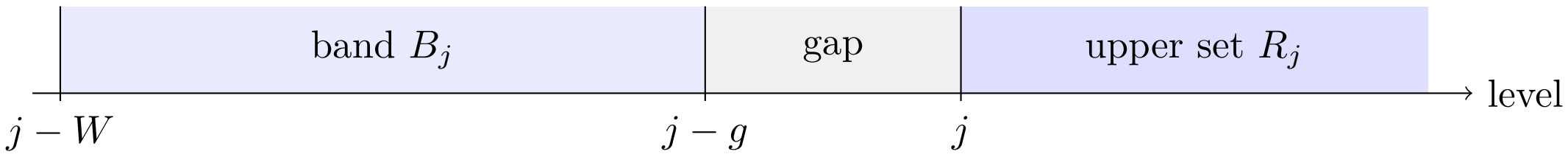
\begin{center}
\begin{tikzpicture}[x=1cm,y=1cm,font=\small]
 \fill[blue!8] (0,0) rectangle (5.8,.78);
 \fill[black!6] (5.8,0) rectangle (8.1,.78);
 \fill[blue!13] (8.1,0) rectangle (12.3,.78);
 \draw[->] (-.25,0)--(12.7,0) node[right]{level};
 \foreach \x/\lab in {0/{j-W},5.8/{j-g},8.1/j}{
   \draw (\x,.78)--(\x,-.07) node[below]{$\lab$};}
 \node at (2.9,.39){band $B_j$};
 \node at (6.95,.39){gap};
 \node at (10.2,.39){upper set $R_j$};
\end{tikzpicture}
\end{center}

An ordered partition of a band lists its parts in the order in which
we intend to colour them. We allow several possible orders, even with
different parts. Most must give the desired neighbour count at each
vertex, though different vertices may prefer different orders.

\begin{lemma}\label{order}
Fix integers $M\ge W\ge 10^4$, set $g=10$, and fix $0<\sigma<0.01$.
Put $\lambda=10^{-12}$, $u=t^\lambda$ and $k=\lceil u\rceil$.
For large $t$ every graph $G$ with $h(G)\le t$ admits nonnegative
integer levels $\ell(v)$ such that the edges with level difference
less than $M$ form a graph of maximum degree at most $t^{M+4}$.
For each integer $j$ put
\[
 R_j=\{v:\ell(v)\ge j\},\qquad B_j=\{v:j-W\le\ell(v)<j-g\},
 \qquad a_j(v)=|N_G(v)\cap R_j|.
\]
Then $a_j(v)\le t$ for all $v\in B_j$. For each band $B_j$ there
is an indexed family of $k$ ordered partitions into parts of size
at most $tu^{25}$, with repetitions allowed. For every part $X$ in
each such partition there is a minor $J_X$ of $G$ consisting of
$G[X]$, a disjoint clique $D_X$ (possibly empty) and edges between
them. For $v\in X$, put $d_X(v)=|N_{J_X}(v)\cap D_X|$ and let $e(v)$
count its neighbours in strictly earlier parts of that partition.
We suppress the dependence of these choices on the band and the
partition index.
For each $v\in B_j$ at least $(1-\sigma)k$ of the partitions satisfy
\begin{equation}\label{eligible}
                  a_j(v)+e(v)\le d_X(v)+\sigma t,
\end{equation}
where $X$ is the part containing $v$ in the partition in question.
\end{lemma}

\begin{proof}
Put $L=\log t$ and $R=\lceil L^3\rceil$. We choose the levels so that
the upper neighbours of any cluster of weak diameter at most $R$
in $G[B_j]$ already form a clique in a minor. Within such a cluster
we shall then account for neighbours in earlier parts. Finally we
combine the orders on individual clusters to order a whole band.

\smallskip
\pdfbookmark[2]{Choosing the levels}{order-levels}
\noindent\emph{Choosing the levels.}
Start all levels at zero and update the upper sets and bands after
each move. For each $j$ keep a list of paths, initially empty.
Let $K_j$ denote the auxiliary graph on $R_j$ obtained from $G[R_j]$
by joining the ends of every listed path. Repeat either available
move.
\begin{enumerate}
\item Raise a vertex from $i$ to $i+1$ if it has more than $t^{M+4}$
neighbours in $R_{i-M+1}$.
\item Suppose two vertices of $R_j$ are nonadjacent in $K_j$ but
are joined in $G$ by a path with at most $R+1$ internal vertices,
all in $B_j$. Choose one such path, raise its internal vertices
to $j-g$ and record the path at $j$.
\end{enumerate}
After each move, at every threshold $j$ discard any recorded path
with an internal vertex now in $R_j$. Discarding a record removes the
corresponding extra edge and leaves all levels unchanged.

The second move can leave vertices at positive levels
below $M$. For example, take $W=M$ and two stars each with more than $t^{M+4}$
leaves and join their centres by a path of length two through a new
vertex. First raise both centres to $M$ by the first move. The middle
vertex of the path lies in $B_M$, so the path move at threshold $M$
raises it from zero to $M-g$, and no further move is possible.

At a fixed threshold $j$ the interiors of all paths ever recorded
are disjoint, even counting discarded paths. Indeed, upon recording
a path, its internal vertices leave $B_j$ permanently since levels
only increase. Every retained path has its ends in $R_j$ and its
interior in the gap $[j-g,j-1]$. Contracting each interior into
one end creates the extra edges of $K_j$ without disturbing $G[B_j]$
or the original edges from $B_j$ to $R_j$. These contractions may
be performed separately for each $j$.

\smallskip
\noindent\emph{Termination.}
Pause after any finite sequence of moves and put
$\Phi=\sum_v t^{\ell(v)}$. All counts below use the upper sets at
this pause. By~\eqref{KT}, every minor on $s$ vertices has at most
$t^2s$ edges for large $t$. Moves of the first kind from level $i$ involve distinct vertices,
each still having more than $t^{M+4}$
neighbours in $R_{i-M+1}$ because upper sets only grow. Counting
incidences in $G[R_{i-M+1}]$ bounds the number of these moves by
$2t^2|R_{i-M+1}|/t^{M+4}$. At threshold $j$ the second move has been
applied at most $(1+t^2)|R_j|$ times. Each discarded path accounts
for a distinct internal vertex now in $R_j$, and the retained paths
correspond to distinct edges of the minor $K_j$.

The increase in $\Phi$ per move is at most $t^{i+1}$ for the first
move and $(R+1)t^{j-g}$ for the second. To sum these estimates put
\[
 S=\sum_{j\in\mathbb Z}t^j|R_j|
   =\sum_v\sum_{j\le\ell(v)}t^j=\frac{t}{t-1}\Phi .
\]
Reindexing the first sum below by $j=i-M+1$ gives
\begin{align*}
 \Phi-|V(G)|&\le
 \sum_{i\ge0} t^{i+1}\frac{2t^2|R_{i-M+1}|}{t^{M+4}}
 +(1+t^2)(R+1)t^{-g} S\\
 &\le (2t^{-2}+2t^{-6})S,
\end{align*}
using $R+1\le t^2$ and $g=10$. Thus $\Phi\le2|V(G)|$ at every pause.
Each move increases $\Phi$ by at least one, since the second move
requires a path with an internal vertex. The procedure terminates.
At level $i$ all neighbours whose levels differ from $i$ by less than
$M$ lie in $R_{i-M+1}$. The absence of a first move gives the desired
degree bound.

\smallskip
\pdfbookmark[2]{A clique above a cluster}{order-clique}
\noindent\emph{A clique above a cluster.}
Freeze the levels and fix a nonempty band $B=B_j$. For any nonempty
set $C\subseteq B$ of weak diameter at most $R$ in $G[B]$, let
$U=N_G(C)\cap R_j$ be its upper neighbours. Any two distinct members
of $U$ have respective neighbours in $C$ joined by a path of length
at most $R$ in $G[B]$, possibly of length zero. Appending the two
members of $U$ gives a path with at most $R+1$ internal vertices in
$B$. Since no second move is available, $U$ is a clique in $K_j$.
We therefore have a minor on $C\cup U$ preserving $G[C]$, this
clique and all original edges from $C$ to $U$. In particular
$|U|\le t$, and taking $C=\{v\}$ gives $a_j(v)\le t$.

Every edge of $G[B]$ joins levels differing by less than $W\le M$.
Thus in $G[B]$ a ball of radius $r=O(R)$ has at most
$(1+t^{M+4})^r=\exp(O_M(L^4))$ vertices. In particular
$\log(|C|+t)=O_M(L^4)$.

\pdfbookmark[2]{Ordering one cluster by minimax}{order-minimax}
\begin{claim}\label{one-cluster}
For each such $C$ there is a distribution on ordered partitions of
$C$ into parts of size at most $tu^{25}$, with minors $J_X$ as in
Lemma~\ref{order}, such that each vertex satisfies~\eqref{eligible}
with probability $1-o(1)$. Here $e(v)$ counts only earlier neighbours
within $C$.
\end{claim}

\begin{proof}
\emph{Reduction to weights.}
We use the minimax theorem in the form of Lemma~\ref{minimax}.
A choice consists of an ordered partition of $C$ with the required
part sizes and a minor of the prescribed form for each part. We say
that a choice fails at $v$ if~\eqref{eligible} fails there. By minimax,
it suffices to show that for every nonnegative weight function $w$
on $C$ with $w(C)=1$, there is a choice for which the total weight
of the vertices where it fails is at most $\epsilon_t=o(1)$, uniformly
in $w$.

Indeed, take $\mathcal B$ in Lemma~\ref{minimax} to be the family of
sets of vertices at which a choice fails. After drawing such a set,
use any one choice giving rise to it.

\smallskip
\noindent\emph{Grouping comparable weights.}
We use a shifting argument similar to that of Hochbaum and
Maass~\cite{HM}. Here we shift the boundaries of intervals on the
logarithmic scale so that the vertices near the left endpoints
have small total weight.

Place zero-weight vertices last as singletons with empty exterior
cliques. For positive weights write $y_v=-\log w_v$, and put
$b=(\log u)/100$. We order groups from larger weights to smaller
weights by using intervals of increasing $y_v$. To choose the
boundaries, take one uniform shift $\xi\in[0,b)$ and use the points
$\xi+ib$, $i\in\mathbb Z$. Let $z_0$ be the first boundary at or above
$L+2b$. The vertices with $y_v<z_0$ form one initial part if nonempty.
It has size at most $e^{z_0}\le te^{3b}\le tu^{25}$. We may use $U$
as its exterior clique, so $d_X(v)\ge a_j(v)$ and $e(v)=0$ there.

Process the nonempty intervals $[z,z+b)$, $z=z_0,z_0+b,\ldots$, in
this order. Within each interval we shall set aside some vertices as
exceptions. Place each of them in a singleton with empty exterior
clique at the end of its own interval. We allow~\eqref{eligible} to
fail on exceptions and will bound their total weight.

First declare exceptional every vertex with $z\le y_v<z+9\log L$.
The distance from any fixed $y_v$ to the boundary on its left is
uniform on $[0,b)$, so each vertex has probability at most
$9(\log L)/b$ of being declared exceptional. Fix a shift for which
their total weight is at most $9(\log L)/b=o(1)$. Every remaining
vertex in this interval now weighs at most $e^{-z}L^{-9}$, a bound
we will use to pay for later exceptions.

Also set aside as exceptions vertices of degree above $tu^{1/20}$
within their interval. By~\eqref{KT}, their fraction in each interval
is $O(u^{-1/20}\sqrt L)$. Weights in an interval differ by a factor
at most $e^b=u^{1/100}$, so these exceptions have total weight
$O(e^bu^{-1/20}\sqrt L)=o(1)$.

\smallskip
\pdfbookmark[2]{Representing earlier neighbours}{order-roots}
\noindent\emph{Representing earlier neighbours.}
Work with one interval $[z,z+b)$ and the minor on $C\cup U$ obtained
above. Our \emph{roots} for this interval are
\[
                H_z=U\cup\{v\in C:w_v>0,\ y_v<z\}.
\]
These include the initial part and every previous interval, including
its exceptions. We shall group the roots into classes and represent
each class by a connected branch set containing its roots. Initially
each root forms its own class and branch set. We start afresh with
singleton classes for each interval.

Let $P$ be the vertices of the current interval still under
consideration. Each $v\in P$ records its neighbours in $H_z$ in the
original graph $G$, keeping any $2t$ of them if there are more.
This cap will make the sampling estimate below uniform. We will show
that every vertex of the interval which survives all exception tests
recorded every neighbour in $H_z$. The records stay fixed.
A vertex \emph{sees} a class if it recorded a root in that class.
Grouping two roots can therefore decrease the number of classes a
vertex sees.

For our eventual parts we need only those classes seen from a single
part to form a clique after contraction. We will ensure the parts
have weak diameter at most $R$ in the graph left within the interval.
Accordingly, call two distinct classes \emph{relevant} if some path
of length at most $R$ in $G[P]$ has ends seeing the respective
classes. A \emph{common witness} is a vertex of $P$ seeing both
classes, so it alone witnesses relevance by a path of length zero.

\smallskip
\noindent\emph{Merging classes.}
While a relevant pair has fewer than $tL^6$ common witnesses,
choose one path witnessing relevance. Merge the two classes,
taking the union of their branch sets and the vertices of this
path as the new branch set. Each end of the path has an edge to
the corresponding old branch set, so the union is connected. Make the path vertices
exceptional and remove them from $P$ before recomputing relevance.
This keeps $P$ disjoint from all branch sets and the branch sets
pairwise disjoint.

A surviving vertex loses one from its count of classes seen precisely
when it saw both merging classes. Thus the total decrease over all
survivors of a merger is less than $tL^6$. There are at most $|H_z|$
mergers. They use at most $|H_z|(R+1)$ path vertices and cost at most
$|H_z|tL^6$ in total decrease over the final survivors.

\smallskip
\noindent\emph{Making the remaining relevant pairs adjacent.}
Write $P_0$ for the vertices left in $P$ when merging stops.
Independently sample each of them with probability $1/L$, obtaining
$S\subseteq P_0$. Each sampled vertex independently joins the branch
set of a uniform class it sees, if any. The root classes now stay
fixed. For a pair relevant just before sampling, each of at least
$tL^6$ common witnesses joins the first branch set with probability
at least $1/(2tL)$, since it sees at most $2t$ classes. Its edge to
a root in the second class then joins the two branch sets. Thus
the probability that some relevant pair fails to become adjacent is
at most
\[
   |H_z|^2 (1-1/(2tL))^{tL^6}
   \le (|C|+t)^2 e^{-L^5/2}
   =\exp\big(O_M(L^4)-L^5/2\big)=o(1).
\]
Also $\E w(S)=w(P_0)/L$. By Markov's inequality we may fix an outcome
making all these pairs adjacent with $w(S)\le2w(P_0)/L$. Make every
sampled vertex exceptional, whether attached or not.

\smallskip
\noindent\emph{Counting exceptions.}
Finally, set aside every remaining vertex whose count of classes
seen decreased by more than $t/L$ in the mergers. At most
$|H_z|tL^6/(t/L)=|H_z|L^7$ vertices meet this condition. Together
with the path vertices they number $O(|H_z|L^7)$, each of weight at
most $e^{-z}L^{-9}$. To sum over intervals we use
\[
           \sum_z |H_z|e^{-z}
             \le \frac{te^{-z_0}+1}{1-e^{-b}}=O(1).
\]
Indeed, the at most $t$ roots in $U$ contribute from $z_0$ onwards.
For each positive-weight vertex $v$ of $C$, the first boundary $z$
at which it appears as a root satisfies $e^{-z}\le w_v$. Summing
the geometric series for this vertex gives at most
$w_v/(1-e^{-b})$. Hence the path vertices and those losing too many
classes cost $O(L^{-2})$ in total weight. The samples cost at most
$2/L$ in total, so all exceptions together have weight $o(1)$.

\smallskip
\pdfbookmark[2]{Forming the parts and their minors}{order-parts}
\noindent\emph{Forming the parts.}
Let $P'$ be the vertices of this interval remaining after all
exceptions have been set aside. Apply both partition lemmas to
$G[P']$ when $P'\ne\varnothing$.
\begin{enumerate}
\item By Lemma~\ref{pad}, fix clusters of weak diameter at most $R$
such that the vertices with a neighbour in another cluster have
weight $o(1)w(P')$. This follows by taking the expectation of their
total weight.
\item The degree cutoff within the interval gives
$\Delta(G[P'])\le tu^{1/20}$. Lemma~\ref{IV-cut} gives parts of size
at most $tu^{25}$ with at most $|P'|tu^{-1/3}$ crossing edges.
Counting both ends, at most $2|P'|Lu^{-1/3}$ vertices are incident
with more than $t/L$ of them. Their weight is at most
$2Le^bu^{-1/3}w(P')=o(1)w(P')$.
\end{enumerate}
Take all nonempty intersections of a cluster from (1) and a part
from (2), in any order. Keep the two groups of vertices counted in
(1) and (2) in their intersections, allowing~\eqref{eligible} to fail
there. Every other vertex has at most $t/L$ neighbours in earlier
parts of this interval. Indeed, all its neighbours in $P'$ lie in
its cluster, so each neighbour in another intersection requires a
crossing edge of (2). The exceptions of this interval come later.

\smallskip
\noindent\emph{Recovering the neighbour count.}
For an intersection $X$, consider all classes seen by vertices of
$X$. Any two such classes were relevant just before sampling.
The vertices seeing them lie in one cluster of (1), so a path of
length at most $R$ joins them in $G[P']$. This path may leave $X$,
but it lies in $G[P_0]$ since $P'\subseteq P_0$. Thus the branch
sets of these classes are pairwise adjacent. They use only roots,
path vertices and sampled vertices, all outside $X$. Contract each
branch set to one vertex and discard the unused vertices. This gives
the desired minor $J_X$ with $G[X]$ intact and exterior clique $D_X$.

Each $v\in X$ sees at most $|D_X|\le t$ classes, since $J_X$ is a
minor of $G$. If $v$ had begun with $2t$ records, these would initially
have represented $2t$ distinct classes. As $v$ survived the final
exception test, it would still see at least $2t-t/L>t$ classes.
This contradiction rules out truncation of the records at $v$.
Every neighbour in $H_z$ was therefore recorded, and each class
still seen contributes a distinct neighbour in $D_X$. Consequently
\[
             |N_G(v)\cap H_z|\le d_X(v)+t/L .
\]
The left side counts the upper neighbours of $v$ and its neighbours
in all earlier intervals, including the initial part. Outside the two
groups in (1) and (2), adding the earlier neighbours in the current
interval gives
\[
                  a_j(v)+e(v)\le d_X(v)+2t/L
                               \le d_X(v)+\sigma t .
\]
The initial part already satisfies~\eqref{eligible}. The exceptions
have weight $o(1)$, and the two groups in (1) and (2) have total weight
$o(1)$ after summing over the disjoint remainders $P'$. These bounds
are uniform in $w$, so the minimax argument proves the claim.
\end{proof}

\smallskip
\pdfbookmark[2]{Ordering the entire band}{order-band}
\noindent\emph{Ordering the entire band.}
We now count earlier neighbours in the whole band $B$. Fix the cover
of $G[B]$ in Lemma~\ref{pad} and a distribution from
Claim~\ref{one-cluster} for each possible cluster. In one trial draw
the random partition of Lemma~\ref{pad}. For each cluster independently
choose an internal ordered partition and its minors from the prescribed
distribution. Concatenate these orders in a fixed order of the winning
cover sets. To implement the internal choice, give each cover set a
fresh independent uniform number in $[0,1]$, independent of the scores.
Once the cluster assigned to that set is known, subdivide $[0,1]$
according to the probabilities of its possible choices and use the
interval containing this number.

Count a failure at $v$ if it has a band neighbour outside its cluster
or if~\eqref{eligible} fails in its internal order. Otherwise
concatenation adds no earlier neighbour of $v$, so the full order
satisfies~\eqref{eligible} there. By the padding bound and the claim
conditional on the partition, a trial fails at $v$ with probability
$o(1)$. Repeat independently $k$ times. For large $t$ the expected
number of failures at $v$ is at most $\sigma k/2$. By Lemma~\ref{concentration}(1), the event $E_v$ of more than $\sigma k$ failures has
probability at most $\exp(-\sigma^2 k/2)$.

There may be arbitrarily many vertices in $B$, so we use the local
lemma. In each trial, to test failure at $v$ we need to identify its
cluster and check whether its band neighbours belong to it. Every
possible winning set at $v$ contains $v$ and lies in its radius-$R$
ball in $G[B]$. Determine the winning sets of all vertices of this
ball. This identifies the entire cluster of $v$ and its internal
order is then determined by the extra uniform number of its winning
set. Each winner uses only scores of cover sets containing the vertex
in question, of weak diameter at most $R$. Hence $E_v$ uses only
variables of sets contained in the radius-$(2R+2)$ ball about $v$.
Events sharing a variable have centres at distance at most $4R+4$.

By the ball bound the dependency degree is $\exp(O_M(L^4))$. Since
$k\ge t^\lambda$ dominates $L^4$, Lemma~\ref{lll} supplies $k$ orders
with at most $\sigma k$ failures at each vertex. Do this separately
for every nonempty band. There are only finitely many, as a vertex
of level $i$ belongs to the $W-g$ bands with $i+g<j\le i+W$.
\end{proof}

\section{Proof of Theorem~\ref{main}}\label{complete}

In this section we deduce Theorem~\ref{main} from
Lemmas~\ref{local}, \ref{pad} and~\ref{order}. The main point is to
choose the vertices of each part before the lists available to them
are determined. We first fix the part in which each vertex will be
coloured. We then decide, one slot at a time, which colours can be
used in that slot. Lemma~\ref{local} will apply regardless of the
decisions made at the preceding slots.

\medskip
\noindent\textbf{Choice of parameters.} We may assume
$0<\eta<1/10$, since a smaller positive $\eta$ gives a stronger bound.
Choose an integer $W\ge10^4$ with $41/W\le\eta/4$, then take $t$
sufficiently large in terms of $W$ and $\eta$. Fix a nonempty graph
$G$ with $h(G)\le t$ and put $Q=\lfloor(p+\eta)t\rfloor$.
It suffices to colour $G$ from an arbitrary list assignment in
which every list has exactly $Q$ colours. In Lemma~\ref{order} use
\[
  \sigma=1/W,\quad T=W^3,\quad M=T+W,\quad
  g=10,\quad k=\lceil t^{10^{-12}}\rceil .
\]
Recall that $B_j$ consists of the vertices with levels in $[j-W,j-g)$
and $R_j$ of those with levels at least $j$. A vertex $v$ has a
fixed level $\ell(v)$. We assign it a \emph{slot} $s(v)$ by
choosing one of the $W-g$ bands containing it, so
\[
             \ell(v)+g+1\le s(v)\le\ell(v)+W.
\]
We also assign it a \emph{bin} $i(v)\in[k]$, the index of one of
the ordered partitions of $B_{s(v)}$. We process slots in decreasing
order. Within a slot we treat the bins separately, and within each
bin we take its parts in their prescribed order.

\paragraph{What a part needs.}
Consider a part $X$ of partition $i$ of $B_j$. We colour only
\[
              X'=\{v\in X:(s(v),i(v))=(j,i)\}
\]
when we reach this part. Put
\[
             \rho=\frac{1}{(W-g)(1-\sigma)k}.
\]
Our aim is to apply Lemma~\ref{local} in the minor $J_X$ with
exterior clique $D_X$. For this we need about $\rho(pt-d_X(v))$
colours at each $v\in X'$. We will arrange that roughly $\rho Q$
of its colours are available before accounting for earlier neighbours.
We must bound two losses, up to small errors.
\[
\begin{array}{ll}
 \text{Neighbours in larger slots} & \text{cost at most }\rho a_j(v).\\
 \text{Neighbours in earlier parts of this bin and slot} &
                     \text{cost at most }\rho e(v).
\end{array}
\]
Their sum is controlled by~\eqref{eligible}. We prevent conflicts
between bins by offering each colour locally to just one bin at a time.

The first cost is the delicate one. A neighbour $x$ can be coloured
in a larger slot even when $\ell(x)<j$, so it need not be counted by
$a_j(v)$. But then $s(x)\le\ell(x)+W<j+W$. If we separate
successive opportunities to use the same colour by at least $W$
slots near $v$, the colour used by $x$ could not have been offered
to $v$ anyway. We first construct a schedule with this property.

\subsection{A schedule for one colour}\label{schedule}

A first attempt would be to choose a residue class modulo $W$ for
each colour and use it only in slots belonging to that class. This
gives the desired separation, but a single use reveals the whole
future schedule. We introduce occasional random resets so that after
$T$ steps the influence of the past disappears.

Consider one colour in a group of vertices sharing a schedule.
One step takes us from slot $i$ to slot $i-1$.
Independently at each slot place a mark with probability $W^{-2}$.
A mark resets the age to zero. In a slot without a mark the age
increases by one. The colour is \emph{active} if the most recent
mark has age
\[
                W-1,\ 2W-1,\ \ldots,\ T-1.
\]
It is inactive if no mark has occurred in the last $T$ slots, including
the current slot. Activations due to the same mark are separated by
multiples of $W$. After any activation a new mark can occur at the
earliest one step later, and a further $W-1$ steps must pass before
that mark can give an activation. Thus any $W$ consecutive slots
contain at most one activation.

Write $\pi$ for the probability of activation at a given slot once
$T$ slots have been observed. We claim that
\begin{equation}\label{activation-rate}
                       1-2/W\le W\pi\le1.
\end{equation}
Indeed, the probability of an activation in a block of $W$ slots
equals the expected number of activations there, namely $W\pi$.
If the block has no mark and the preceding $T-W$ slots have at least
one mark, the ages in the block are $W$ consecutive integers between
$1$ and $T-1$. Exactly one gives an activation. The probability that
either condition fails is at most
\[
 W\cdot W^{-2}+(1-W^{-2})^{T-W}
 \le 1/W+\exp(-W+1/W)\le 2/W .
\]

\paragraph{The cost of a previous use.}
We know that a colour was active at the slot where it was used.
For $a\ge1$ let $q_a$ be the probability of activation $a$ steps
after starting at age $W-1$, with fresh independent marks.
This bounds the probability of activation $a$ steps after \emph{any}
observed activation, even given all the past marks. To see this,
start a second schedule at any older activating age and use the same
future marks. Until the next mark the two ages agree modulo $W$,
and the older schedule reaches the cutoff $T$ first. After that mark
the schedules coincide. In particular
\begin{equation}\label{wait}
 q_a=0\quad(1\le a<W),\qquad q_a=\pi\quad(a\ge T),\qquad
 \sum_{a=b}^{b+W-1}q_a\le1\quad(b\ge1).
\end{equation}
The middle identity holds because after $T$ steps only fresh marks
matter. The last bound counts the expected number of activations in
$W$ consecutive slots of the schedule starting at age $W-1$.

\subsection{Fixing the slots and bins}\label{slot-assignment}

Let $J$ be the spanning subgraph of $G$ retaining edges whose
endpoints differ in level by less than $M$. Thus $\Delta(J)\le t^{M+4}$
by Lemma~\ref{order}. This graph controls dependence between choices.
We must still respect every edge of $G$, including those outside $J$.

Call a pair $(j,i)$ \emph{eligible} for $v$ if $v\in B_j$ and
partition $i$ satisfies~\eqref{eligible} at $v$. Independently at
each vertex choose a uniform slot among its $W-g$ possible slots,
then a uniform bin among the eligible bins for this slot. Each pair
has probability at most $\rho$, since at least $(1-\sigma)k$ bins
are eligible. We need one assignment satisfying three conditions.
We test each candidate pair at $v$ even if $v$ ultimately chooses
a different pair.

\paragraph{Larger slots.}
For every $v\in B_j$ we require
\begin{equation}\label{slot-y}
    Y_{v,j}:=\sum_{x\in N_G(v)\cap R_j} q_{s(x)-j}
     \le \frac{a_j(v)}{W-g}+t^{3/4}.
\end{equation}
Indeed, for $x\in R_j$ the difference $s(x)-j$ is uniform on the
$W-g$ consecutive positive integers starting at $\ell(x)-j+g+1$.
By~\eqref{wait} the sum of $q_a$ over these integers is at most one.
Thus each neighbour contributes at most $1/(W-g)$ in expectation.

\paragraph{Earlier parts.}
For each eligible pair $(j,i)$ at $v$, let $Z_{v,j,i}$ count
neighbours in strictly earlier parts of partition $i$ of $B_j$
that choose this very pair. We require
\begin{equation}\label{slot-z}
                       Z_{v,j,i}\le\rho e(v)+t^{3/4}.
\end{equation}
There are $e(v)$ candidate neighbours, each counted with probability
at most $\rho$. By~\eqref{eligible}, $e(v)\le(1+\sigma)t$, since
$D_X$ is a clique in a minor of $G$. Both~\eqref{slot-y} and
\eqref{slot-z} concern sums of at most $2t$ independent variables
in $[0,1]$, one per neighbour. Lemma~\ref{concentration}(1) bounds the failure probability of each test by $\exp(-\Omega(\sqrt t))$.

\paragraph{Colourability of the chosen subset.}
For every $j,i,X$ we require $G[X']$ to be colourable from
\emph{every} assignment of lists $L'$ with
\begin{equation}\label{slot-list}
       |L'(v)|\ge \rho\big((p+\eta/4)t-d_X(v)\big)
                      \qquad(v\in X').
\end{equation}
This is a property of $X'$ alone. To bound its failure probability,
first sample each vertex of $X$ independently with probability $\rho$,
giving a set $A$. Apply Lemma~\ref{local} to $J_X$ with $B=D_X$ and
$\varepsilon=\eta/4$. Indeed $J_X-D_X=G[X]$,
$|X|\le t^{1+25\cdot10^{-12}}\le t^{1+10^{-9}}$ and
$\rho\ge t^{-5\cdot10^{-8}}$ for large $t$.
If $p_v$ is the probability that $v$ chooses $(j,i)$, keep each
$v\in A$ independently with probability $p_v/\rho$. The resulting
set has the law of $X'$. Success on $A$ implies success on any subset,
since one may extend the lists arbitrarily to the other vertices of
$A$, colour $A$, and restrict the colouring. Thus the failure
probability for $X'$ is $o(t^{-K})$ for every fixed $K$.

\paragraph{Simultaneous choice.}
The independent variables for these tests are the original pairs
chosen at the vertices. The auxiliary set $A$ was used only to bound
a probability. In~\eqref{slot-y}, terms with $\ell(x)\ge j+T$ are
constant by~\eqref{wait}. For the other terms, $j\le\ell(x)<j+T$
and $\ell(v)\ge j-W$, so $vx\in E(J)$. The same holds for the
same-band pairs in~\eqref{slot-z}. Thus a vertex choice affects at
most $2Wk\Delta(J)$ neighbour tests and at most $Wk$ part tests,
one part per band and bin. Each test involves at most
$2t+t^{1+25\cdot10^{-12}}$ choices. The dependency degree is at
most $t^{C(W)}$ for a constant $C(W)$ independent of $|V(G)|$.
Taking $K>C(W)+2$, Lemma~\ref{lll} gives an assignment passing all
three tests. Fix it for the rest of the proof.

\subsection{Coordinating offers within a slot}\label{offer-rule}

Recall the random partition of the colours used by
Alon~\cite[proof of Proposition~2.1]{Alon} for complete multipartite
graphs. Assigning each colour independently to a single bin would
ensure that adjacent vertices in different bins receive different
colours. However, one colour might occur on every list. To keep the
dependencies local, we choose a bin separately in each cluster of
a partition given by Lemma~\ref{pad}. We discard a colour at any
vertex for which this choice need not agree with those of its
neighbours in $J$.

For each colour occurring on a list, independently partition
$J$ by Lemma~\ref{pad}, with $R=\lceil(\log t)^3\rceil$. A colour
is \emph{padded at $v$} if its cluster containing $v$ contains
$N_J[v]$. We can fix the partitions so that each vertex has at
most $t/W^3$ unpadded list colours. Indeed the mean number at one
vertex is $o(t)$, at most $t/(2W^3)$ for $t$ large. The indicators
for its at most $3t$ colours are independent, so Hoeffding's
inequality gives a failure probability at most $\exp(-t/(6W^6))$.
The test at $v$ inspects the cluster labels on $N_J[v]$. A variable
shared by two tests belongs to a set of weak diameter at most $R$
meeting both closed neighbourhoods. The tested vertices are therefore
at distance at most $R+2$ in $J$. The dependency degree is at most
\[
       (1+\Delta(J))^{R+2}\le\exp\big(O_M((\log t)^4)\big),
\]
so Lemma~\ref{lll} applies, even if a colour appears on every list.

For each colour and each of its fixed clusters run a separate
schedule as in Section~\ref{schedule}. At each slot this pair also
receives a fresh uniform bin label in $[k]$. Our random experiment
uses independent marks and labels for all these pairs. We start
$T$ slots above the largest assigned slot and proceed down to the
smallest assigned slot, including empty slots.

At slot $j$ we first fix its marks and labels, then compute
\emph{all} offers for the slot before colouring any of its vertices.
A list colour is offered to $v$ with $s(v)=j$ precisely when
\begin{enumerate}
\item it is padded at $v$ and active in the cluster containing $v$,
\item its bin label in that cluster is $i(v)$, and
\item no neighbour of $v$ in $G$ in a larger slot has used it.
\end{enumerate}
Adjacent vertices in the same slot lie in the same band and hence
are adjacent in $J$. If both are offered the same colour, padding
puts them in the same cluster for that colour. Both their bins must
equal its label. This proves that different bins cannot conflict.

\subsection{Keeping enough offers for later slots}\label{tracking}

We use the idea behind the method of conditional expectations
(see, e.g., Raghavan~\cite{Rag}). For each vertex we keep track of
the expected number of its surviving colours that will be active
when it is coloured, assuming that future marks are independent.
A choice which preserves the expectation for one vertex might
decrease it for another. We therefore allow a small error at each
step and use Lemma~\ref{lll} to control the errors simultaneously.

\begin{claim}\label{offers}
There is a strategy for choosing the marks and labels one slot at
a time, using the choices and colourings in all larger slots, with
the following property. For every colouring of the vertices in
larger slots from their offers, each vertex $v$ receives, at its slot
$j=s(v)$, at least
\begin{equation}\label{offer-number}
                   \rho\big(Q-a_j(v)-40t/W-o(t)\big)
\end{equation}
offers before any vertex in that slot is coloured.
\end{claim}

\begin{proof}
A mark at slot $i$ enters the activation rule only in slots
$i,i-1,\ldots,i-T+1$. A colour used at slot $i$ can
be lost to a neighbour even farther in the future. We keep a
separate prediction for each waiting vertex. There are two ways a prediction can decrease.
Fixing a mark changes the probability of a future activation.
Colouring a neighbour can remove a colour entirely. We estimate
these two losses separately.

\paragraph{The prediction.}
For $v$ assigned to slot $j$, start tracking $v$ just before
slot $j+T$. At any stage let $\mathcal L_v$ consist of the padded
colours on its original list still unused by its coloured neighbours.
For $c\in\mathcal L_v$ put
\[
 P_v(c)=\Pr\big(c\text{ is active at }v\text{ in slot }j
                         \mid\text{marks fixed so far}\big),
 \qquad F_v=\sum_{c\in\mathcal L_v} P_v(c).
\]
Here we use \emph{hypothetical independent marks} in the remaining
slots down to and including $j$. Thus $F_v$ counts predicted
activations if no further colours are lost to neighbours. The
probability of receiving the correct bin label enters only at
slot $j$.

For example, just before slot $j+1$ suppose the age of a colour is
$W-3$. To be active at $j$ it needs two consecutive slots without
a mark. Its present contribution is $(1-W^{-2})^2$. After the mark
decision at $j+1$ that contribution becomes either zero, if a mark
was placed, or $1-W^{-2}$ otherwise. The average of the two possible
updates, with their respective probabilities, is the old prediction.

\paragraph{Choosing the current marks.}
Fix the entire history before slot $i$ and consider only the random
choices at $i$. For $j\le i\le j+T$, let $F_v^-$ denote the prediction
just before these choices. When $j<i$, let $F_v^+$ denote the
updated prediction after these choices but \emph{before colouring}
slot $i$. The set $\mathcal L_v$ is the same in both predictions.
When $j<i$, let $b_1,b_0$ be the two updated probabilities for
a single colour according as a mark is placed or not. Its old probability was
$W^{-2}b_1+(1-W^{-2})b_0$. Summing gives $\E F_v^+=F_v^-$.
When $j=i$, activation is decided by the current mark and an
independent label must equal $i(v)$. The actual offer count $O_v$
then has mean $F_v^-/k$.

At this slot we can simultaneously ensure
\begin{equation}\label{prediction-step}
\begin{aligned}
 F_v^+&\ge F_v^- -t^{3/4} &&(j<i\le j+T),\\
 O_v&\ge F_v^-/k-t^{3/4} &&(j=i).
\end{aligned}
\end{equation}
Indeed, at each vertex the tested quantity is a sum of at most $3t$
independent terms in $[0,1]$, one per surviving colour. By Hoeffding's
inequality the failure probability is at most $\exp(-2\sqrt t/3)$.
Sharing a current variable puts two vertices in one cluster for
some colour, hence at distance at most $R$ in $J$. The dependency
degree is at most $\exp(O_M((\log t)^4))$, so Lemma~\ref{lll} applies. Fix such an outcome. For any colouring of slot $i$ from its offers,
delete from each waiting list the colours just used by its neighbours.
The same argument applies at the next slot, since it requires only
that the past be fixed. Our choices need not follow the hypothetical
distribution.

\paragraph{The loss from one neighbour.}
Consider a neighbour $x$ of $v$ coloured in slot $i>j$.
We claim that it costs at most $q_{i-j}$ in the prediction.
There are two cases.

If $i>j+T$, account for this use when tracking starts. The $T$
marks determining activation at $j$ are those in slots
$j+T-1,\ldots,j$. All are still hypothetical. Each padded colour
would therefore contribute $\pi$ before excluding earlier uses,
and $x$ can exclude at most one, at cost $\pi=q_{i-j}$.

If $j<i\le j+T$, both levels lie in $[j-W,i-g)$, an interval of
length less than $M=T+W$. Hence $vx\in E(J)$. Suppose the colour
$c$ used by $x$ removes a term from $F_v^+$. Since $c$ is padded
at $v$, the two vertices share its schedule. Since $x$ received
an offer of $c$, that schedule was active at $i$. By the coupling
in Section~\ref{schedule}, the updated term $P_v(c)$ is at most
$q_{i-j}$. This bound applies to every offered colour that could
remove a term, regardless of how $x$ chooses among its offers.

\paragraph{Summing the losses.}
A colour used by several neighbours is removed only once. Charging
each of them can only increase the estimated loss. There are at
least $Q-t/W^3$ padded colours initially, $T$ prediction updates
before slot $j$, and one final conversion to offers. Thus
\eqref{prediction-step} gives
\begin{equation}\label{charge-sum}
 O_v\ge\frac1k\left[\pi(Q-t/W^3)-
       \sum_{\substack{x\in N_G(v)\\s(x)>j}}q_{s(x)-j}\right]
           -(1+T/k)t^{3/4}.
\end{equation}
If $\ell(x)<j$ and $s(x)>j$, then $0<s(x)-j<W$, so the charge
is zero by~\eqref{wait}. Conversely, $\ell(x)\ge j$ forces $s(x)>j$.
The sum in~\eqref{charge-sum} is therefore exactly $Y_{v,j}$,
already bounded in~\eqref{slot-y}.

To compare the result with~\eqref{slot-list}, write
\[
 \frac{\pi}{k}=\rho\,\underbrace{(1-10/W)(1-1/W)W\pi}_{A},
 \qquad \frac1{(W-g)k}=\rho(1-1/W).
\]
By~\eqref{activation-rate}, $1-13/W\le A\le1$. Hence
\begin{align*}
 O_v&\ge \rho\big[A(Q-t/W^3)-(1-1/W)a_j(v)\big]
                   -O_W(t^{3/4})\\
    &\ge \rho\big[Q-a_j(v)-40t/W\big]-O_W(t^{3/4}),
\end{align*}
since $13Q/W+t/W^3\le40t/W$. Finally,
$t^{3/4}/\rho=O_W(t^{3/4+10^{-12}})=o(t)$ for fixed $W$.
This proves~\eqref{offer-number}.
\end{proof}

\subsection{Completing the colouring}

\begin{proof}[Proof of Theorem~\ref{main}]
Follow the strategy of Claim~\ref{offers} from the first of the $T$
preliminary empty slots onwards. We proceed by downward induction.
Suppose that all vertices in slots larger than $j$ have been
coloured from their offers. At slot $j$ the strategy guarantees
the bound~\eqref{offer-number}. In each bin $i$ take the parts of its partition
in order. When we reach $X$, at every $v\in X'$ remove from its
offers all colours used by neighbours in earlier parts of this bin
in slot $j$. This removes at most $Z_{v,j,i}$ colours.

Let $L'(v)$ be the resulting list. Combining~\eqref{offer-number}
and~\eqref{slot-z}, and then using eligibility~\eqref{eligible}, gives
\begin{align*}
 |L'(v)|&\ge \rho\big(Q-a_j(v)-e(v)-40t/W-o(t)\big)\\
        &\ge \rho\big(Q-d_X(v)-41t/W-o(t)\big)\\
        &\ge \rho\big((p+\eta/4)t-d_X(v)\big).
\end{align*}
For the last step use $Q\ge(p+\eta)t-1$, $41/W\le\eta/4$ and
take $t$ sufficiently large. The assignment fixed in
Section~\ref{slot-assignment} guarantees colourability of $G[X']$
from every family satisfying~\eqref{slot-list}. Thus it applies to
these particular lists, even though they depend on all the preceding
colour choices.

This colouring handles edges inside $X'$. The deletions handle edges
between parts in the same bin. The common cluster label prevents a
conflict across bins in the same slot, and the offer rule excludes
colours used by neighbours in larger slots. We may therefore continue
the induction. Every vertex receives one of its original colours, and
the resulting colouring is proper. All thresholds depend only on
$\eta$, as required.
\end{proof}

\section{Concluding remarks}\label{conclusion}

Together with the construction of Steiner~\cite{S}, Theorem~\ref{main}
gives
\[
              (2-o(1))t\le f_\ell(t)
              \le \left(\frac{3+\sqrt2}{2}+o(1)\right)t .
\]
Steiner~\cite[Problem~7]{S} asked whether every $K_t$-minor-free
graph has list chromatic number at most $2t$. In our notation this asks whether
$f_\ell(t)\le 2(t+1)$ for every positive integer $t$. To prove the
asymptotic equality $f_\ell(t)=(2+o(1))t$, it would suffice to
answer the following question affirmatively.

\medskip
\noindent\textbf{Question.}
Does Lemma~\ref{local} hold with $p$ replaced by $2$? That is, under
the same assumptions on $J,B,H$ and $\rho$, is it true that with
probability $1-o(t^{-K})$ the graph $H[R]$ can be coloured from
every list assignment satisfying
\[
                           |L(v)|\ge\rho\big((2+\varepsilon)t-d_v\big)
                           \quad\text{for all }v\in R?
\]

Indeed, the partition and ordering lemmas are independent of $p$.
In Section~\ref{complete}, we use the value of $p$ only through the
list size in Lemma~\ref{local} and the estimate $Q\le 3t$. Thus any
improvement in the coefficient in Lemma~\ref{local} carries over to
Theorem~\ref{main} with the same coefficient.

The coefficient $2$ in this question cannot be reduced, even when
$\rho=1$. Indeed, fix $0<c<2$ and choose $\varepsilon,\delta>0$
so small that $(c+\varepsilon)(1+2\delta)<2-\delta$.
By Steiner~\cite[Lemma~9]{S}, for every sufficiently large $n$
there is a graph $J$ whose vertex set is partitioned into two
$n$-cliques $A$ and $B$ such that $h(J)<(1+2\delta)n$ and every
vertex of $A$ has at least $(1-\delta)n$ neighbours in $B$.
Put $t=h(J)$ and $H=J-B$. Then $|V(H)|=n\le t$, and for every
$v\in V(H)$ we have
\[
 (c+\varepsilon)t-d_v
 < \big((c+\varepsilon)(1+2\delta)-1+\delta\big)n
 < n-1
\]
for all sufficiently large $n$. Since $\rho=1$, we have $R=V(H)$
with probability one. Giving every vertex of $H$ the same list of
$n-1$ colours meets the proposed bound with $c$ in place of $2$,
but $H=K_n$ cannot be coloured from these lists.

There are two difficulties in improving the weighted argument.
As discussed in Section~\ref{outline-exchange}, even on a two-edge
path the estimate obtained by comparing the two directions uses
$(p-1)(p-2)=1/4$. Moreover, the bound on the path length in
Claim~\ref{path} tends to infinity as the proposed coefficient
tends to two. It would be interesting to find an argument which
treats paths of arbitrary even length simultaneously.

\pdfbookmark[1]{References}{refs}

\end{document}